\documentclass[11pt,a4paper]{article}
\usepackage[T1]{fontenc}
\usepackage{lmodern}
\usepackage[a4paper,textwidth=153mm,textheight=235mm,centering]{geometry}
\usepackage{amsmath,amssymb,amsthm}
\numberwithin{equation}{section}
\usepackage{needspace}
\usepackage{microtype}
\usepackage{xcolor}
\usepackage{tikz}
\usepackage[pdfencoding=auto]{hyperref}

\hypersetup{
  hidelinks,
  pdftitle={Optimal spanning universal hypergraphs for bounded density},
  pdfkeywords={universal graphs, spanning trees, hypergraphs, maximum density}
}
\newtheorem{theorem}{Theorem}[section]
\newtheorem{lemma}[theorem]{Lemma}
\newtheorem{proposition}[theorem]{Proposition}

\newtheorem{problem}{Problem}[section]
\newtheorem{claim}{Claim}

\newcommand{\CC}{\mathcal C}
\newcommand{\RR}{\mathcal R}
\newcommand{\FF}{\mathbb F}
\newcommand{\HH}{\mathcal H}
\newcommand{\WW}{\mathcal W}
\DeclareMathOperator{\Comp}{Comp}
\DeclareMathOperator{\dist}{dist}
\DeclareMathOperator{\pref}{pref}

\begin{document}

\title{\bf\Large Optimal spanning universal hypergraphs for bounded density\footnote{Center for Discrete Mathematics, Fuzhou University, Fujian, 350108, China. Emails: chenwenfj@163.com, jfhou@fzu.edu.cn, siyue\_ll@163.com. Research supported by National Key R\&D Program of China (Grant No. 2023YFA1010202). }}

\author{
Wen Chen, \;\; Jianfeng Hou, \;\; Siyue Liu
}
\date{}
\maketitle

\begin{abstract}
We prove that, for every fixed integer $r\ge2$ and
$\rho\in\mathbb{Q}$ with $\rho>1/(r-1)$, there is an $n$-vertex $r$-graph with $O_{r,\rho}(n^{r-1/\rho})$ edges
containing every $n$-vertex $r$-graph with maximum subgraph
density at most $\rho$. This edge bound is optimal up to a constant factor.
At the critical density $\rho=1/(r-1)$, we determine the leading constant,
showing that the minimum number of edges is $\left(1/(r-1)+o(1)\right)n\ln n$.
In both cases, we give deterministic algorithms for constructing
the host from $n$ and for finding an embedding of a given member of the
family into the host.

These results prove a conjecture of Alon, Dodson, Jackson, McCarty,
Nenadov and Southern and resolve the corresponding hypergraph problem
raised by Allen, B\"ottcher and Katz.
As immediate corollaries, we obtain optimal edge bounds,
up to constant factors, for universality of $k$-degenerate $r$-graphs
and of $r$-graphs of maximum degree at most $D$,
for all fixed integers $k>1/(r-1)$ and $D>r/(r-1)$, respectively.
\end{abstract}

\section{Introduction}
Fix an integer $r\ge 2$. An \emph{$r$-uniform hypergraph} (or \emph{$r$-graph} for short) $H$ is a collection of $r$-subsets of a  finite set $V$. We use $v(H)$ and $e(H)$ to  denote the number of vertices and edges  of $H$, respectively. Given a family $\mathcal H$ of $r$-graphs, an $r$-graph $H$ is called
$\mathcal H$-\emph{universal} if it contains
a copy of every member of $\mathcal H$ as a (not necessarily induced)
subhypergraph.
	In addition, if every member of $\mathcal H$ has the same
	number of vertices as $H$, then $H$ is called \emph{spanning universal}.

A natural question in extremal graph theory and theoretical computer science concerns the construction of universal  hypergraphs with as few edges as possible.
This problem has applications to VLSI circuit design~\cite{BL84}, data storage~\cite{CRS83}, and the simulation of parallel computer architectures~\cite{BCLR86}.

\begin{problem}\label{Problem}
	Given a class $\mathcal H$ of $r$-graphs, what is the minimum number of edges in an $\mathcal H$-universal $r$-graph?
\end{problem}

The study of this problem dates back to the work of
Chung and Graham~\cite{CG78,CG83}, Nebesk\'y~\cite{Nebesky75}, and
Babai, Chung, Erd\H{o}s, Graham and Spencer~\cite{BCEGS82}
on universal graphs for sparse graph families.
Since then, considerable progress has been made for
various classes of graphs.
For forests, the minimum number of edges in a
spanning universal graph
containing every $n$-vertex forest is $\Theta(n\log n)$~\cite{CG78,FHT23}.

For graphs of maximum degree at most a fixed $D\ge 3$,
Alon and Capalbo~\cite{AC07} constructed spanning universal
	graphs with $O_D(n^{2-2/D}(\log n)^{4/D})$ edges,
improving on earlier bounds~\cite{AA,ACKRRS00,ACKRRS01,CK99}.
They subsequently obtained the optimal edge bound
	$O_D(n^{2-2/D})$ on $O_D(n)$ vertices and asked whether
	there exist spanning universal graphs with the same
	edge bound~\cite{AC08}.
More recently, the study of universal graphs has been
extended to classes of bounded degeneracy;
see, e.g.,~\cite{ABL,NenadovThesis}.

Extending these results to hypergraphs presents
additional challenges, and optimal edge bounds
remain unknown even for  natural classes.
For $n$-vertex $r$-graphs with maximum degree at
most $D$, 
	Parczyk and Person~\cite{PP} obtained spanning universal
	$r$-graphs with
	$O_{r,D}(n^{r-r/(2D)}(\log n)^{r/(2D)})$ edges.
	When $r$ is even or $r\mid D$, Hetterich, Parczyk and
	Person~\cite{HPP} improved this bound to
	$O_{r,D}(n^{r-r/D}(\log n)^{2r/D})$.
	Without the spanning requirement, Hetterich et al.\
	obtained the optimal edge bound $O_{r,D}(n^{r-r/D})$
	for certain values of $r$ and $D$.
More recently, Nenadov~\cite{Nenadov} established
a general upper bound of
$O_{r,D}(n^{r-r/D}(\log n)^{r/D})$ on $O_{r,D}(n)$ vertices,
within a logarithmic factor of the known lower
bound~\cite{HPP,PP}.
For $k$-degenerate $r$-graphs with $r,k\ge 2$,
Allen, B\"ottcher, and Katz~\cite{ABK},
extending~\cite{ABL}, obtained an upper bound
within a polylogarithmic factor of the lower bound
$\Omega_{r,k}(n^{r-1/k})$.
	They asked whether this factor could be removed and
	raised the corresponding problem of spanning universality.
Even for $1$-degenerate $r$-graphs with $r\ge 3$,
it remained open whether $O_r(n^{r-1})$ edges
suffice for universality or a logarithmic factor
is necessary~\cite[Section~6]{ABK}.

A natural approach to unifying universality results
for various classes of sparse graphs and hypergraphs
is to consider their maximum subgraph density.
For an $r$-graph $H$, its \emph{maximum density} is
defined by
\[
m(H)=\max\left\{\frac{e(H')}{v(H')}:
H'\subseteq H,\ v(H')>0\right\}.
\]
For $\rho\ge 0$, let $\HH^{(r)}_\rho(n)$ denote
the family of all $n$-vertex $r$-graphs $H$
with $m(H)\le \rho$.

Alon, Dodson, Jackson, McCarty, Nenadov and
Southern~\cite{ADJMNS} initiated the study of
universality for graphs with bounded maximum
density. For every rational
$\rho> 1$, they proved that there exists an
$\HH^{(2)}_{\rho}(n)$-universal graph with $O_{\rho}(n)$ vertices and $O_{\rho}(n^{2-1/(\lceil \rho \rceil+1)})$ edges, and further conjectured that this bound can
be improved to the optimal order
$O_{\rho}(n^{2-1/\rho})$.

Motivated by this conjecture and the corresponding hypergraph problem
raised by Allen, B\"ottcher and Katz~\cite[Section~6]{ABK}, we investigate spanning
universality for $n$-vertex $r$-graphs with bounded maximum density.
Our first result extend the conjectured optimal edge order to every integer $r\ge 2$ and every rational density $\rho>1/(r-1)$.


\begin{theorem}\label{thm:main}
	For every integer $r\ge 2$ and every rational
	$\rho>1/(r-1)$, there exists a constant
	$C=C(r,\rho)$ such that, for every integer
	$n\ge 1$, there is an $n$-vertex 
	$\HH^{(r)}_\rho(n)$-universal $r$-graph $U$
	with at most $ Cn^{r-1/\rho}$ edges. 
	Moreover, the edge bound is tight up to
	constant factors. 
	
\end{theorem}

\noindent\textbf{Remarks.}
\begin{itemize}

	\item 
	For $r=2$, Theorem~\ref{thm:main} proves the conjecture of
	Alon, Dodson, Jackson, McCarty, Nenadov and
	Southern~\cite[Conjecture~1.1]{ADJMNS}. Moreover, for $r\ge3$,
	it gives spanning  universal $r$-graphs with $O_r(n^{r-1})$
	edges for $1$-degenerate $r$-graphs, resolving the question
	of Allen, B\"ottcher and Katz~\cite[Section~6]{ABK}.

	\item Recall that an $r$-graph is \emph{$k$-degenerate} if every nonempty
	subhypergraph has a vertex of degree at most $k$. For an $r$-graph $H$, $m(H)\le D/r$ whenever $H$ has maximum degree at most $D$,
	and $m(H)\le k$ whenever $H$ is $k$-degenerate.
	The theorem thus gives spanning universal $r$-graphs with
		the optimal edge bounds $O_{r,D}(n^{r-r/D})$ and
		$O_{r,k}(n^{r-1/k})$ for $D>r/(r-1)$ and $k>1/(r-1)$,
		respectively.
		However, the result for bounded maximum degree does not
		cover all $r$-graphs with $m(H)\le\rho$, while applying the degeneracy bound with
		$k=\lfloor r\rho\rfloor>\rho$ yields a strictly larger
		exponent than the optimal exponent $r-1/\rho$.


	\item 
	For fixed $r$ and $\rho$, the proof of Theorem~\ref{thm:main}
	gives deterministic polynomial time algorithms for constructing
	the spanning universal $r$-graph $U$ and for finding an embedding of a given
	$H\in\HH^{(r)}_\rho(n)$ into $U$.
	In contrast, Allen, B\"ottcher and Katz~\cite{ABK} use a
	probabilistic construction for hypergraphs of bounded degeneracy,
	while Nenadov~\cite{Nenadov} uses randomized embeddings for
	hypergraphs of bounded maximum degree.

\end{itemize}

Theorem \ref{thm:main} concerns the universality of hypergraphs with bounded maximum density $\rho>1/(r-1)$. In fact, if $\rho<1/r$, then every member of $\HH^{(r)}_\rho(n)$ is edgeless and the universality problem is trivial. If $1/r\le\rho<1/(r-1)$, then every $H\in\HH^{(r)}_\rho(n)$
has connected components of order bounded by a constant
depending only on $r$ and $\rho$.
The union of complete $r$-graphs on all intervals of $[n]$
of size at most this constant is therefore universal with
exactly $n$ vertices and $O_{r,\rho}(n)$ edges.

The critical case $\rho=1/(r-1)$ is particularly interesting. Note that 
the family $\HH^{(2)}_{1}(n)$ 
 consists of all  $n$-vertex \emph{pseudoforests}, 
in which each connected component contains at most one cycle.


For trees of bounded maximum degree, linearly many edges
suffice for universality~\cite{FP87} and even for spanning
universality~\cite{BCLR89}.
Without a degree bound, the problem is more delicate.
The study of this problem dates back to Chung and
Graham~\cite{CG78,CG83} and Chung, Graham and
Pippenger~\cite{CGP78}.
Let $s(n)$ and $s^*(n)$ denote the minimum numbers of edges
in universal graphs for $n$-vertex trees with and without
the spanning requirement, respectively.
Chung and Graham~\cite{CG78} proved the lower bound
$s^*(n)\ge\tfrac12 n\ln n-O(n)$, which was improved to
$n\ln n-O(n)$ by Gy\H{o}ri, Li, Salia and
Tompkins~\cite{GLST25}.

The construction of Chung and Graham~\cite{CG83},
with subsequent corrections and improvements~\cite{FHT23,KKKW26},
gives $s(n)=O(n\ln n)$.
Becker, Panagiotou and Pasch~\cite{BPP26} further improved
the upper bound to $s(n)\le 19n\ln n/(6\ln3)+O(n)$
and conjectured that $s(n)/(n\ln n)$ has a limit.
Recently, He, Salia and Tompkins~\cite{HST26} proved
$s(n)\le n\ln n+O(n\ln\ln n)$, which, together with
the lower bound of~\cite{GLST25}, gives
$s^*(n)\sim s(n)\sim n\ln n$ and resolves the conjecture
of Becker, Panagiotou and Pasch~\cite[Conjecture~2]{BPP26}.
Our second theorem determines the optimal leading constant
for spanning universality of the entire critical density family
$\HH^{(r)}_{1/(r-1)}(n)$.

For each integer $r\ge2$, define
\[s_r(n):=\min\{e(G): v(G)=n,\ 
G\text{ is an }\HH^{(r)}_{1/(r-1)}(n)\text{-universal }r\text{-graph}\}.
\]

Our second result determine $s_r(n)$ asymptotically. 
\begin{theorem}\label{thm:critical}
	For each fixed $r\ge2$, as $n\to\infty$,
	\[
	s_r(n)=\left(\frac{1}{r-1}+o(1)\right)n\ln n.
	\]
\end{theorem}

\Needspace{5\baselineskip}
\noindent\textbf{Remarks.}
\begin{itemize}

	\item For $r=2$, Theorem~\ref{thm:critical} extends the
	asymptotic result of He, Salia and Tompkins~\cite{HST26}
	for spanning tree universality to the family of all
	$n$-vertex pseudoforests.


	\item For fixed $r$ and $\varepsilon>0$, the proof of
	Theorem~\ref{thm:critical} gives deterministic polynomial time algorithms for constructing an $n$-vertex universal $r$-graph $U$
	with at most $(1/(r-1)+\varepsilon)n\ln n$ edges for sufficiently
	large $n$, and for embedding any
	$H\in\HH^{(r)}_{1/(r-1)}(n)$ into $U$.

\end{itemize}






The remainder of the paper is organized as follows.
Section~\ref{sec:supercritical} proves Theorem~\ref{thm:main}.
Subsection~\ref{sec:preliminaries} contains the preliminary lemmas,
and Subsections~\ref{sec:upper} and~\ref{sec:general-lower} prove
the upper and lower bounds, respectively.
Section~\ref{sec:critical} proves Theorem~\ref{thm:critical}.
Subsection~\ref{sec:tools} develops the tools for the critical-density
case, and Subsections~\ref{sec:construction} and~\ref{sec:lower}
prove the upper and lower bounds, respectively.
Section~\ref{sec:concluding} contains concluding remarks.
In this paper, we omit floor and ceiling signs whenever they do not affect the argument.
All logarithms are to base $2$, except for $\ln$.

\section{Proof of Theorem~\ref{thm:main}}\label{sec:supercritical}


The overall strategy of our proof of the upper bound combines ideas from Alon, Dodson, Jackson, McCarty, Nenadov and Southern~\cite{ADJMNS} and Nenadov~\cite{Nenadov}.
In particular, the idea of using a product construction
for the host $r$-graph is inspired by the work of
Alon and Capalbo~\cite{AC07,AC08} on universal graphs.


\subsection{Preliminaries}\label{sec:preliminaries}
We begin by introducing some basic notation.
We write $[k]=\{1,\ldots,k\}$ for an integer $k\ge0$.  For an $r$-graph $H$, we write $d_H(v)$ for the degree
of a vertex $v$ and $\Delta(H)$ for the maximum degree
of $H$, respectively. For $S\subseteq V(H)$, let $H[S]$ denote
the subhypergraph of $H$ induced by $S$, and write
$H-S=H[V(H)\setminus S]$.
When $H$ is a graph ($r=2$), we denote the \emph{neighbourhood}
of a vertex $v\in V(G)$ by $N_H(v)$ and set
$N_H(S)=\bigcup_{v\in S}N_H(v)$ for
$S\subseteq V(H)$.

A \emph{vertex weight function} on a graph $H$
is a map $w:V(H)\to[0,\infty)$.
For $X\subseteq V(H)$, write
$w(X)=\sum_{v\in X}w(v)$, and for a subgraph
$T\subseteq H$, write $w(T)=w(V(T))$.
A set $S\subseteq V(H)$ is called a
\emph{balanced separator} of $H$ with respect
to $w$ if every component $C$ of $H-S$
satisfies $w(C)\le w(H)/2$.
For an integer $s\ge1$, let $\mathcal F_s$
denote the family of graphs $F$ such that
every connected induced subgraph $T$ of $F$
admits a balanced separator of size at most $s$
with respect to every vertex weight function
on $T$.

A \emph{digraph} $\vec D$ consists of a vertex set
$V(\vec D)$ and an arc set
$A(\vec D)\subseteq V(\vec D)\times V(\vec D)$.
For a vertex $v\in V(\vec D)$, its
\emph{outdegree} $d_{\vec D}^+(v)$ is the number
of arcs directed from $v$ to other vertices. The \emph{maximum outdegree} of $\vec D$, denoted by
$\Delta^+(\vec D)$, is the maximum outdegree
among all vertices of $\vec D$.
For a digraph $D$, a vertex $v\in V(D)$ and a set $S\subseteq V(D)$, set
\[
N_D(v)=\{u\in V(D):(v,u)\in A(D)\text{ or }(u,v)\in A(D)\},
\qquad N_D(S)=\bigcup_{v\in S}N_D(v).
\]

The following lemma adapts the decomposition arguments of Alon, Dodson, Jackson, McCarty, Nenadov and Southern~\cite[Lemma~3.1]{ADJMNS} and Nenadov~\cite[Lemma~2.1]{Nenadov} to obtain auxiliary graphs with bounded balanced separators and a digraph of bounded maximum outdegree.

    	\begin{lemma}\label{lem:cover}
		Let $r\ge2$ and $a,b\ge1$ be integers satisfying
		$a\equiv b\equiv0\pmod{2r}$ and $b<a(r-1)$.
		Let $H$ be an $r$-graph on $V$ with $m(H)\le a/b$.
		Then there exist graphs $F_1,\ldots,F_a$ and a digraph $\vec{D}$ on $V$,
		together with vertex sets $J_1(e),\ldots,J_a(e)\subseteq e$
		for each $e\in E(H)$, such that
		\begin{enumerate}
    \renewcommand{\theenumi}{\roman{enumi}}
    \renewcommand{\labelenumi}{(\theenumi)}
    \setlength{\itemsep}{0pt}
    \raggedright
    \item\label{it:cover-cliques} For every $e\in E(H)$, $|J_i(e)|\ne1$ and
    $\binom{J_i(e)}2\subseteq E(F_i)$ for all $i\in[a]$, and
    \[
        \sum_{i\in[a]:\,J_i(e)\ne\emptyset}(|J_i(e)|-1)=b.
    \]
    \item\label{it:cover-separators} $F_1,\ldots,F_a\in\mathcal F_{2r}$.
    \item\label{it:cover-digraph} $\Delta^+(\vec{D})\le a(r-1)/(2r)$,
    and $(v,u)\in A(\vec{D})$ for all $e\in E(H)$,
    $v\in\bigcap_{i=1}^aJ_i(e)$ and $u\in e\setminus\{v\}$.
\end{enumerate}
\end{lemma}
	
	\begin{proof}
		Let $H$ be an $r$-graph on $V$ with $m(H)\le a/b$. Set  $a_0=a/(2r)$ and $b_0=b/(2r)$. It follows from $a\equiv b\equiv0\pmod{2r}$ that $a_0, b_0$ are integers.
		We first construct a matching in an auxiliary bipartite graph.
		Let $B$ be the bipartite graph with parts $L$ and $R$, where $L$
		consists of $b_0$ copies $e^{(1)},\ldots,e^{(b_0)}$ of each
		$e\in E(H)$, and $R$ consists of $a_0$ copies
		$v^{(1)},\ldots,v^{(a_0)}$ of each $v\in V$. Define
		\[
		E(B)=\{e^{(\ell)}v^{(k)}:
		e\in E(H),\ v\in e,\ \ell\in[b_0],\ k\in[a_0]\}.
		\]

		We claim that there exists a matching $M_0\subseteq E(B)$ covering $L$.
		Indeed, by Hall's theorem, it suffices to show that every
		$X\subseteq L$ satisfies $|X|\le|N_B(X)|$.
		If $X=\emptyset$, then $|X|=|N_B(X)|=0$.
		Suppose that $X\ne\emptyset$, and let
		$S=\bigcup_{e^{(\ell)}\in X}e$.
		For each $e^{(\ell)}\in X$, we have $e\subseteq S$, so
		$e\in E(H[S])$. Since each hyperedge of $H[S]$ has $b_0$ copies
in $L$, it follows that $|X|\le b_0e(H[S])$. Using
$e(H[S])\le m(H)|S|$ and $m(H)\le a/b=a_0/b_0$, we obtain
\[
    |X|\le b_0m(H)|S|\le a_0|S|.
\]
		By the construction of $B$ and the definition of $S$,
\[
    N_B(X)
    =\bigcup_{e^{(\ell)}\in X}\{v^{(k)}:v\in e,\ k\in[a_0]\}
    =\{v^{(k)}:v\in S,\ k\in[a_0]\}.
\]
Hence $|X|\le a_0|S|=|N_B(X)|$, as required.
		Therefore, $B$ has a matching $M_0$ covering $L$.

		We next construct a bipartite multigraph $B'$ from $M_0$.
		Since $b_0<a_0(r-1)$, for each $e\in E(H)$ we may choose
		a partition $\mathcal P_e$ of
		$\{e^{(1)},\ldots,e^{(b_0)}\}\subseteq L$ with
		$|\mathcal P_e|\le r-1$ and $|P|\le a_0$ for every
		$P\in\mathcal P_e$.
		Let $\bigcup_{e\in E(H)}\mathcal P_e$ and $V$ be the parts of $B'$.
		For each $e^{(\ell)}v^{(k)}\in M_0$, add one edge $Pv$ to $B'$,
		where $P$ is the unique part of $\mathcal P_e$ containing
		$e^{(\ell)}$.

		Each vertex of $L$ is incident with exactly one edge of $M_0$,
		while each vertex of $R$ is incident with at most one.
		Therefore, for every $P\in\bigcup_{e\in E(H)}\mathcal P_e$,
		\begin{equation}\label{eq:cover-part-degree}
		    d_{B'}(P)=|P|\le a_0.
		\end{equation}
		Each $v\in V$ has $a_0$ copies in $R$, so $d_{B'}(v)\le a_0$.
		Thus $\Delta(B')\le a_0$.
		By K\"onig's edge colouring theorem, $B'$ admits a proper edge
		colouring $\phi\colon E(B')\to[a_0]$.

		For each $j\in[a_0]$, let $B'_j$ be the spanning subgraph of $B'$
		with edge set $\{f\in E(B'):\phi(f)=j\}$.
		For each $e\in E(H)$, define
		\[
		S_j(e)=N_{B'_j}(\mathcal P_e)
		=\bigcup_{P\in\mathcal P_e}N_{B'_j}(P).
		\]
		The construction of $B'$ ensures that $S_j(e)\subseteq e$.
		Since $\phi$ is a proper edge colouring, $\Delta(B'_j)\le1$.
		Hence $|N_{B'_j}(P)|=d_{B'_j}(P)\le1$ for every
		$P\in\bigcup_{e\in E(H)}\mathcal P_e$.
		For distinct $P,Q\in\bigcup_{e\in E(H)}\mathcal P_e$, we also have
		$N_{B'_j}(P)\cap N_{B'_j}(Q)=\emptyset$.
		It follows that, for every $e\in E(H)$ and $j\in[a_0]$,
		\begin{equation}\label{eq:cover-S-size}
		    |S_j(e)|=\sum_{P\in\mathcal P_e}d_{B'_j}(P)
		    \le|\mathcal P_e|\le r-1.
		\end{equation}
		Using~\eqref{eq:cover-part-degree} and summing the equality
		in~\eqref{eq:cover-S-size} over all colours, we obtain, for every
		$e\in E(H)$,
		\begin{equation}\label{EQ:bound-S-j-(e)=b0}
		    \begin{aligned}
		        \sum_{j=1}^{a_0}|S_j(e)|
		        =\sum_{P\in\mathcal P_e}\sum_{j=1}^{a_0}d_{B'_j}(P)
		        =\sum_{P\in\mathcal P_e}d_{B'}(P)
		        =\sum_{P\in\mathcal P_e}|P|=b_0.
		    \end{aligned}
		\end{equation}
		Moreover, for distinct $e,f\in E(H)$, the sets $\mathcal P_e$ and
		$\mathcal P_f$ are disjoint. Thus, for every $j\in[a_0]$,
		\begin{equation}\label{eq:cover-S-disjoint}
		    S_j(e)\cap S_j(f)=\emptyset.
		\end{equation}

		We proceed to construct the graphs $F_1,\ldots,F_a$.
		For each colour $j\in[a_0]$, we construct the $2r$ graphs
		$F_{2r(j-1)+1},\ldots,F_{2rj}$, for a total of $2ra_0=a$ graphs.
		For each $e\in E(H)$, we first use $S_j(e)$ to define the sets
		$J_i(e)\subseteq e$ for $2r(j-1)<i\le2rj$ as follows.
		By~\eqref{eq:cover-S-size}, we have $0\le|S_j(e)|\le r-1$.
		If $S_j(e)=\emptyset$, set $J_i(e)=\emptyset$ for every such $i$.
		If $|S_j(e)|=r-1$, set $J_i(e)=e$ for every such $i$.
		Otherwise, $1\le|S_j(e)|\le r-2$, so
		$|e\setminus S_j(e)|\ge2$.
		Choose distinct $y_j^0(e),y_j^1(e)\in e\setminus S_j(e)$ and define
		\begin{equation*}
		    J_i(e)=
		    \begin{cases}
		        S_j(e)\cup\{y_j^0(e)\},&i\text{ odd},\\
		        S_j(e)\cup\{y_j^1(e)\},&i\text{ even}.
		    \end{cases}
		\end{equation*}
        For every $e\in E(H)$, $j\in[a_0]$ and
		$2r(j-1)<i\le2rj$, the sets satisfy
		\begin{equation}\label{eq:cover-J-size}
		    S_j(e)\subseteq J_i(e)\subseteq e,
		    \qquad
		    |J_i(e)|=
		    \begin{cases}
		        0,&S_j(e)=\emptyset,\\
		        |S_j(e)|+1,&S_j(e)\ne\emptyset.
		    \end{cases}
		\end{equation}
		In particular, $|J_i(e)|\ne1$, and $J_i(e)=\emptyset$ if and
		only if $S_j(e)=\emptyset$.
        
        For each $i\in[a]$, let $F_i$ be the graph on $V$ with edge set
\begin{equation}\label{eq:cover-F-definition}
    E(F_i)=\bigcup_{e\in E(H)}\binom{J_i(e)}{2}.
\end{equation}
		Each nonempty $J_i(e)$ therefore induces a clique in $F_i$.
        Then we sum over the $2r$ sets
		associated with each colour.
		By~\eqref{EQ:bound-S-j-(e)=b0} and~\eqref{eq:cover-J-size},
		for every $e\in E(H)$ we have
		\[
		\begin{aligned}
		    \sum_{\substack{i\in[a]\\J_i(e)\ne\emptyset}}(|J_i(e)|-1)
		    =\sum_{j=1}^{a_0}
		    \sum_{\substack{2r(j-1)<i\le2rj\\J_i(e)\ne\emptyset}}
		    (|J_i(e)|-1)
		    =2r\sum_{j=1}^{a_0}|S_j(e)|=2rb_0=b.
		\end{aligned}
		\]
		This proves~(\ref{it:cover-cliques}).\\

		To prove~(\ref{it:cover-separators}), fix $i\in[a]$ and let $j\in[a_0]$ satisfy
		$2r(j-1)<i\le2rj$.
		We construct an auxiliary bipartite graph $B_i$ to obtain
		balanced separators in $F_i$.
		For each $e\in E(H)$ with $J_i(e)\ne\emptyset$, introduce a
		distinct new vertex $z_e\notin V$, and let
		$Z_i=\{z_e:e\in E(H),\ J_i(e)\ne\emptyset\}$.
		Define $B_i$ by
		\[
		V(B_i)=V\cup Z_i,
		\qquad
		E(B_i)=\{vz_e:z_e\in Z_i,\ v\in J_i(e)\}.
		\]
		For every $z_e\in Z_i$, we have
		\begin{equation}\label{eq:cover-incidence-degree}
		    N_{B_i}(z_e)=J_i(e),
		    \qquad d_{B_i}(z_e)=|J_i(e)|\le r.
		\end{equation}
		By~\eqref{eq:cover-F-definition} and~\eqref{eq:cover-incidence-degree},
		\begin{equation}\label{eq:cover-clique-neighbourhoods}
		    E(F_i)=\bigcup_{z\in Z_i}\binom{N_{B_i}(z)}2.
		\end{equation}

		We claim that $B_i$ is a pseudoforest.
		Indeed, let $C$ be a component of $B_i$.
		Then $C$ is bipartite with two parts $V(C)\cap V$
		and $V(C)\cap Z_i$.
		For each $z_e\in V(C)\cap Z_i$, every vertex of $J_i(e)$
		is adjacent to $z_e$ in $B_i$ and therefore lies in $C$.
		Hence $S_j(e)\subseteq J_i(e)\subseteq V(C)\cap V$.
		Since the sets $S_j(e)$ are pairwise disjoint for fixed $j$,
		we obtain
		\begin{equation}\label{eq:component-S-count}
		    \sum_{z_e\in V(C)\cap Z_i}|S_j(e)|\le|V(C)\cap V|.
		\end{equation}

		Each edge of $C$ has exactly one endpoint in $V(C)\cap Z_i$,
		so $e(C)=\sum_{z_e\in V(C)\cap Z_i}d_C(z_e)$.
		By~\eqref{eq:cover-J-size}, every $z_e\in V(C)\cap Z_i$
		satisfies $d_C(z_e)=|J_i(e)|=|S_j(e)|+1$.
		Using~\eqref{eq:component-S-count}, we obtain
		\[
		\begin{aligned}
		    e(C)
		    =\sum_{z_e\in V(C)\cap Z_i}\bigl(|S_j(e)|+1\bigr)
		    \le|V(C)\cap V|+|V(C)\cap Z_i|=v(C).
		\end{aligned}
		\]
		Since $C$ is connected, $e(C)\le v(C)$ implies that $C$ contains
		at most one cycle. Hence $B_i$ is a pseudoforest.

		To prove that $F_i\in\mathcal F_{2r}$, fix $X\subseteq V$
		such that $F_i[X]$ is connected, and let $w:X\to[0,\infty)$
		be a vertex weight function.
		It suffices to find $S\subseteq X$ with $|S|\le2r$ such that
		every component of $F_i[X\setminus S]$ has weight at most $w(X)/2$.
		If $w(X)=0$, take $S=\emptyset$. Then every component of $F_i[X\setminus S]$ has weight $0=w(X)/2$.

		Suppose that $w(X)>0$.
		By~\eqref{eq:cover-clique-neighbourhoods}, for each
		$uv\in E(F_i[X])$ there exists $z\in Z_i$ such that
		$uzv$ is a path in $B_i[X\cup Z_i]$.
		The connectedness of $F_i[X]$ therefore implies that all
		vertices of $X$ lie in a common component $T$ of $B_i[X\cup Z_i]$.
		As a connected subgraph of the pseudoforest $B_i$, the graph $T$
		is a tree or a unicyclic graph.
		Extend $w$ to $X\cup Z_i$ by setting $w(z)=0$ for every $z\in Z_i$.
		Since $X\subseteq V(T)\subseteq X\cup Z_i$, we have
		\begin{equation}\label{eq:cover-T-weight}
		    V(T)\cap V=X,
		    \qquad w(T)=w(X).
		\end{equation}

		To obtain a balanced separator in $F_i[X]$, we first find a
		balanced separator in $T$ and then replace each deleted vertex
		of $Z_i$ by its neighbours in $X$.
		We claim that there exists $Y\subseteq V(T)$ with $|Y|\le2$
		such that every component $C$ of $T-Y$ satisfies
		\begin{equation}\label{eq:cover-balanced-Y}
		    w(C)\le w(T)/2.
		\end{equation}
		Suppose first that $T$ is a tree.
		Fix a root $t$ and, for each $v\in V(T)$, let $T_v$ be the
		subtree induced by $v$ and its descendants.
		Since $w(T_t)=w(T)>w(T)/2$, we may choose $u\in V(T)$ of
		maximum depth subject to $w(T_u)>w(T)/2$.
		Each component of $T-u$ is either $T_v$ for a child $v$ of $u$
		or, if $u\ne t$, the subtree $T-V(T_u)$.
		The choice of $u$ implies $w(T_v)\le w(T)/2$ for every child
		$v$ of $u$, while
		$w(T-V(T_u))=w(T)-w(T_u)<w(T)/2$.
		Taking $Y=\{u\}$, we have $|Y|=1$, and every component
		of $T-Y$ satisfies~\eqref{eq:cover-balanced-Y}.

		Suppose next that $T$ is unicyclic.
		Choose a vertex $v$ on its unique cycle.
		The graph $T-v$ is a forest, and
		$w(T-v)=w(T)-w(v)\le w(T)$.
		Hence at most one component of $T-v$ has weight greater
		than $w(T)/2$.
		If no such component exists, take $Y=\{v\}$.
		Otherwise, let $C_0$ be the unique component with
		$w(C_0)>w(T)/2$.
		Applying the tree case to $C_0$, we obtain $u\in V(C_0)$
		such that each component $C$ of $C_0-u$ satisfies
		$w(C)\le w(C_0)/2\le w(T)/2$.
		Set $Y=\{v,u\}$.
		Every component of $T-Y$ is either a component of $C_0-u$
		or a component of $T-v$ distinct from $C_0$.
		Thus $|Y|\le2$, and every component of $T-Y$
		satisfies~\eqref{eq:cover-balanced-Y}.

		Define $S\subseteq X$ by
\[
    S=(Y\cap X)\cup
    \bigcup_{z\in Y\cap Z_i}\bigl(N_{B_i}(z)\cap X\bigr).
\]
		Using~\eqref{eq:cover-incidence-degree} and $|Y|\le 2$, we obtain
		\begin{equation}\label{eq:cover-separator-size}
		    |S|\le |Y\cap X| + \sum_{z\in Y\cap Z_i}d_{B_i}(z) \le|Y\cap X|+r|Y\cap Z_i|\le r|Y|\le2r.
		\end{equation}
		
		We assert that for every component $K$ of $F_i[X\setminus S]$,
		there exists a component $C$ of $T-Y$ such that
		$V(K)\subseteq V(C)$.
		Indeed, fix a component $K$ of $F_i[X\setminus S]$.
		Since $Y\cap X\subseteq S$ and $X\subseteq V(T)$, we have
		$V(K)\subseteq X\setminus S\subseteq V(T)\setminus Y$.
		By~\eqref{eq:cover-clique-neighbourhoods}, for every edge
		$uv\in E(K)$ there exists $z\in Z_i$ adjacent in $B_i$
		to both $u$ and $v$.
		Since $u\in V(T)$ and $T$ is a component of $B_i[X\cup Z_i]$,
		we have $z\in V(T)$.
		If $z\in Y$, then $u\in N_{B_i}(z)\cap X\subseteq S$,
		contrary to $u\notin S$.
		Thus $uzv$ is a path in $T-Y$.
		Since $K$ is connected, all vertices of $K$ lie in a single component
of $T-Y$, as asserted.

		For each component $K$ of $F_i[X\setminus S]$, choose a component
$C$ of $T-Y$ such that $V(K)\subseteq V(C)$.
		By~\eqref{eq:cover-T-weight}, \eqref{eq:cover-balanced-Y}
		and the nonnegativity of $w$, we obtain
		$w(K)\le w(C)\le w(T)/2=w(X)/2$.
		As $X$ and $w$ were arbitrary, \eqref{eq:cover-separator-size}
		and the weight estimate imply $F_i\in\mathcal F_{2r}$.
		The argument applies to every $i\in[a]$, proving~(\ref{it:cover-separators}).

		Finally, we construct $\vec{D}$ and verify~(\ref{it:cover-digraph}).
		Define a digraph $\vec{D}$ on $V$ by
		\[
		    A(\vec{D})=
		    \bigcup_{\substack{j\in[a_0]\\e\in E(H)}}
		    \{(v,u):v\in S_j(e),\ u\in e\setminus\{v\}\}.
\]
		Fix $v\in V$.
		By~\eqref{eq:cover-S-disjoint}, for each $j\in[a_0]$ there is
		at most one hyperedge $e\in E(H)$ with $v\in S_j(e)$.
		For such a hyperedge, $v\in e$ and $|e\setminus\{v\}|=r-1$.
		It follows from the construction of $\vec D$ that
\[
    d_{\vec D}^+(v)
    \le \sum_{j=1}^{a_0}
        \sum_{\substack{e\in E(H)\\v\in S_j(e)}} |e\setminus\{v\}|
    \le a_0(r-1).
\]
		Therefore, $\Delta^+(\vec{D})\le a_0(r-1)=a(r-1)/(2r)$.

		It remains to verify the arc condition in~(\ref{it:cover-digraph}).
		Fix $e\in E(H)$ and $v\in\bigcap_{i=1}^aJ_i(e)$.
		By the construction of $\vec D$, it suffices to find $j\in[a_0]$
such that $v\in S_j(e)$.
		Every $J_i(e)$ is nonempty, so~\eqref{eq:cover-J-size} implies
		$|S_j(e)|\ge1$ for every $j\in[a_0]$.
		By~\eqref{EQ:bound-S-j-(e)=b0} and $b<a(r-1)$, we have
		$\sum_{j=1}^{a_0}|S_j(e)|=b_0<a_0(r-1)$.
		Hence there exists $j\in[a_0]$ such that $1\le |S_j(e)|\le r-2$.
		By the definition of $J_i(e)$ and the distinctness of
		$y_j^0(e)$ and $y_j^1(e)$,
		\[
		\begin{aligned}
		    J_{2r(j-1)+1}(e)\cap J_{2r(j-1)+2}(e)
		    =\bigl(S_j(e)\cup\{y_j^0(e)\}\bigr)
		    \cap\bigl(S_j(e)\cup\{y_j^1(e)\}\bigr)
		    =S_j(e).
		\end{aligned}
		\]
		As $v\in\bigcap_{i=1}^aJ_i(e)$, we have $v\in S_j(e)$.
		By the construction of $\vec D$, we then have $(v,u)\in A(\vec D)$
for every $u\in e\setminus\{v\}$.
		This proves~(\ref{it:cover-digraph}) and completes the proof.
	\end{proof}
	
	

The next lemma provides the required weight function.


    \begin{lemma}\label{lem:deletion}
Let $a,s\ge1$ and $R\ge0$ be integers.
Let $F_1,\ldots,F_a\in\mathcal F_s$ be $n$-vertex graphs
on a common vertex set $V$, and let $\vec D$ be a digraph on $V$.
Let $\lambda_0>\cdots>\lambda_R=1$ be real numbers,
and let $\tau_j>0$ for $0\le j<R$.
Suppose that $2\Delta^+(\vec D)\lambda_{j+1}\le\lambda_j$
for $0\le j<R$ and
$\sum_{0\le j<R}\lambda_j/\tau_j\le1/(4as)$.
Then there exists $w:V\to\{\lambda_0,\ldots,\lambda_R\}$
satisfying:
\begin{enumerate}
    \renewcommand{\theenumi}{\roman{enumi}}
    \renewcommand{\labelenumi}{(\theenumi)}
    \setlength{\itemsep}{0pt}
    \item\label{it:deletion-weight}
    $w(V)\le2n$.
    \item\label{it:deletion-components}
    For $i\in[a]$ and $0\le j<R$,
    every component $T$ of $F_i[\{v\in V:w(v)<\lambda_j\}]$
    satisfies $w(T)\le2\tau_j$.
    \item\label{it:deletion-arcs}
    For every $(v,u)\in A(\vec D)$ and $0\le j<R$,
    if $w(v)=\lambda_j$, then $w(u)\ge\lambda_{j+1}$.
\end{enumerate}
\end{lemma}
	
	\begin{proof}
		\displaywidowpenalty=10000
		Let $F_1,\ldots,F_a\in\mathcal F_s$ be graphs on a common vertex
		set $V$ with $|V|=n$, and let $\vec{D}$ be a digraph on $V$.
		If $R=0$, set $w\equiv1$.
		Then $w$ trivially satisfies~(\ref{it:deletion-weight})--(\ref{it:deletion-arcs}).
		We may therefore assume that $R\ge1$.

		We use an auxiliary function to control the total weight.
		For $w:V\to[0,\infty)$ and
		$(i,j)\in[a]\times\{0,\ldots,R-1\}$, let $\Comp_{i,j}(w)$
		denote the set of components of
		$F_i[\{v\in V:w(v)<\lambda_j\}]$.
		Define
		\begin{equation*}\label{eq:component-excess}
		    \Phi_{i,j}(w)=
		    \sum_{T\in\Comp_{i,j}(w)}\max\{w(T)-\tau_j,0\},
		\end{equation*}
		and set
		\begin{equation*}\label{eq:weight-potential}
		    \Psi(w)=w(V)+4s\sum_{i=1}^a\sum_{0\le j<R}
		    \frac{\lambda_j}{\tau_j}\Phi_{i,j}(w).
		\end{equation*}
		Every $\Phi_{i,j}(w)$ is nonnegative, so $w(V)\le\Psi(w)$.
		It therefore suffices to construct $w$ satisfying~(\ref{it:deletion-components}),
(\ref{it:deletion-arcs})
		and $\Psi(w)\le2n$.

		Starting from $w_0\equiv1$, we inductively construct
		$w_t:V\to\{\lambda_0,\ldots,\lambda_R\}$ satisfying~(\ref{it:deletion-arcs})
		and $\Psi(w_t)\le2n$.
		We stop when $w_t$ satisfies~(\ref{it:deletion-components}).
		Otherwise, we construct $w_{t+1}$ satisfying~(\ref{it:deletion-arcs}) and
		$\Psi(w_{t+1})\le\Psi(w_t)$, with
		$w_{t+1}(v)\ge w_t(v)$ for every $v\in V$ and strict
		inequality for at least one vertex.

		We first verify the properties of $w_0$.
		Since $w_0(v)=\lambda_R<\lambda_j$ for every $v\in V$
		and $0\le j<R$, condition~(\ref{it:deletion-arcs}) holds.
		For each $(i,j)\in[a]\times\{0,\ldots,R-1\}$, the components in
$\Comp_{i,j}(w_0)$ have pairwise disjoint vertex sets.
Since $\max\{w_0(T)-\tau_j,0\}\le w_0(T)$ for every
$T\in\Comp_{i,j}(w_0)$, we obtain
$\Phi_{i,j}(w_0)\le\sum_{T\in\Comp_{i,j}(w_0)}w_0(T)\le w_0(V)=n$.
		By the definition of $\Psi$ and the hypothesis
$\sum_{0\le j<R}\lambda_j/\tau_j\le 1/(4as)$, we obtain
		\begin{equation}\label{eq:initial-potential}
		    \Psi(w_0)
		    \le n+4asn\sum_{0\le j<R}\frac{\lambda_j}{\tau_j}
		    \le2n.
		\end{equation}

		\Needspace{8\baselineskip}
		The next claim controls the change in $\Phi_{h,k}$
		when vertex weights increase.
		\begin{claim}\label{cl:excess-increase}
			Let $f,g:V\to[0,\infty)$ satisfy
			$f(v)\le g(v)$ for every $v\in V$.
			For every $h\in[a]$ and $k\in\{0,\ldots,R-1\}$, we have
			$\Phi_{h,k}(g)-\Phi_{h,k}(f)\le g(V)-f(V)$.
		\end{claim}

		\begin{proof}
			Fix $h\in[a]$ and $k\in\{0,\ldots,R-1\}$.
			Since
			$\{v\in V:g(v)<\lambda_k\}\subseteq
			\{v\in V:f(v)<\lambda_k\}$,
			every component in $\Comp_{h,k}(g)$ is contained in
			a unique component in $\Comp_{h,k}(f)$.
			For each $C\in\Comp_{h,k}(f)$, let $\mathcal T_C$ denote the set
			of components $T\in\Comp_{h,k}(g)$ with $V(T)\subseteq V(C)$.
			The components in $\mathcal T_C$ have pairwise disjoint vertex sets.
			Using the nonnegativity of $g$, the positivity of $\tau_k$
			and $f(C)\le g(C)$, we obtain
			\begin{align}
			    \sum_{T\in\mathcal T_C}
			    \max\{g(T)-\tau_k,0\}
			    &\le\max\left\{
			    \sum_{T\in\mathcal T_C}
			    g(T)-\tau_k,0\right\}
			    \le\max\{g(C)-\tau_k,0\}\notag\\
			    &\le\max\{f(C)-\tau_k,0\}+g(C)-f(C).
                \label{eq:component-excess-comparison}
			\end{align}

			Since $f\le g$, each $T\in\Comp_{h,k}(g)$ belongs to $\mathcal T_C$
for a unique $C\in\Comp_{h,k}(f)$. The vertex sets of the components
in $\Comp_{h,k}(f)$ partition $\{v\in V:f(v)<\lambda_k\}$.
Using the definition of $\Phi_{h,k}$ and the fact that
$g(v)-f(v)\ge0$ for every $v\in V$, we obtain
			\[
			\begin{aligned}
			    \Phi_{h,k}(g)-\Phi_{h,k}(f)
			    &=\sum_{C\in\Comp_{h,k}(f)}
			    \left[
			    \sum_{T\in\mathcal T_C}
			    \max\{g(T)-\tau_k,0\}
			    -\max\{f(C)-\tau_k,0\}
			    \right]\\
			    &\overset{\eqref{eq:component-excess-comparison}}{\le}\sum_{C\in\Comp_{h,k}(f)}\bigl(g(C)-f(C)\bigr)
			    =\sum_{\substack{v\in V:\\f(v)<\lambda_k}}
			    \bigl(g(v)-f(v)\bigr)
			    \le g(V)-f(V).
			\end{aligned}
			\]
			This proves the claim.
		\end{proof}

		\Needspace{8\baselineskip}
		We next show that the construction can continue whenever~(\ref{it:deletion-components}) fails.
		\begin{claim}\label{cl:weight-improvement}
			Suppose that $w_t:V\to\{\lambda_0,\ldots,\lambda_R\}$
satisfies~(\ref{it:deletion-arcs}) but not~(\ref{it:deletion-components}).
Then there exists $w_{t+1}:V\to\{\lambda_0,\ldots,\lambda_R\}$
satisfying~(\ref{it:deletion-arcs}) and $\Psi(w_{t+1})\le\Psi(w_t)$, where
$w_{t+1}(v)\ge w_t(v)$ for every $v\in V$,
with strict inequality for at least one vertex.
		\end{claim}

		\begin{proof}
			Since $w_t$ does not satisfy~(\ref{it:deletion-components}), there exist
			$(i,j)\in[a]\times\{0,\ldots,R-1\}$ and
			$T\in\Comp_{i,j}(w_t)$ with $w_t(T)>2\tau_j$.
			Fix such a pair $(i,j)$ and component $T$.
			As $F_i\in\mathcal F_s$ and $T$ is a connected induced
			subgraph of $F_i$, there exists a balanced separator
			$S\subseteq V(T)$ of size at most $s$ with respect to $w_t$.
			Thus every component $C$ of $T-S$ satisfies
			$w_t(C)\le w_t(T)/2$.
			If $S=\emptyset$, then $T-S=T$, so
			$w_t(T)\le w_t(T)/2$, contradicting $w_t(T)>2\tau_j>0$.
			Hence $S\ne\emptyset$.

			We estimate $\Phi_{i,j}(w_{t+1})-\Phi_{i,j}(w_t)$ in two steps,
			using an intermediate weight function $\bar w_t$.
			First, we increase the weights on $S$ to ensure
			$\Phi_{i,j}(\bar w_t)-\Phi_{i,j}(w_t)\le-\tau_j$.
			Define
			\begin{equation*}
			    \bar w_t(v)=
			    \begin{cases}
			        \lambda_j,&v\in S,\\
			        w_t(v),&v\in V\setminus S.
			    \end{cases}
			\end{equation*}
			Since $S\subseteq V(T)$, we have $w_t(v)<\lambda_j$ for every $v\in S$.
It follows from the definition of $\bar w_t(v)$ that
			\[
			\{v\in V:\bar w_t(v)<\lambda_j\}
			=\{v\in V:w_t(v)<\lambda_j\}\setminus S.
			\]
			Consequently, $\Comp_{i,j}(\bar w_t)$ is obtained from
			$\Comp_{i,j}(w_t)$ by replacing $T$ with the components of $T-S$.

			For every component $C$ of $T-S$, we have
$0\le\bar w_t(C)=w_t(C)\le w_t(T)/2$.
Since $0<2\tau_j/w_t(T)<1$, it follows that
\[
    \max\{w_t(C)-\tau_j,0\}
    \le\left(1-\frac{2\tau_j}{w_t(T)}\right)w_t(C).
\]
Summing over all components $C$ of $T-S$ and using
$w_t(T-S)\le w_t(T)$, we obtain
			\begin{align}
			    \Phi_{i,j}(\bar w_t)-\Phi_{i,j}(w_t)
			    &=\sum_C
			    \max\{w_t(C)-\tau_j,0\}
			    -\bigl(w_t(T)-\tau_j\bigr)\notag\\
			    &\le\left(1-\frac{2\tau_j}{w_t(T)}\right)w_t(T-S)
			    -\bigl(w_t(T)-\tau_j\bigr)
			    \le-\tau_j.
			    \label{eq:excess-decrease}
			\end{align}

			We next extend the weight update along directed paths from $S$ in
$\vec{D}$ to obtain a weight function $w_{t+1}\ge\bar w_t$ that
satisfies~(\ref{it:deletion-arcs}).
			We will use Claim~\ref{cl:excess-increase} to estimate
			$\Phi_{i,j}(w_{t+1})-\Phi_{i,j}(\bar w_t)$.
			For $v\in V$, let $\operatorname{dist}_S(v)$ denote the length of
a shortest directed path in $\vec D$ from a vertex of $S$ to $v$.
If no such path exists, set $\operatorname{dist}_S(v)=\infty$.
			Define
			\begin{equation*}
			    w_{t+1}(v)=
			    \begin{cases}
			        \max\{w_t(v),\lambda_{j+\operatorname{dist}_S(v)}\},
			        &\operatorname{dist}_S(v)\le R-j,\\
	    w_t(v),&\operatorname{dist}_S(v)>R-j.
			    \end{cases}
			\end{equation*}
			For $v\in S$, we have $\operatorname{dist}_S(v)=0$ and $w_t(v)<\lambda_j$,
			so $w_{t+1}(v)=\bar w_t(v)=\lambda_j>w_t(v)$.
			For $v\in V\setminus S$, we have
			$w_{t+1}(v)\ge w_t(v)=\bar w_t(v)$.
			Hence $w_{t+1}(v)\ge\bar w_t(v)\ge w_t(v)$ for every $v\in V$,
			and at least one weight strictly increases because $S\ne\emptyset$.
			The definition also ensures that
			$w_{t+1}(v)\in\{\lambda_0,\ldots,\lambda_R\}$ for every $v\in V$.

			To verify~(\ref{it:deletion-arcs}), fix $(v,u)\in A(\vec{D})$ and
			$k\in\{0,\ldots,R-1\}$ with $w_{t+1}(v)=\lambda_k$.
			If $w_t(v)=\lambda_k$, condition~(\ref{it:deletion-arcs}) for $w_t$ implies
			$w_{t+1}(u)\ge w_t(u)\ge\lambda_{k+1}$.
			Otherwise, $w_t(v)<\lambda_k$.
			By the definition of $w_{t+1}$, we have $\operatorname{dist}_S(v)\le R-j$
and $\lambda_k=\lambda_{j+\operatorname{dist}_S(v)}$.
			The distinctness of $\lambda_0,\ldots,\lambda_R$ implies
			$k=j+\operatorname{dist}_S(v)$.
			Since $(v,u)\in A(\vec{D})$ and $k<R$,
			\[
			\operatorname{dist}_S(u)\le \operatorname{dist}_S(v)+1=k-j+1\le R-j.
			\]
			Since $\lambda_0>\cdots>\lambda_R$, the definition of $w_{t+1}$ gives
$w_{t+1}(u)\ge\lambda_{j+\operatorname{dist}_S(u)}\ge\lambda_{k+1}$.
			Thus $w_{t+1}$ satisfies~(\ref{it:deletion-arcs}).

			We now estimate
			$\delta=w_{t+1}(V)-w_t(V)\ge0$.
			For $1\le\ell\le R-j$ and $v\in V$ with $\operatorname{dist}_S(v)=\ell$,
			there exists $u\in V$ with $\operatorname{dist}_S(u)=\ell-1$
			and $(u,v)\in A(\vec{D})$.
			Each such $u$ has at most $\Delta^+(\vec{D})$ outneighbours.
			Using
			$\Delta^+(\vec{D})\lambda_{j+\ell}\le\lambda_{j+\ell-1}/2$,
			we obtain
			\[
			\begin{aligned}
			    \bigl|\{v\in V:\operatorname{dist}_S(v)=\ell\}\bigr|\lambda_{j+\ell}
			    &\le\Delta^+(\vec{D})
			    \bigl|\{v\in V:\operatorname{dist}_S(v)=\ell-1\}\bigr|\lambda_{j+\ell}\\
			    &\le\frac12
			    \bigl|\{v\in V:\operatorname{dist}_S(v)=\ell-1\}\bigr|\lambda_{j+\ell-1}.
			\end{aligned}
			\]
			Since $\{v\in V:\operatorname{dist}_S(v)=0\}=S$, repeated application of
			the preceding inequality yields
			\begin{equation}\label{eq:distance-layer-bound}
			    \bigl|\{v\in V:\operatorname{dist}_S(v)=\ell\}\bigr|\lambda_{j+\ell}
			    \le2^{-\ell}|S|\lambda_j
			    \qquad(0\le\ell\le R-j).
			\end{equation}

			For every $v\in V$ with $\operatorname{dist}_S(v)\le R-j$, the definition
of $w_{t+1}$ gives
$0\le w_{t+1}(v)-w_t(v)\le\lambda_{j+\operatorname{dist}_S(v)}$.
			If $\operatorname{dist}_S(v)>R-j$, then $w_{t+1}(v)=w_t(v)$.
			Using~\eqref{eq:distance-layer-bound},
			$\sum_{\ell=0}^{R-j}2^{-\ell}\le2$ and $|S|\le s$, we obtain
			    \begin{align}
			        \delta
			        &=\sum_{\ell=0}^{R-j}
			        \sum_{\substack{v\in V:\\\operatorname{dist}_S(v)=\ell}}
			        \bigl(w_{t+1}(v)-w_t(v)\bigr)
			        \le\sum_{\ell=0}^{R-j}
			        \bigl|\{v\in V:\operatorname{dist}_S(v)=\ell\}\bigr|\lambda_{j+\ell}\notag\\
			        &\le|S|\lambda_j\sum_{\ell=0}^{R-j}2^{-\ell}
			        \le2s\lambda_j.
                    \label{eq:weight-increase-bound}
			    \end{align}

We claim that for every $(h,k)\in[a]\times\{0,\ldots,R-1\}$, the following inequality holds: 
			\begin{equation}\label{eq:excess-update}
			    \Phi_{h,k}(w_{t+1})-\Phi_{h,k}(w_t)
			    \le
			    \begin{cases}
			        \delta-\tau_j,&(h,k)=(i,j),\\
			        \delta,&(h,k)\ne(i,j).
			    \end{cases}
			\end{equation}
			Indeed, for $(h,k)=(i,j)$, we apply Claim~\ref{cl:excess-increase}
to $\bar w_t\le w_{t+1}$ and use~\eqref{eq:excess-decrease} to obtain
\[
\begin{aligned}
    \Phi_{i,j}(w_{t+1})-\Phi_{i,j}(w_t)
    &=\bigl(\Phi_{i,j}(w_{t+1})-\Phi_{i,j}(\bar w_t)\bigr)
      +\bigl(\Phi_{i,j}(\bar w_t)-\Phi_{i,j}(w_t)\bigr)\\
    &\le w_{t+1}(V)-\bar w_t(V)-\tau_j
    \le \delta-\tau_j,
\end{aligned}
\]
where the last inequality follows from $\bar w_t(V)\ge w_t(V)$
and $\delta=w_{t+1}(V)-w_t(V)$.
			For $(h,k)\ne(i,j)$, Claim~\ref{cl:excess-increase}
			applied to $w_t\le w_{t+1}$ implies
			$\Phi_{h,k}(w_{t+1})-\Phi_{h,k}(w_t)\le\delta$.

			Using the definition of $\Psi$ and the hypothesis
$\sum_{0\le k<R}\lambda_k/\tau_k\le 1/(4as)$, we obtain
			\begin{align*}
			    \Psi(w_{t+1})-\Psi(w_t)
			    &=\delta+4s\sum_{h=1}^a\sum_{0\le k<R}
			    \frac{\lambda_k}{\tau_k}
			    \bigl(\Phi_{h,k}(w_{t+1})-\Phi_{h,k}(w_t)\bigr)\\
			    &\overset{\eqref{eq:excess-update}}{\le}\delta+4s\left[
			    \frac{\lambda_j}{\tau_j}(\delta-\tau_j)
			    +\delta\sum_{\substack{(h,k)\ne(i,j): \\h\in[a],\,0\le k<R}}
			    \frac{\lambda_k}{\tau_k}\right]\\
			    &=\left(1+4as\sum_{0\le k<R}
			    \frac{\lambda_k}{\tau_k}\right)\delta-4s\lambda_j
			    \le2\delta-4s\lambda_j\overset{\eqref{eq:weight-increase-bound}}{\le}0.
			\end{align*}
			This proves the claim.
		\end{proof}

		Whenever $w_t$ fails~(\ref{it:deletion-components}), apply
Claim~\ref{cl:weight-improvement} to obtain $w_{t+1}$.
At each step, $w_{t+1}$ satisfies~(\ref{it:deletion-arcs}) and
$\Psi(w_{t+1})\le\Psi(w_t)$. Thus, by~\eqref{eq:initial-potential},
we have $\Psi(w_t)\le\Psi(w_0)\le 2n$ for every $t$.

		Each vertex weight is nondecreasing and takes values in
		$\{\lambda_0,\ldots,\lambda_R\}$, so it strictly increases
		at most $R$ times.
		Each step strictly increases at least one vertex weight.
		Thus, after $t$ steps,
		\[
		\begin{aligned}
		    t
		    \le\sum_{k=1}^{t}
		    \bigl|\{v\in V:w_k(v)>w_{k-1}(v)\}\bigr|
		    =\sum_{v\in V}
		    \bigl|\{k\in[t]:w_k(v)>w_{k-1}(v)\}\bigr|
		    \le nR.
		\end{aligned}
		\]
		Therefore, the construction terminates after at most $nR$ steps.

		At termination, let $w=w_t$. Then $w$ satisfies~(\ref{it:deletion-components})
by the stopping condition and~(\ref{it:deletion-arcs}) by construction.
Since $w(V)\le\Psi(w)$ by the definition of $\Psi$, the preceding
potential estimate gives $w(V)\le\Psi(w)\le\Psi(w_0)\le 2n$.
Thus~(\ref{it:deletion-weight}) also holds, completing the proof of the lemma.
	\end{proof}
	
	

We shall use the following lemma to construct an embedding
of each $H\in\HH^{(r)}_\rho(n)$ into the host $r$-graph. For $\boldsymbol{x}=(x_1,\ldots,x_d)
\in\mathbb R^d$, write
\[
    \|\boldsymbol{x}\|_1=\sum_{j=1}^d |x_j|
    \qquad\text{and}\qquad
    \|\boldsymbol{x}\|_\infty=\max_{1\le j\le d}|x_j|.
\]
\begin{lemma}[{Alon, Dodson, Jackson, McCarty, Nenadov and Southern~\cite[Corollary~4.2]{ADJMNS}}]\label{cor:balance}
		Let $t,d,k\ge1$ be integers and put $m=2^k$.
		Suppose that $\boldsymbol{v}_1,\ldots,\boldsymbol{v}_t\in\mathbb R^d$
		satisfy $\|\boldsymbol{v}_s\|_1\le1$ for every $s\in[t]$.
		There is a partition $[t]=I_1\cup\cdots\cup I_m$ into possibly empty
		parts such that
		\[
		\left\|\sum_{s\in I_p}\boldsymbol{v}_s
		-\frac1m\sum_{s=1}^{t}\boldsymbol{v}_s\right\|_\infty
		\le\sum_{h=0}^{k-1}2^{-h}<2
		\qquad(p\in[m]).
		\]
	\end{lemma}

An $(n,d,\lambda)$-graph is a $d$-regular graph on $n$ vertices in which
the absolute value of every nontrivial adjacency matrix eigenvalue is
at most $\lambda$.

\begin{lemma}[{Alon~\cite[Theorem~1.3]{AlonExpanders}}]\label{lem:alon-expander}
For every integer $d\ge3$, every real $\epsilon>0$ and all sufficiently large
$n\ge n_0(d,\epsilon)$, where $nd$ is even, there is an explicit
construction of an $(n,d,\lambda)$-graph with $\lambda\le 2\sqrt{d-1}+\epsilon$.
\end{lemma}

We next use Lemma~\ref{lem:alon-expander} and Hall's theorem to construct
a universal $r$-graph on exactly $n$ vertices.
The following lemma is inspired by an argument of Alon and
Capalbo~\cite[Section~5]{AC07}.
\begin{lemma}\label{lem:spanning-transfer}
Let $B$ be a positive integer and let $\mathcal H$ be a family of
$n$-vertex $r$-graphs. Suppose that an $r$-graph $\Gamma$ has a vertex partition $C_1,\ldots,C_m$
such that every $H\in\mathcal H$ admits an embedding $f:H\to \Gamma$ with
$1\le |f(V(H))\cap C_i|\le B$ for every $i\in[m]$.
Then there is an $n$-vertex $\mathcal H$-universal $r$-graph $U$
with $e(U)=O_{r,B}(e(\Gamma))$.
\end{lemma}
\begin{proof}
We may assume $\mathcal H\ne\varnothing$, so $m\le n\le Bm$.
Take $V(U)=[n]$. For each $j\in[m]$, let
$D_j=\{y\in[n]:y\equiv j\pmod m\}$ and set $b_j=|D_j|$.
The sets $D_1,\ldots,D_m$ partition $[n]$, and each $b_j$ is either
$\lfloor n/m\rfloor$ or $\lceil n/m\rceil$. Since $m\le n\le Bm$ and $B$ is an integer, both
$\lfloor n/m\rfloor$ and $\lceil n/m\rceil$ lie in $[1,B]$.
Hence $1\le b_j\le B$ for every $j\in[m]$. 

We first construct a bipartite graph $B^\ast$ with two parts
$\{C_1,\ldots,C_m\}$ and $\{D_1,\ldots,D_m\}$.
To define $E(B^\ast)$, set $\eta=1/(2B)$ and choose an even integer $d\ge4$ with
$2\sqrt{d-1}+1<\eta d$. For all sufficiently large $m$, Lemma~\ref{lem:alon-expander}
with $\epsilon=1$ gives an $(m,d,\lambda)$-graph on $[m]$ with
$\lambda\le 2\sqrt{d-1}+1$. Let $A$ be its adjacency matrix. Set $C_iD_j\in E(B^\ast)$ if and only if $A_{ij}>0$, and set
$M=A/d$. Since $A$ is symmetric, the nontrivial singular values of $M$
are at most $(2\sqrt{d-1}+1)/d<\eta$. For the remaining values of $m$,
take $B^\ast=K_{m,m}$, let $d=m$, and set $M_{ij}=1/m$
for all $i,j\in[m]$. Thus all nontrivial singular values of $M$ are zero
in this case. In both cases $B^\ast$ is $d$-regular with $d=O_B(1)$,
and every row and column of $M$ sums to one.

We now use $B^\ast$ to define $E(U)$. For each $\{u_1,\ldots,u_r\}\in E(\Gamma)$
with $u_k\in C_{i_k}$, include in $E(U)$ every $r$-set
$\{y_1,\ldots,y_r\}$ such that $y_k\in D_{j_k}$ and
$C_{i_k}D_{j_k}\in E(B^\ast)$ for each $k\in[r]$. Since each $C_{i_k}$
has $d$ neighbours and $|D_j|\le B$ for every $j$, there
are at most $dB$ choices for each $y_k$. Thus $e(U)\le(dB)^r e(\Gamma)$.

To prove that $U$ is universal for $\mathcal H$, fix $H\in\mathcal H$
and choose an embedding $f:H\to \Gamma$ such that
$a_i=|f(V(H))\cap C_i|$ lies in $[1,B]$ for every $i\in[m]$.
To match the vertices of $H$ to distinct vertices of $[n]$, let $B_f$
be the bipartite graph with two parts $V(H)$ and $[n]$ whose edge set is
defined as follows. For $v\in V(H)$ and $y\in[n]$ with $f(v)\in C_i$
and $y\in D_j$, we have $vy\in E(B_f)$ if and only if $C_iD_j\in E(B^\ast)$.

There exists a bijection $g:V(H)\to V(U)$ with $vg(v)\in E(B_f)$
for every $v\in V(H)$ if and only if $B_f$ has a perfect matching.
Since both parts of $B_f$ have size $n$, it suffices by Hall's theorem
to show that $|N_{B_f}(X)|\ge |X|$ for every $X\subseteq V(H)$.

Suppose, to the contrary, that some $X\subseteq V(H)$ satisfies
$|N_{B_f}(X)|<|X|$. Let $S=\{i\in[m]:f(X)\cap C_i\ne\varnothing\}$,
and let $T$ be the set of all $j\in[m]$ such that
$C_iD_j\notin E(B^\ast)$ for every $i\in S$.
By the definition of $B_f$, we have $N_{B_f}(X)=\bigcup_{j\notin T}D_j$.
Hence
$\sum_{i\in S}a_i\ge |X|>|N_{B_f}(X)|=\sum_{j\notin T}b_j$.
Since $\sum_i a_i=\sum_j b_j=n$, we also have
$\sum_{i\notin S}a_i<\sum_{j\in T}b_j$. Using
$1\le a_i,b_j\le B$, we obtain
\[
\begin{aligned}
 m-|T| &\le \sum_{j\notin T} b_j < \sum_{i\in S}a_i \le B|S|,\qquad
 m-|S| &\le \sum_{i\notin S}a_i < \sum_{j\in T}b_j \le B|T|.
\end{aligned}
\]
In particular, $S$ and $T$ are nonempty. It follows that
\[
 (m-|S|)(m-|T|)<B^2|S||T|.
\]

We next show that $|S||T|\le\eta^2(m-|S|)(m-|T|)$.
By the $d$-regularity of $B^\ast$, exactly $d|T|$ edges are
incident with $\{D_j:j\in T\}$, so the average number of
neighbours in $\{D_j:j\in T\}$ over the vertices
$C_1,\ldots,C_m$ is $d|T|/m$.
By the definition of $T$, however, no vertex $C_i$ with
$i\in S$ has a neighbour in $\{D_j:j\in T\}$.
Thus there are no edges between $\{C_i:i\in S\}$ and
$\{D_j:j\in T\}$, whereas the average number of neighbours
multiplied by $|S|$ gives $d|S||T|/m$.
We use the nontrivial singular values of $M$ to bound the
difference between the actual edge count and the value
obtained from the average.

For each $I\subseteq[m]$, let $\mathbf 1_I$ denote the indicator
vector of $I$, and let $\mathbf 1=(1,\ldots,1)^{\mathsf T}$.
Since $M$ is the normalized bipartite adjacency matrix of
$B^\ast$ and there are no edges between $\{C_i:i\in S\}$ and
$\{D_j:j\in T\}$, we have
$\mathbf 1_S^{\mathsf T}M\mathbf 1_T=0$.
Moreover, the $d$-regularity of $B^\ast$ implies
$M\mathbf 1=M^{\mathsf T}\mathbf 1=\mathbf 1$.

To apply the singular-value bound on the subspace orthogonal
to $\mathbf 1$, we subtract the mean from each indicator vector.
The difference between the actual edge count and the edge
count obtained from the average, divided by $d$, can then
be expressed as
\[
\begin{aligned}
	\left(\mathbf 1_S-\frac{|S|}{m}\mathbf 1\right)^{\mathsf T}
	M\left(\mathbf 1_T-\frac{|T|}{m}\mathbf 1\right)
&=
	\sum_{i\in S}\left((M\mathbf 1_T)_i-\frac{|T|}{m}\right)
	-\frac{|S|}{m}\sum_{i=1}^m
	\left((M\mathbf 1_T)_i-\frac{|T|}{m}\right)\\
&=
	\sum_{i\in S}\left((M\mathbf 1_T)_i-\frac{|T|}{m}\right)
	=-\frac{|S||T|}{m}.
\end{aligned}
\]

For every $I\subseteq[m]$, the vector
$\mathbf 1_I-\frac{|I|}{m}\mathbf 1$ is orthogonal to
$\mathbf 1$ and has squared Euclidean norm $|I|(m-|I|)/m$.
Taking absolute values in the preceding identity and applying
the Cauchy--Schwarz inequality together with the singular-value
bound $\|Mz\|_2\le\eta\|z\|_2$ for $z\perp\mathbf 1$,
we obtain
\[
\begin{aligned}
	\frac{|S||T|}{m}
	\le
	\left\|\mathbf 1_S-\frac{|S|}{m}\mathbf 1\right\|_2 \cdot
	\left\|M\left(\mathbf 1_T-\frac{|T|}{m}\mathbf 1\right)
	\right\|_2
	\le
	\eta\sqrt{\frac{|S|(m-|S|)}{m}}\,
	\sqrt{\frac{|T|(m-|T|)}{m}}.
\end{aligned}
\]

Recall that the assumption $|N_{B_f}(X)|<|X|$ yields
$(m-|S|)(m-|T|)<B^2|S||T|$, which in particular implies
$|S||T|>0$.
Squaring the preceding estimate and cancelling the positive
factor $|S||T|/m^2$ gives
$|S||T|\le\eta^2(m-|S|)(m-|T|)$.
Combining the two inequalities and using $\eta=1/(2B)$,
we obtain
\[
|S||T|
\le\eta^2(m-|S|)(m-|T|)
<\eta^2 B^2|S||T|
=\tfrac14|S||T|,
\]
a contradiction.

By Hall's theorem, $B_f$ has a perfect matching, which defines
a bijection $g:V(H)\to V(U)$ satisfying $vg(v)\in E(B_f)$ for
every $v\in V(H)$. To verify that $g$ is an embedding, fix
$e\in E(H)$. As $f$ is an embedding, $f(e)\in E(\Gamma)$.
By the definition of $B_f$, for every $v\in e$, there exist
$i,j\in[m]$ such that $f(v)\in C_i$, $g(v)\in D_j$, and
$C_iD_j\in E(B^\ast)$. The injectivity of $g$ and the definition
of $E(U)$ therefore imply that $g(e)\in E(U)$.
Hence $g$ embeds $H$ into $U$.

Since $H\in\mathcal H$ was arbitrary and $|V(U)|=n$,
$U$ is an $n$-vertex $\mathcal H$-universal $r$-graph.
Finally, $d=O_B(1)$ and $e(U)\le(dB)^r e(\Gamma)$ imply
that $e(U)=O_{r,B}(e(\Gamma))$, completing the proof.
\end{proof}

\subsection{Proof of the upper bound of Theorem~\ref{thm:main}}\label{sec:upper}
Let $\Sigma_8=\{0,1,\ldots,7\}$ be an \emph{alphabet}, whose
elements are called \emph{letters}.
For each integer $m\ge0$, a \emph{word} of length $m$ over
$\Sigma_8$ is a sequence $x=\sigma_1\cdots\sigma_m\in\Sigma_8^m$,
and we write $|x|=m$.
For $1\le k\le m$, let $\pref_k(x)=\sigma_1\cdots\sigma_k$
be the \emph{prefix} formed by the first $k$ letters of $x$.
We define $\pref_0(x)$ to be the \emph{empty word}, of length zero,
which is a prefix of every word.
For words $x$ and $y$, their \emph{concatenation} $x\cdot y$
is obtained by appending $y$ to $x$.

Let $\boldsymbol{x}=(x_1,\ldots,x_a)$ be a tuple of words.
For $0\le k\le\min_{h\in[a]}|x_h|$, define
\[
\pref_k(\boldsymbol{x})
=\bigl(\pref_k(x_1),\ldots,\pref_k(x_a)\bigr).
\]
For $j\ge1$ and $0\le i\le a$, assume that
$|x_h|\ge j$ for $1\le h\le i$ and
$|x_h|\ge j-1$ for $i<h\le a$.
We also define
\[
\pref_{j,i}(\boldsymbol{x})
=\bigl(\pref_j(x_1),\ldots,\pref_j(x_i),
\pref_{j-1}(x_{i+1}),\ldots,\pref_{j-1}(x_a)\bigr).
\]
In particular, $\pref_{j,0}(\boldsymbol{x})=\pref_{j-1}(\boldsymbol{x})$
and $\pref_{j,a}(\boldsymbol{x})=\pref_j(\boldsymbol{x})$.

\begin{proof}[Proof of Theorem~\ref{thm:main}]
		Fix an integer $n\ge1$, and suppose first that $\rho>1/(r-1)$.
		Write $\rho=a_0/b_0$ with coprime positive integers $a_0,b_0$,
		and set $a=2ra_0$ and $b=2rb_0$.
		Then $a/b=\rho$, $b<a(r-1)$ and $a\ge2r$.
		Set $q=8^a$, $R=\lceil\log_q n\rceil$ and
		$N=q^R=2^{3aR}$.
		By the choice of $R$, we have
		\begin{equation}\label{eq:host-order-range}
				q^{R-1}<n\le N<qn.
		\end{equation}
		Set $K=100raq$ and fix an integer $s_0=s_0(r,\rho)\ge2$
			such that $2^{s_0}\ge4qK$.
			If $R\le s_0$, then $n\le q^{s_0}$, and the complete
			$n$-vertex $r$-graph has at most
			$n^r\le q^{s_0/\rho}n^{r-1/\rho}$ edges.
			Since $q$ and $s_0$ depend only on $r$ and $\rho$,
			the complete $n$-vertex $r$-graph satisfies the assertion.
			Henceforth assume that $R>s_0$ and set $t=R-s_0$.
			For $0\le j\le R$, set $B_j=K4^{R-j}$.

	For $j\ge0$, let $\WW_j=\Sigma_8^j$ be the set of
	words of length $j$ over $\Sigma_8$.
	Let $Q$ be the graph with vertex set
	$\bigcup_{j=0}^R\WW_j$,
	in which two distinct words are adjacent if and only if
	one is a prefix of the other.
	We include a loop at each vertex of the auxiliary
	graph $Q$ for the homomorphisms used below. The universal $r$-graphs
	$\Gamma$ and $U$ are simple.
	
	We first construct an $r$-graph $\Gamma$.
	For $0\le j\le R$, set $\Gamma_j=\WW_j^a\times[B_j]$,
	and let $V(\Gamma)=\bigcup_{j=0}^R\Gamma_j$.
	We call $\Gamma_j$ the \emph{$j$th level} of $\Gamma$.
	Since $\WW_j\cap\WW_k=\emptyset$ whenever $j\ne k$,
	the levels $\Gamma_0,\ldots,\Gamma_R$ are pairwise
	disjoint.
	
Let $e=\{u_1,\ldots,u_r\}$ be an $r$-element subset
of $V(\Gamma)$.
For each $h\in[r]$, let $k_h$ be the level of $u_h$
and write $u_h=(\boldsymbol{x}^{(h)},\iota_h)$, where
$\boldsymbol{x}^{(h)}=(x_1^{(h)},\ldots,x_a^{(h)})
\in\WW_{k_h}^a$ and $\iota_h\in[B_{k_h}]$.
We include $e$ in $E(\Gamma)$ if and only if there exist
sets $J_1,\ldots,J_a\subseteq[r]$ satisfying the following
conditions:
\begin{enumerate}
	\renewcommand{\theenumi}{\roman{enumi}}
	\renewcommand{\labelenumi}{(\theenumi)}
	
	\item\label{it:host-set-sizes}
	For every $i\in[a]$, either $J_i=\emptyset$ or
	$|J_i|\ge2$, and
	$\sum_{i:J_i\ne\emptyset}(|J_i|-1)=b$.
	
	\item\label{it:host-word-adjacency}
	For every $i\in[a]$ and all distinct $h,k\in J_i$,
	the words $x_i^{(h)}$ and $x_i^{(k)}$ are adjacent
	in $Q$.
	
	\item\label{it:host-levels}
	For every $h\in\bigcap_{i=1}^aJ_i$, we have
	$k_h\ge\max_{\ell\in[r]}k_\ell-1$.
\end{enumerate}

Since the levels of $\Gamma$ are pairwise disjoint
and $|\WW_j|=8^j$, we have
\[
\begin{aligned}
	v(\Gamma)
	=\sum_{j=0}^R8^{aj}B_j
	=KN\sum_{j=0}^R2^{-(3a-2)(R-j)}
	\le\frac{KN}{1-2^{-(3a-2)}}
	=O_{r,\rho}(n).
\end{aligned}
\]
The last estimate follows from $N<qn$ and the fact
that $K$, $q$ and $a$ depend only on $r$ and $\rho$.

We estimate the number of edges as follows.
	    \begin{claim}\label{cl:host-edge-count}
			There exists a constant $C=C(r,\rho)$ such that
			$e(\Gamma)\le Cn^{r-1/\rho}$.
		\end{claim}

		\begin{proof}
Every edge of $\Gamma$ admits an ordering of the
vertices by nondecreasing level. Hence
\begin{equation}\label{eq:host-ordered-edge-count}
	e(\Gamma)\le
	\sum_{0\le k_1\le\cdots\le k_r\le R}
	\left|
	\left\{
	(u_1,\ldots,u_r)\in
	\Gamma_{k_1}\times\cdots\times\Gamma_{k_r}:
	\{u_1,\ldots,u_r\}\in E(\Gamma)
	\right\}
	\right|.
\end{equation}
By the definition of $E(\Gamma)$, for every tuple
counted in~\eqref{eq:host-ordered-edge-count},
there exist sets $J_1,\ldots,J_a\subseteq[r]$
satisfying conditions~(\ref{it:host-set-sizes})--
(\ref{it:host-levels}).
We therefore bound $e(\Gamma)$ by counting the
ordered tuples for each choice of the levels
$k_1,\ldots,k_r$ and the sets $J_1,\ldots,J_a$.

		Fix integers $0\le k_1\le\cdots\le k_r\le R$ and
		sets $J_1,\ldots,J_a\subseteq[r]$ satisfying
		conditions~(\ref{it:host-set-sizes}) and
		(\ref{it:host-levels}).
		To obtain an upper bound on the number of edges,
		we count all ordered tuples $(u_1,\ldots,u_r)\in
		\Gamma_{k_1}\times\cdots\times\Gamma_{k_r}$
		satisfying condition~(\ref{it:host-word-adjacency}),
		without requiring the vertices to be distinct.
		
		For each $i\in[a]$, let $X_i$ denote the number of
		word tuples $(x_i^{(1)},\ldots,x_i^{(r)})\in
		\WW_{k_1}\times\cdots\times\WW_{k_r}$
		satisfying condition~(\ref{it:host-word-adjacency})
		in coordinate $i$.
		Since condition~(\ref{it:host-word-adjacency})
		is imposed separately on each coordinate,
		the words in different coordinates can be chosen
		independently.
		Furthermore, each label $\iota_h$ can be chosen independently
		from $[B_{k_h}]$. Hence the number of ordered tuples
		satisfying condition~(\ref{it:host-word-adjacency}) is
		\[
		\left(\prod_{i=1}^a X_i\right)
		\left(\prod_{h=1}^r B_{k_h}\right).
		\]

To compute $X_i$, first suppose that $J_i\ne\emptyset$.
Since $k_1\le\cdots\le k_r$, we have
$k_h\le k_{\max J_i}$ for every $h\in J_i$.
By the definition of $Q$,
condition~(\ref{it:host-word-adjacency}) holds
in coordinate $i$ if and only if
\[
x_i^{(h)}=\pref_{k_h}\bigl(x_i^{(\max J_i)}\bigr)
\qquad\text{for every }h\in J_i\setminus\{\max J_i\}.
\]
Thus the words $x_i^{(\max J_i)}$ and $x_i^{(h)}$
with $h\in[r]\setminus J_i$ can be chosen independently,
while the words $x_i^{(h)}$ with
$h\in J_i\setminus\{\max J_i\}$ are uniquely determined
by $x_i^{(\max J_i)}$.
Since there are $8^k=2^{3k}$ words of length $k$
over $\Sigma_8$, we obtain
\[
X_i=2^{3k_{\max J_i}}
\prod_{h\in[r]\setminus J_i}2^{3k_h}
=2^{3\left(
	\sum_{h=1}^r k_h-
	\sum_{h\in J_i\setminus\{\max J_i\}}k_h
	\right)}.
\]
If $J_i=\emptyset$, condition~(\ref{it:host-word-adjacency})
imposes no restriction on the words in coordinate $i$,
so $X_i=\prod_{h=1}^r2^{3k_h}=2^{3\sum_{h=1}^r k_h}$.

		To evaluate $\prod_{i=1}^a X_i$, for each $h\in[r]$,
		let $c_h$ be the number of coordinates $i$ in which
		$x_i^{(h)}$ is determined by the choice of
		$x_i^{(\max J_i)}$, that is,
		\[
		c_h=|\{i\in[a]:J_i\ne\emptyset,\
		h\in J_i\setminus\{\max J_i\}\}|.
		\]
		By the definition of $c_h$ and
		condition~(\ref{it:host-set-sizes}), we have
		$0\le c_h\le a$ and
		$\sum_{h=1}^r c_h=\sum_{i:J_i\ne\emptyset}(|J_i|-1)=b$.
		
		For each $h\in[r]$, exactly $a-c_h$ words of $u_h$
		can be chosen freely, with $2^{3k_h}$ possible choices
		for each word. Hence
		\[
		\prod_{i=1}^a X_i
		=\prod_{h=1}^r2^{3(a-c_h)k_h}
		=2^{3\sum_{h=1}^r(a-c_h)k_h}.
		\]
		Since $B_{k_h}=K2^{2(R-k_h)}$, the number of label
		choices is
		$\prod_{h=1}^r B_{k_h}=K^r2^{2\sum_{h=1}^r(R-k_h)}$.
		
		To prepare for summation over the levels
		$k_1,\ldots,k_r$, we write $k_h=R-(R-k_h)$.
		Since $\sum_{h=1}^r(a-c_h)=ar-b$ and $N=2^{3aR}$,
		the number of ordered tuples for the fixed levels
		$k_1,\ldots,k_r$ and sets $J_1,\ldots,J_a$ is
		\begin{align}
			\left(\prod_{i=1}^a X_i\right)
			\left(\prod_{h=1}^r B_{k_h}\right)
			&=K^r2^{\sum_{h=1}^r
				\left(3(a-c_h)k_h+2(R-k_h)\right)}
			=K^r2^{3R(ar-b)}
			\prod_{h=1}^r2^{(3c_h-3a+2)(R-k_h)}
			\notag\\
			&=K^rN^{r-b/a}
			\prod_{h=1}^r2^{(3c_h-3a+2)(R-k_h)}.
			\label{eq:fixed-level-count}
		\end{align}

		To bound the product
		$\prod_{h=1}^r2^{(3c_h-3a+2)(R-k_h)}$
		in~\eqref{eq:fixed-level-count}, we first prove that, for every
		$h\in[r-1]$,
		\begin{equation}\label{eq:factor-bound}
			2^{(3c_h-3a+2)(R-k_h)}
			\le8\cdot2^{3(R-k_r)-(R-k_h)}.
		\end{equation}
		Indeed, fix $h\in[r-1]$.
		Since $c_h\in\{0,\ldots,a\}$, we consider two cases.
		If $0\le c_h\le a-1$, then $3c_h-3a+2\le-1$.
		Using $k_h,k_r\le R$, we obtain
		\[
		2^{(3c_h-3a+2)(R-k_h)}
		\le2^{-(R-k_h)}
		\le8\cdot2^{3(R-k_r)-(R-k_h)}.
		\]
		If $c_h=a$, then $h\in\bigcap_{i=1}^aJ_i$.
		Since $k_r=\max_{\ell\in[r]}k_\ell$, condition~(\ref{it:host-levels}) implies
		$k_h\ge k_r-1$, and hence $R-k_h\le R-k_r+1$.
		Therefore,
		\[
		2^{(3c_h-3a+2)(R-k_h)}
		=2^{3(R-k_h)-(R-k_h)}
		\le8\cdot2^{3(R-k_r)-(R-k_h)}.
		\]
		Thus~\eqref{eq:factor-bound} holds for every $h\in[r-1]$.
		
		Since $r=\max J_i$ whenever $r\in J_i$, we have $c_r=0$.
		Moreover, $a=2ra_0\ge r$ and $R-k_r\ge0$ imply
		$(3r-3a-1)(R-k_r)\le-(R-k_r)$.
		Multiplying~\eqref{eq:factor-bound} over $h\in[r-1]$, we therefore obtain
			\begin{align}
				\prod_{h=1}^r2^{(3c_h-3a+2)(R-k_h)}
				&\le\left(\prod_{h=1}^{r-1}
				\bigl(8\cdot2^{3(R-k_r)-(R-k_h)}\bigr)\right)
				2^{(2-3a)(R-k_r)}\notag\\
				&=8^{r-1}2^{(3r-3a-1)(R-k_r)}
				\prod_{h=1}^{r-1}2^{-(R-k_h)}
				\le8^{r-1}\prod_{h=1}^r2^{-(R-k_h)}.
                \label{eq:product-bound}
			\end{align}
		
		For fixed levels $k_1,\ldots,k_r$, there are at most
		$2^{ra}$ choices of $J_1,\ldots,J_a$ satisfying
		conditions~(\ref{it:host-set-sizes}) and
		(\ref{it:host-levels}).
		All summands are nonnegative, so dropping the restriction
		$k_1\le\cdots\le k_r$ in~\eqref{eq:host-ordered-edge-count} can only increase the sum over the levels.
		Since $\sum_{k=0}^{R}2^{-(R-k)}\le2$, the unrestricted sum satisfies
		\begin{equation}\label{eq:host-level-sum}
			\sum_{k_1=0}^{R}\cdots\sum_{k_r=0}^{R}
			\prod_{h=1}^{r}2^{-(R-k_h)}
			=\prod_{h=1}^{r}
			\left(\sum_{k_h=0}^{R}2^{-(R-k_h)}\right)\le2^r.
		\end{equation}
		Summing~\eqref{eq:fixed-level-count} and applying the product
		estimate~\eqref{eq:product-bound} and~\eqref{eq:host-level-sum}, we obtain
		\[
		\begin{aligned}
			e(\Gamma)
			&\le K^rN^{r-b/a}
			\sum_{0\le k_1\le\cdots\le k_r\le R}
			\sum_{\substack{J_1,\ldots,J_a\subseteq[r]\\\text{(i), (iii)}}}
			\prod_{h=1}^r2^{(3c_h-3a+2)(R-k_h)}\\
			&\le8^{r-1}2^{ra}K^rN^{r-b/a}
			\sum_{k_1=0}^{R}\cdots\sum_{k_r=0}^{R}
			\prod_{h=1}^r2^{-(R-k_h)}\\
			&=8^{r-1}2^{ra}K^rN^{r-b/a}
			\prod_{h=1}^r\left(\sum_{k_h=0}^{R}2^{-(R-k_h)}\right)
			=O_{r,\rho}(n^{r-1/\rho}).
		\end{aligned}
		\]
		The last estimate uses $N<qn$ from~\eqref{eq:host-order-range} and $b/a=1/\rho$.
		\end{proof}

To prove universality, fix $H\in\HH^{(r)}_\rho(n)$
and set $V=V(H)$.
Since $m(H)\le\rho=a/b$, Lemma~\ref{lem:cover} gives
graphs $F_1,\ldots,F_a\in\mathcal F_{2r}$, a digraph
$\vec D$, and sets $J_i(e)$ for $i\in[a]$ and $e\in E(H)$.

To assign a level to each vertex of $H$, we apply
Lemma~\ref{lem:deletion} with the following parameters.
Set $\lambda_j=2^{(3a-2)(R-j)}$ for $0\le j\le R$ and
$\tau_j=8ra\,2^{(3a-1)(R-j)}$ for $0\le j<R$.
Then $\lambda_0>\cdots>\lambda_R=1$ and $\tau_j>0$
for $0\le j<R$.
By Lemma~\ref{lem:cover}(\ref{it:cover-digraph}) and
$a\ge2r$, we have
$2\Delta^+(\vec D)\le a(r-1)/r\le a\le2^{3a-2}$,
so $\lambda_j=2^{3a-2}\lambda_{j+1}
\ge2\Delta^+(\vec D)\lambda_{j+1}$ for every $0\le j<R$.
Moreover,
\[
\sum_{0\le j<R}\frac{\lambda_j}{\tau_j}
=\frac1{8ra}\sum_{0\le j<R}2^{-(R-j)}
\le\frac1{8ra}.
\]

Applying Lemma~\ref{lem:deletion} with $s=2r$,
we obtain a vertex weight function
$w:V\to\{\lambda_0,\ldots,\lambda_R\}$ satisfying
conditions~(\ref{it:deletion-weight})--
(\ref{it:deletion-arcs}) of the lemma.
In particular, $w(V)\le2n$.

For each $v\in V$, let $\ell(v)$ be the unique
$j\in\{0,\ldots,R\}$ such that $w(v)=\lambda_j$.
For $0\le j\le R$, define
\[
S_j=\{v\in V:\ell(v)=j\},\qquad
V_j=\{v\in V:\ell(v)\ge j\}.
\]
For $1\le j\le R$, we have
$V_j=\{v\in V:w(v)<\lambda_{j-1}\}$.
By Lemma~\ref{lem:deletion}(\ref{it:deletion-components}),
for every $i\in[a]$ and $1\le j\le R$, every component
$T$ of $F_i[V_j]$ satisfies $w(V(T))\le2\tau_{j-1}$.

We also bound the number of vertices at level $R$
from below.
Since $w(v)=1$ for every $v\in S_R$ and
$w(v)\ge\lambda_{R-1}=q/4$ for every $v\in V\setminus S_R$,
we have $n+(q/4-1)(n-|S_R|)\le w(V)\le2n$.
Using $q\ge16$, we obtain
$n-|S_R|\le n/(q/4-1)\le n/2$, and hence $|S_R|\ge n/2$.

To embed $H$ into $\Gamma$, we next construct
homomorphisms $\phi_i\colon F_i\to Q$ for $i\in[a]$.
		\begin{claim}\label{cl:words}
			  There exist homomorphisms $\phi_i:F_i\to Q$, $i\in[a]$,
			  such that $\phi_i(v)\in\WW_{\ell(v)}$
			  for every $i\in[a]$ and $v\in V$.
			  For each $v\in V$, set
			  $\boldsymbol{\phi}(v)=(\phi_1(v),\ldots,\phi_a(v))\in\WW_{\ell(v)}^a$.
			  For every $0\le j\le R$ and $\boldsymbol{x}\in\WW_j^a$,
			  we have
			  $\bigl|\{v\in S_j:\boldsymbol{\phi}(v)=\boldsymbol{x}\}\bigr|\le B_j$.
			  Moreover, for every $\boldsymbol{y}\in\WW_t^a$, we have
			  $\bigl|\{v\in S_R:\pref_t(\boldsymbol{\phi}(v))=\boldsymbol{y}\}\bigr|
			  \ge n/(4q^t)$.
		\end{claim}
		\begin{proof}
			We construct the words $\phi_i(v)$ by induction on the prefix length $j$.
			At $j=0$, all words are empty. At step $j\in[R]$, we append one letter to
			$\phi_i(v)$ for every $i\in[a]$ and $v\in V_j=\bigcup_{h=j}^R S_h$.
			Since $v\in V_j$ if and only if $j\le\ell(v)$, the final length of $\phi_i(v)$ is $\ell(v)$.
			For $0\le j\le h\le R$ and $\boldsymbol{x}\in\WW_j^a$,
			let $W_{h,j}(\boldsymbol{x})$ denote the total weight
			of vertices in $S_h$ whose tuple of prefixes of length
			$j$ is $\boldsymbol{x}$, that is,
			\[
			W_{h,j}(\boldsymbol{x})
			=w\bigl(\{v\in S_h:
			\pref_j(\boldsymbol{\phi}(v))=\boldsymbol{x}\}\bigr).
			\]

			Since $w(v)=\lambda_h$ for every $v\in S_h$
			and $\lambda_R=1$, it suffices to show that
			$W_{j,j}(\boldsymbol x)\le\lambda_jB_j$ for $0\le j\le R$ and
			$\boldsymbol x\in\WW_j^a$, and $W_{R,t}(\boldsymbol y)\ge n/(4q^t)$
			for $\boldsymbol y\in\WW_t^a$.
			At step $j\in[R]$, each tuple in $\WW_{j-1}^a$
			has exactly $q=8^a$ extensions in $\WW_j^a$.
			We shall choose the letters so that, for every
			$j\le h\le R$ and $\boldsymbol{x}\in\WW_j^a$,
			$W_{h,j}(\boldsymbol{x})$ differs from the average
			$q^{-1}W_{h,j-1}(\pref_{j-1}(\boldsymbol{x}))$
			by at most $32\tau_{j-1}/7$.

			Fix $j\in[R]$. For each $i\in[a]$, to ensure that
			$\phi_i:F_i\to Q$ is a homomorphism, we require
			$\phi_i(u)$ and $\phi_i(v)$ to have the same $j$th letter
			for every $uv\in E(F_i[V_j])$.
			We therefore choose one letter for each component
			of $F_i[V_j]$.
			
			Assume inductively that $\pref_{j-1}(\phi_i(v))$
			is constant on each component of $F_i[V_{j-1}]$
			for every $i\in[a]$.
			For $j=1$, all prefixes of length zero are empty.
			Since $V_j\subseteq V_{j-1}$, every component $T$ of
			$F_i[V_j]$ is contained in a component of $F_i[V_{j-1}]$.
			Appending a common letter to the words $\phi_i(v)$
			for all $v\in V(T)$ therefore gives
			\begin{equation}\label{eq:component-common-prefix}
				\pref_j(\phi_i(u))=\pref_j(\phi_i(v))
				\qquad\text{for all }u,v\in V(T).
			\end{equation}

			We choose the $j$th letters successively in coordinates
			$1,\ldots,a$. For every $v\in V_j$, the first $i$
			choices determine $\pref_{j,i}(\boldsymbol{\phi}(v))$.
			Since each tuple in $\WW_{j-1}^a$ has exactly $8^i$
			extensions in $\WW_j^i\times\WW_{j-1}^{a-i}$,
			we prove by induction on $i=0,\ldots,a$ that the letters
			can be chosen so that, for every $j\le h\le R$ and
			$\boldsymbol{x}\in\WW_j^i\times\WW_{j-1}^{a-i}$,
			the deviation from the average weight satisfies
			\[
			\left|
			w\bigl(\{v\in S_h:
			\pref_{j,i}(\boldsymbol{\phi}(v))=\boldsymbol{x}\}\bigr)
			-8^{-i}W_{h,j-1}(\pref_{j-1}(\boldsymbol{x}))
			\right|
			\le 4\tau_{j-1}\sum_{k=0}^{i-1}8^{-k}.
			\]
			For $i=0$, both sides of the inequality are zero,
			since $\pref_{j,0}=\pref_{j-1}$,
			$\pref_{j-1}(\boldsymbol{x})=\boldsymbol{x}$
			and the sum over $k$ is empty.

			Let $1\le i\le a$ and assume that the bound holds for $i-1$.
			Let $\mathcal T_i$ be the family of components of
			$F_i[V_j]$ and set
			$\mathcal X=\WW_j^{i-1}\times\WW_{j-1}^{a-i+1}$.
			To control the weight distribution when choosing
			the $j$th letters in coordinate $i$, we associate
			a vector $\boldsymbol z_T$ with each $T\in\mathcal T_i$.
			For $j\le h\le R$ and
			$\widehat{\boldsymbol{x}}\in\mathcal X$, define
			\[
			z_{T,h,\widehat{\boldsymbol{x}}}
			=w\bigl(\{v\in V(T)\cap S_h:
			\pref_{j,i-1}(\boldsymbol{\phi}(v))
			=\widehat{\boldsymbol{x}}\}\bigr).
			\]
			Each $v\in V(T)$ contributes $w(v)$ to exactly one
			entry of $\boldsymbol z_T$, so
			$\|\boldsymbol z_T\|_1=w(V(T))\le2\tau_{j-1}$.
			Applying Lemma~\ref{cor:balance} with $m=8$ to the vectors
			$\boldsymbol z_T/(2\tau_{j-1})$, $T\in\mathcal T_i$,
			gives a partition
			$\mathcal T_i=\bigcup_{c\in\Sigma_8}\mathcal T_i(c)$
			into possibly empty parts satisfying
			\[
			\left\|
			\sum_{T\in\mathcal T_i(c)}\boldsymbol z_T
			-\frac18\sum_{T\in\mathcal T_i}\boldsymbol z_T
			\right\|_\infty<4\tau_{j-1}
			\qquad(c\in\Sigma_8).
			\]
			For each $c\in\Sigma_8$ and $T\in\mathcal T_i(c)$,
			assign $c$ as the $j$th letter of $\phi_i(v)$
			for every $v\in V(T)$.
			
			Fix $j\le h\le R$ and
			$\boldsymbol{x}\in\WW_j^i\times\WW_{j-1}^{a-i}$.
			Let $c$ be the last letter of the $i$th coordinate of
			$\boldsymbol{x}$, and let $\widehat{\boldsymbol{x}}\in\mathcal X$
			be obtained from $\boldsymbol{x}$ by deleting $c$
			from coordinate $i$.
			Since the components of $F_i[V_j]$ partition $V_j$
			and $S_h\subseteq V_j$, the definition of
			$z_{T,h,\widehat{\boldsymbol{x}}}$ and the choice
			of the letters give
			\[
			\begin{aligned}
				w\bigl(\{v\in S_h:
				\pref_{j,i-1}(\boldsymbol{\phi}(v))
				=\widehat{\boldsymbol{x}}\}\bigr)
				=\sum_{T\in\mathcal T_i}
				z_{T,h,\widehat{\boldsymbol{x}}},\\
				w\bigl(\{v\in S_h:
				\pref_{j,i}(\boldsymbol{\phi}(v))
				=\boldsymbol{x}\}\bigr)
				=\sum_{T\in\mathcal T_i(c)}
				z_{T,h,\widehat{\boldsymbol{x}}}.
			\end{aligned}
			\]
			Since $\pref_{j-1}(\boldsymbol{x})
			=\pref_{j-1}(\widehat{\boldsymbol{x}})$,
			the $\ell_\infty$ bound at $(h,\widehat{\boldsymbol{x}})$,
			the triangle inequality and the induction hypothesis
			at $i-1$ give
			\[
			\begin{aligned}
				\left|
				\sum_{T\in\mathcal T_i(c)}
				z_{T,h,\widehat{\boldsymbol{x}}}
				-8^{-i}W_{h,j-1}
				\bigl(\pref_{j-1}(\boldsymbol{x})\bigr)
				\right|
				&\le
				4\tau_{j-1}
				+\frac18\left|
				\sum_{T\in\mathcal T_i}
				z_{T,h,\widehat{\boldsymbol{x}}}
				-8^{1-i}W_{h,j-1}
				\bigl(\pref_{j-1}(\boldsymbol{x})\bigr)
				\right|\\
				&\le
				4\tau_{j-1}
				\left(1+\frac18\sum_{k=0}^{i-2}8^{-k}\right)
				=4\tau_{j-1}\sum_{k=0}^{i-1}8^{-k}.
			\end{aligned}
			\]
			The induction on $i$ is complete.
			
			Setting $i=a$ in the induction bound and using
			$\pref_{j,a}=\pref_j$, $8^{-a}=q^{-1}$ and
			$\sum_{k=0}^{a-1}8^{-k}\le8/7$, we obtain, for every
			$j\le h\le R$ and $\boldsymbol{x}\in\WW_j^a$,
			\begin{equation}\label{eq:prefix-weight-recurrence}
				\left|
				W_{h,j}(\boldsymbol{x})
				-q^{-1}W_{h,j-1}(\pref_{j-1}(\boldsymbol{x}))
				\right|
				\le4\tau_{j-1}\sum_{k=0}^{a-1}8^{-k}
				\le\frac{32}{7}\tau_{j-1}.
			\end{equation}
			Repeating the construction for $j=1,\ldots,R$ defines
			the maps $\phi_i:V(F_i)\to V(Q)$ with
			$|\phi_i(v)|=\ell(v)$ for every $i\in[a]$ and $v\in V$.
			It remains to verify that each $\phi_i$ is a homomorphism
			and to derive the two bounds on vertex counts
			from~\eqref{eq:prefix-weight-recurrence}.

			Fix $i\in[a]$ and let $uv\in E(F_i)$ with
			$\ell(u)\le\ell(v)$. If $\ell(u)>0$, then $u$ and $v$
			belong to the same component of $F_i[V_{\ell(u)}]$.
			By~\eqref{eq:component-common-prefix} and
			$|\phi_i(u)|=\ell(u)$, we have
			$\phi_i(u)=\pref_{\ell(u)}(\phi_i(v))$.
			If $\ell(u)=0$, then $\phi_i(u)$ is the empty word
			and hence a prefix of $\phi_i(v)$.
			In both cases, $\phi_i(u)$ is a prefix of $\phi_i(v)$,
			so $\phi_i(u)$ and $\phi_i(v)$ are adjacent in $Q$
			by the definition of $Q$.
			Hence each $\phi_i$ is a homomorphism.

			To obtain the required bounds on $W_{j,j}$ and $W_{R,t}$,
			we estimate the deviation of $W_{h,j}(\boldsymbol{x})$
			from the mean $q^{-j}w(S_h)$.
			Since $W_{h,0}(\pref_0(\boldsymbol{x}))=w(S_h)$, summing the successive
			differences of $q^{u-j}W_{h,u}(\pref_u(\boldsymbol{x}))$ over $1\le u\le j$
			yields
			\[
			  W_{h,j}(\boldsymbol{x})-q^{-j}w(S_h)
			  =\sum_{u=1}^j q^{-(j-u)}
			    \Bigl(W_{h,u}(\pref_u(\boldsymbol{x}))
			         -q^{-1}W_{h,u-1}(\pref_{u-1}(\boldsymbol{x}))\Bigr).
			\]
			Applying the triangle inequality and
			\eqref{eq:prefix-weight-recurrence}, and using
			$\tau_{u-1}=4raq(q/2)^{R-u}$, we obtain
			\begin{align}
			  \left|W_{h,j}(\boldsymbol{x})-q^{-j}w(S_h)\right|
			  &\le \frac{32}{7}\sum_{u=1}^j q^{-(j-u)}\tau_{u-1}
			  =\frac{128raq}{7}(q/2)^{R-j}\sum_{u=1}^j2^{-(j-u)}\notag\\
			    &\le\frac{256raq}{7}(q/2)^{R-j}.
			    \label{eq:iterated-prefix-weight}
			\end{align}

			Taking $h=j$ in~\eqref{eq:iterated-prefix-weight}
			and using $w(S_j)\le2n\le2q^R$ and $K=100raq$, we obtain, for every
			$0\le j\le R$ and $\boldsymbol{x}\in\WW_j^a$,
			\[
			\begin{aligned}
				\lambda_j|\{v\in S_j:\boldsymbol{\phi}(v)=\boldsymbol{x}\}|
				=W_{j,j}(\boldsymbol{x})
				\le\left(2+\frac{256raq}{7}\right)q^{R-j}
				\le Kq^{R-j}=\lambda_jB_j.
			\end{aligned}
			\]
			
			To bound $W_{R,t}$ from below, take $h=R$ and
			$j=t=R-s_0$ in~\eqref{eq:iterated-prefix-weight}.
			Since $2^{s_0}\ge4qK$ and $q^{R-1}<n$, we have
			$\frac{256raq}{7}(q/2)^{s_0}
			\le K(q/2)^{s_0}\le q^{s_0-1}/4<n/(4q^t)$.
			Using $w(S_R)=|S_R|\ge n/2$, we obtain, for every
			$\boldsymbol{y}\in\WW_t^a$,
			\[
			\begin{aligned}
				|\{v\in S_R:\pref_t(\boldsymbol{\phi}(v))=\boldsymbol{y}\}|
				=W_{R,t}(\boldsymbol{y})
				\ge q^{-t}|S_R|-\frac{n}{4q^t}
				\ge\frac{n}{4q^t}.
			\end{aligned}
			\]
			This completes the proof of Claim~\ref{cl:words}.
\end{proof}

Let $\phi_1,\ldots,\phi_a$ be the homomorphisms given
by Claim~\ref{cl:words}.
The bound in Claim~\ref{cl:words} allows us to assign
distinct labels $\iota(v)\in[B_j]$ to the vertices in
$\{v\in S_j:\boldsymbol{\phi}(v)=\boldsymbol{x}\}$ for every
$0\le j\le R$ and $\boldsymbol{x}\in\WW_j^a$.

Define $f:V(H)\to V(\Gamma)$ by $f(v)=(\boldsymbol{\phi}(v),\iota(v))$.
For every $v\in V(H)$, we have $f(v)\in\WW_{\ell(v)}^a\times[B_{\ell(v)}]=\Gamma_{\ell(v)}$.
Since the levels of $\Gamma$ are pairwise disjoint,
$f(u)=f(v)$ implies $\ell(u)=\ell(v)$,
$\boldsymbol{\phi}(u)=\boldsymbol{\phi}(v)$ and $\iota(u)=\iota(v)$.
By the choice of the labels, $u=v$.
Hence $f$ is injective.

Fix $e=\{v_1,\ldots,v_r\}\in E(H)$ and, for each
$i\in[a]$, define $J_i=\{h\in[r]:v_h\in J_i(e)\}$.
Since $f$ is injective, $f(e)$ is an $r$-element set.
We verify conditions~(\ref{it:host-set-sizes})--(\ref{it:host-levels}) for $f(v_1),\ldots,f(v_r)$
and $J_1,\ldots,J_a$.

Since $|J_i|=|J_i(e)|$ for every $i\in[a]$,
Lemma~\ref{lem:cover}(\ref{it:cover-cliques}) implies
that each $J_i$ is empty or has size at least two
and that $\sum_{i:J_i\ne\emptyset}(|J_i|-1)=b$.
Hence condition~(\ref{it:host-set-sizes}) holds.

To verify condition~(\ref{it:host-word-adjacency}),
fix $i\in[a]$.
For any distinct $h,k\in J_i$, we have
$v_h,v_k\in J_i(e)$, so
Lemma~\ref{lem:cover}(\ref{it:cover-cliques}) gives
$v_hv_k\in E(F_i)$.
Since $\phi_i:F_i\to Q$ is a homomorphism,
$\phi_i(v_h)\phi_i(v_k)\in E(Q)$.
Hence condition~(\ref{it:host-word-adjacency}) holds.

To verify condition~(\ref{it:host-levels}), we first show
that $\ell(u)\le\ell(v)+1$ for every arc
$(v,u)\in A(\vec D)$.
If $\ell(v)<R$,
Lemma~\ref{lem:deletion}(\ref{it:deletion-arcs}) gives
$\lambda_{\ell(u)}=w(u)\ge\lambda_{\ell(v)+1}$.
Since $\lambda_0>\cdots>\lambda_R$, we obtain
$\ell(u)\le\ell(v)+1$.
If $\ell(v)=R$, then $\ell(u)\le R=\ell(v)$.

		Now fix $h\in\bigcap_{i=1}^a J_i$.
		By the definition of $J_i$, we have
		$v_h\in\bigcap_{i=1}^a J_i(e)$.
		Hence Lemma~\ref{lem:cover}(\ref{it:cover-digraph}) gives
		$(v_h,v_k)\in A(\vec D)$ for every $k\in[r]\setminus\{h\}$.
		Recall that $\ell(u)\le\ell(v)+1$, so $\ell(v_k)\le\ell(v_h)+1$ for every
		$k\in[r]\setminus\{h\}$.
		Since $\ell(v_h)\le\ell(v_h)+1$, we obtain
		$\ell(v_h)\ge\max_{k\in[r]}\ell(v_k)-1$.
		Since $f(v_k)\in\Gamma_{\ell(v_k)}$ for every $k\in[r]$,
		condition~(\ref{it:host-levels}) holds.
		
		Thus $f(e)\in E(\Gamma)$ for every $e\in E(H)$.
		Since $f$ is injective, $f$ embeds $H$ into $\Gamma$.

		To obtain a universal $r$-graph on exactly $n$ vertices,
		we partition $V(\Gamma)$ as follows. Let $\WW_t^a=\{\boldsymbol y_1,\ldots,\boldsymbol y_{q^t}\}$. Fix an ordering $u_1,\ldots,u_{v(\Gamma)-|\Gamma_R|}$
		of $V(\Gamma)\setminus\Gamma_R$. For $i\in[q^t]$, define
		\[
		  C_i=\{(\boldsymbol{x},k)\in \Gamma_R:\pref_t(\boldsymbol{x})=\boldsymbol y_i\}
		      \cup\{u_p:p\equiv i\pmod{q^t}\}.
		\]
		The sets $C_1,\ldots,C_{q^t}$ form a partition of
		$V(\Gamma)$ independent of $H$ and $f$.

		For each $i\in[q^t]$, exactly $q^{R-t}=q^{s_0}$ tuples
		$\boldsymbol{x}\in\WW_R^a$ satisfy
		$\pref_t(\boldsymbol{x})=\boldsymbol{y}_i$.
		Since $B_R=K$, we have $|C_i\cap\Gamma_R|=Kq^{s_0}$.
		Counting the integers $p$ with
		$1\le p\le v(\Gamma)-|\Gamma_R|$
		and $p\equiv i\pmod{q^t}$ gives
		$|C_i\setminus\Gamma_R|
		\le\lceil(v(\Gamma)-|\Gamma_R|)/q^t\rceil$.
		Consequently,
		\[
		|C_i|\le Kq^{s_0}
		+\left\lceil
		\frac{v(\Gamma)-|\Gamma_R|}{q^t}
		\right\rceil.
		\]
		Since $Kq^{s_0}=O_{r,\rho}(1)$,
		$q^t=N/q^{s_0}=\Theta_{r,\rho}(n)$ and
		$v(\Gamma)=O_{r,\rho}(n)$,
		there exists a positive integer $B=B(r,\rho)$
		such that $|C_i|\le B$ for every $i\in[q^t]$.

		By Claim~\ref{cl:words}, the injectivity of $f$ and
		the definition of $C_i$, we have
		$|f(S_R)\cap C_i|\ge n/(4q^t)>0$ for every $i\in[q^t]$.
		Since $|C_i|\le B$, we obtain
		$1\le|f(V(H))\cap C_i|\le B$ for every $i\in[q^t]$.
		
		Since $H\in\HH^{(r)}_\rho(n)$ was arbitrary,
		Lemma~\ref{lem:spanning-transfer} gives an $n$-vertex
		$\HH^{(r)}_\rho(n)$-universal $r$-graph $U$ with
		$e(U)=O_{r,B}(e(\Gamma))$.
		By Claim~\ref{cl:host-edge-count} and $B=B(r,\rho)$,
		we have $e(U)=O_{r,\rho}(n^{r-1/\rho})$,
		completing the proof for $\rho>1/(r-1)$.
\end{proof}

\subsection{Proof of the lower bound of Theorem~\ref{thm:main}}\label{sec:general-lower}
To prove the density lower bound, we combine the construction
of Laskowski and Terry~\cite[proof of Proposition~6.3]{LT}
with the counting
argument of Alon, Dodson, Jackson,
McCarty, Nenadov and Southern~\cite[proof of Proposition~1.2]{ADJMNS}.

We use an existence theorem for strictly balanced hypergraphs.
Recall that an $r$-graph $F$ is \emph{strictly balanced} if
$e(F')/v(F')<e(F)/v(F)$ for every proper subhypergraph
$F'\subsetneq F$ with $v(F')>0$.

\begin{theorem}[Matushkin and Popova {\cite[Theorem~2]{MP}}]
	\label{thm:balanced-existence}
	For every integer $r\ge2$ and $\rho\in\mathbb{Q}$ with
	$\rho\ge1/(r-1)$, there exists a strictly balanced $r$-graph $F$
	with $e(F)/v(F)=\rho$.
\end{theorem}
		
				Suppose first that $\rho>1/(r-1)$. By
Theorem~\ref{thm:balanced-existence}, there exists a strictly
balanced $r$-graph $F$ with $m(F)=e(F)/v(F)=\rho$.
Since $e(F)>0$, deleting an isolated vertex would produce a
subhypergraph of density greater than $\rho$, contradicting
$m(F)=\rho$. Thus $F$ has no isolated vertices.
Set $t=v(F)$ and $D_0=\Delta(F)$. Let $n\ge t$ be an integer,
and let $U$ be an $r$-graph containing every $n$-vertex $r$-graph
$H$ with $m(H)\le\rho$ and $\Delta(H)\le D_0$. Write $M=e(U)$.

Set $N=\lfloor n/t\rfloor$ and $n'=tN$. We construct a family
$\mathcal L$ of labelled $r$-graphs on the common vertex set
\[
    V=\bigcup_{v\in V(F)}V_v,
    \qquad V_v=\{v\}\times[N].
\]
For each $e\in E(F)$, choose a perfect matching $M_e$ on
$\bigcup_{v\in e}V_v$ such that $|f\cap V_v|=1$ for every
$f\in M_e$ and every $v\in e$. Let $\mathcal L$ consist of all
$r$-graphs $H$ on $V$ with $E(H)=\bigcup_{e\in E(F)}M_e$,
where each $M_e$ ranges over the matchings specified above.
We call each $H\in\mathcal L$ a \emph{lift} of $F$.
Laskowski and Terry~\cite[proof of Proposition~6.3]{LT} show that
$m(H)\le\rho$ for every $H\in\mathcal L$ and that
$|\mathcal L|\ge (N!)^{(r-1)e(F)}$.

For distinct $e,f\in E(F)$, we have $M_e\cap M_f=\emptyset$.
Since $|M_e|=N$ for every $e\in E(F)$, each $H\in\mathcal L$
has $v(H)=n'$ and $e(H)=Ne(F)=\rho n'$. For every $v\in V(F)$
and $u\in V_v$, the matching $M_e$ contains exactly one edge
through $u$ if $v\in e$, and none otherwise. Hence
$d_H(u)=d_F(v)$. It follows that $\Delta(H)=D_0$ and $H$ has
no isolated vertices. Adding $n-n'$ isolated vertices to $H$
preserves both maximum subgraph density and maximum degree.
The resulting $n$-vertex $r$-graph is contained in $U$, so $U$
contains every lift in $\mathcal L$.

We derive a lower bound on $M$ from the fact that $U$ contains
every lift in $\mathcal L$. Each lift has $\rho n'$ edges, so
there are at most $\binom{M}{\rho n'}$ choices for the edge set
of a copy in $U$. Since the lifts have no isolated vertices,
the union of the edges in each copy consists of $n'$ vertices.
For a fixed edge set, each of the $n'!$ bijections from $V$ to
this union determines at most one labelled lift on $V$.
Using $N!\ge(N/\mathrm{e})^N$,
$\binom{M}{\rho n'}\le(\mathrm{e}M/(\rho n'))^{\rho n'}$
and $n'!\le(n')^{n'}$, we obtain
\[
    \left(\frac{n'}{\mathrm{e}t}\right)^{(r-1)\rho n'}
    \le |\mathcal L|
    \le \binom{M}{\rho n'}n'!
    \le \left(\frac{\mathrm{e}M}
                   {\rho(n')^{1-1/\rho}}\right)^{\rho n'}.
\]
Taking $(\rho n')$th roots and using $n'\ge n/2$, we obtain
\[
    e(U)=M
    \ge \frac{\rho}{\mathrm{e}^r t^{r-1}}(n')^{r-1/\rho}
    \ge \frac{\rho}{\mathrm{e}^r t^{r-1}}
        \left(\frac n2\right)^{r-1/\rho}.
\]
Since $t$ and $D_0$ depend only on $r$ and $\rho$, this proves
the lower bound for $\rho>1/(r-1)$.

\section{Proof of Theorem~\ref{thm:critical} }\label{sec:critical}
In this section we prove Theorem~\ref{thm:critical} at the critical density $\rho=1/(r-1)$. Our proof of the upper bound builds on the work of
Becker, Panagiotou and Pasch~\cite{BPP26}, who further
developed the approach of Chung and Graham~\cite{CG83}. 

\subsection{Preliminaries}\label{sec:tools}



Let $\mathcal D$ be the class of loopless digraphs $D$ with
$\Delta^+(D)\le1$ and arc labels in $[r-1]$.
Arcs in opposite directions are allowed.
Let $V$ be a finite set. A \emph{system} on $V$ is a pair
$\mathcal S=(\CC,\RR)$ satisfying
\[
\CC\subseteq\binom{V}{r-1},
\qquad
\RR\subseteq\{(C,v):C\in\CC,\ v\in V\setminus C\}.
\]
The members of $\CC$ and $\RR$ are called \emph{admissible sets}
and \emph{relations}, respectively.

Suppose that $|V|=(r-1)N$, where $N\ge1$ is an integer, and let
$D\in\mathcal D$ satisfy $|D|=N$. An \emph{embedding} of $D$
into $\mathcal S$ is a family $(C_x,\phi_x)_{x\in V(D)}$,
where $C_x\in\CC$ and $\phi_x:[r-1]\to C_x$ is a bijection for
each $x\in V(D)$, such that
\[
V=\bigsqcup_{x\in V(D)}C_x.
\]
For every arc $(x,y)$ of label $j$, we also require
$(C_x,\phi_y(j))\in\RR$.
The system $\mathcal S$ is \emph{universal} if every
$D\in\mathcal D$ with $|D|=N$ admits an embedding into $\mathcal S$.

For $V'\subseteq V$, the \emph{restriction} of $\mathcal S$ to $V'$ is
\[
\mathcal S[V']
=\left(\CC\cap\binom{V'}{r-1},\,
\{(C,v)\in\RR:C\cup\{v\}\subseteq V'\}\right).
\]

The following lemma reduces the hypergraph embedding problem to that of embedding labelled digraphs in universal systems. The proof uses an argument of Nenadov~\cite{Nenadov}.

\begin{lemma}\label{lem:reduction}
	Let $N\ge1$ and $0\le s<r-1$ be integers, and set $n=(r-1)N+s$.
	Suppose that $(\CC,\RR)$ is a universal system on $(r-1)N$ vertices.
	Then there exists an $n$-vertex $r$-uniform hypergraph $U$ such that
	\(e(U)\le |\RR|+s|\CC|\)
	and every $n$-vertex $r$-uniform hypergraph $H$ with
	$m(H)\le1/(r-1)$ embeds into $U$.
\end{lemma}

\begin{proof}
	Fix integers $N\ge1$ and $0\le s<r-1$, and set $n=(r-1)N+s$.
	Let $(\CC,\RR)$ be a universal system on a vertex set $V$ with
	$|V|=(r-1)N$. Choose a set $Z$ with $|Z|=s$ and $Z\cap V=\emptyset$.
	Define an $r$-uniform
	hypergraph $U$ by
	\[
	\begin{aligned}
		V(U)=V\sqcup Z,
		\qquad
		E(U)=\{C\cup\{v\}:(C,v)\in\RR\}
		\cup\{C\cup\{z\}:C\in\CC,\ z\in Z\}.
	\end{aligned}
	\]
	Then $v(U)=n$ and $e(U)\le|\RR|+s|\CC|$.
	It remains to prove universality.
	
	Fix an $n$-vertex $r$-uniform hypergraph $H$ with $m(H)\le1/(r-1)$.
	We first use Hall's theorem to choose pairwise
	disjoint $(r-1)$-sets, one contained in each hyperedge.
	Let $B_0$ be the bipartite graph with parts $X_H$ and $V(H)$, where
	$X_H$ consists of $r-1$ copies $e^{(1)},\ldots,e^{(r-1)}$ of each
	$e\in E(H)$. Define
	\[
	E(B_0)=\{e^{(j)}v:e\in E(H),\ j\in[r-1],\ v\in e\}.
	\]
	
	We claim that $B_0$ has a matching covering $X_H$. By Hall's
	theorem, it suffices to show that $|X|\le|N_{B_0}(X)|$ for every
	$X\subseteq X_H$. This is immediate when $X=\emptyset$.
	Suppose that $X\ne\emptyset$, and let $E'\subseteq E(H)$
	consist of the edges with at least one copy in $X$. Set
	$V'=\bigcup_{e\in E'}e$. Each edge has $r-1$ copies in $X_H$,
	and the subhypergraph with vertex set $V'$ and edge set $E'$
	has density at most $1/(r-1)$. Hence,
	\[
	|X|\le (r-1)|E'|\le |V'|=|N_{B_0}(X)|.
	\]
	Therefore, $B_0$ has a matching covering $X_H$. For each
	$e\in E(H)$, let $S_e\subset e$ be the $(r-1)$-set of endpoints in
	$V(H)$ of the matching edges incident with the copies of $e$.
	Then $S_e\cap S_f=\emptyset$ for $e\ne f$.
	Denote the unique vertex of $e\setminus S_e$ by $p_e$, so that
	$e=S_e\cup\{p_e\}$.
	
	Since $e(H)\le\lfloor n/(r-1)\rfloor=N$, choose $N-e(H)$
	pairwise disjoint $(r-1)$-sets in $V(H)\setminus\bigcup_{e\in E(H)}S_e$.
	Let $\mathcal P$ consist of the $N-e(H)$ chosen sets and the
	sets $S_e$. Set $Z_H=V(H)\setminus\bigcup_{P\in\mathcal P}P$,
	so $|Z_H|=n-(r-1)N=s$.
	
	Define a digraph $D$ by $V(D)=\mathcal P$ and
	\[
	A(D)=\{(S_e,P):e\in E(H),\ P\in\mathcal P,\ p_e\in P\}.
	\]
	For each $P\in\mathcal P$, write $P=\{v_{P,1},\ldots,v_{P,r-1}\}$.
	The arc $(S_e,P)$ has label $j$ if $p_e=v_{P,j}$.
	If $p_e\in Z_H$, then $d_D^+(S_e)=0$.
	Since the sets in $\mathcal P$ are pairwise disjoint, for each
	$e\in E(H)$ there is at most one $P\in\mathcal P$ with $p_e\in P$.
	Also, $S_e\ne S_f$ for $e\ne f$. Hence $\Delta^+(D)\le1$.
	Since $p_e\notin S_e$, $D$ has no loops. Thus $D\in\mathcal D$.
	
	By universality, choose an embedding
	$(C_P,\phi_P)_{P\in\mathcal P}$ of $D$ in $(\CC,\RR)$,
	where $C_P\in\CC$ and $\phi_P:[r-1]\to C_P$ is a bijection.
	Define $f:V(H)\to V(U)$ by $f(v_{P,j})=\phi_P(j)$ for
	$P\in\mathcal P$ and $j\in[r-1]$, with $f|_{Z_H}:Z_H\to Z$
	a bijection. Since
	$V=\bigsqcup_{P\in\mathcal P}C_P$ and each $\phi_P$
	is a bijection, $f$ is a bijection.
	
	It remains to verify that $f$ preserves edges. Fix $e\in E(H)$.
	Since $e=S_e\cup\{p_e\}$ and $f(S_e)=C_{S_e}\in\CC$,
	we have $f(e)=C_{S_e}\cup\{f(p_e)\}$.
	If $p_e\in Z_H$, then $f(p_e)\in Z$, so $f(e)\in E(U)$.
	Otherwise, write $p_e=v_{P,j}$ with $P\in\mathcal P$ and
	$j\in[r-1]$. The arc $(S_e,P)$ has label $j$, so
	$(C_{S_e},\phi_P(j))\in\RR$ by the embedding condition.
	Since $f(p_e)=\phi_P(j)$, we again have $f(e)\in E(U)$.
	Thus $f$ embeds $H$ in $U$, completing the proof.
\end{proof}

The next lemma constructs subsets $Q_1,\ldots,Q_k$ of $[0,1]$.
For a finite union $Q$ of real intervals, $|Q|$
denotes its total length; for a finite set $X$, $|X|$ denotes its
cardinality. Write $H_k=\sum_{j=1}^k1/j$ for each integer $k\ge1$, and
$J_W(j)=[(j-1)/W,j/W]$ for integers $W\ge1$ and $j\in[W]$.
For nonempty sets \(Q,Q'\subseteq\mathbb R\), set
\(\dist(Q,Q')=\inf\{|x-y|:x\in Q,\ y\in Q'\}\) and
\(\dist(x,Q)=\dist(\{x\},Q)\).

\begin{lemma}\label{lem:allocation}
	Let \(d\ge3\) and \(k\ge1\) be integers. There exist nonempty sets
	\(Q_1,\ldots,Q_k\subseteq[0,1]\), each a union of at most \(d^2\)
	closed intervals, with the following properties.
	\begin{enumerate}
		\renewcommand{\theenumi}{\roman{enumi}}
		\renewcommand{\labelenumi}{\textup{(\theenumi)}}
		\setlength{\itemsep}{0pt}
		\item\label{item:allocation-length}
		\(\sum_{i=1}^{k}|Q_i|\le1+H_{d-1}\lceil\log_d k\rceil\).
		\item\label{item:allocation-overlap}
		For every \(x\in[0,1]\),
		\(\bigl|\{i\in[k]:\min Q_i<x<\max Q_i\}\bigr|
		\le1+(d-1)\lceil\log_d k\rceil\).
		\item\label{item:allocation-partition}
		For any integers \(w_1\ge\cdots\ge w_k\ge0\) with
		\(W=\sum_{i=1}^k w_i>0\), there exist index sets
		\(S_1,\ldots,S_k\subseteq[W]\) satisfying
		\([W]=\bigsqcup_{i=1}^k S_i\) and, for each \(i\in[k]\),
		\(|S_i|=w_i\) and \(|J_W(j)\cap Q_i|>0\) for all \(j\in S_i\).
	\end{enumerate}
\end{lemma}

\begin{proof}
	Fix integers \(d\ge3\) and \(k\ge1\).
	We first construct the partitions used in a single subdivision.
	At step \(j\) we partition \([0,1)\) into \(P_1^{(j)},\ldots,
	P_j^{(j)}\), each of length \(1/j\). Start with
	\(P_1^{(1)}=[0,1)\). For \(j=2,\ldots,d\), remove the leftmost
	portion of length \(1/(j(j-1))\) from each \(P_i^{(j-1)}\).
	Let \(P_i^{(j)}\) be the remainder, of length
	\(1/(j-1)-1/(j(j-1))=1/j\). The removed portions together form
	\(P_j^{(j)}\). In particular \(P_i^{(j)}\subseteq P_i^{(i)}\) for \(i\le j\).
	Each removal introduces at most one new endpoint inside an interval
	of the common refinement constructed so far. There are therefore at
	most \(1+\sum_{j=2}^d(j-1)\le d^2\) intervals in this common
	refinement. Permute these intervals so that those in each part \(P_i^{(d)}\)
	are consecutive, applying the same permutation at every step \(j\).
	Each \(P_i^{(d)}\)
	is now an interval, and each \(P_i^{(i)}\) is a union of at most \(d^2\)
	intervals. We use half-open intervals during the construction and
	take the closure of each \(Q_i\) at the end.
	
	Start with \(Q_1=[0,1)\). At the beginning of a stage, \(\ell=d^v\)
	indices have disjoint intervals \(I_i\subseteq Q_i\) of length
	\(1/\ell\), tiling the unit interval. In each \(I_i\) use an affine
	copy of the preceding construction, writing \(P_u^{(j)}(i)\)
	for the copy of \(P_u^{(j)}\).
	For \(1\le u<d\), set \(Q_{u\ell+i}=P_u^{(u)}(i)\). At the next stage,
	index \(i\) keeps \(P_d^{(d)}(i)\subseteq I_i\subseteq Q_i\), and
	each new index \(u\ell+i\) takes \(P_u^{(d)}(i)\subseteq Q_{u\ell+i}\).
	The \(d\ell\) intervals so obtained all have length \(1/(d\ell)\). Perform
	\(\lceil\log_d k\rceil\) stages and retain the first \(k\) sets.
	The contribution to the sum of lengths in one stage is
	\[
	\sum_{i=1}^{\ell}\sum_{u=1}^{d-1}|Q_{u\ell+i}|
	=\sum_{i=1}^{\ell}\sum_{u=1}^{d-1}\frac{1}{u\ell}=H_{d-1},
	\]
	which proves \textup{(\ref{item:allocation-length})}.
	
	To prove \textup{(\ref{item:allocation-overlap})}, note that at each
	stage at most one interval \(I_i\) can have points on both
	sides of a given point. Only the \(d-1\) new sets inside that \(I_i\)
	can have points on both sides. Including \(Q_1\), there are at most
	\(1+(d-1)\lceil\log_d k\rceil\) such sets.
	Figure~\ref{fig:allocation} shows the
	subdivision of one \(I_i\).
	
	\begin{figure}[htb]
		\centering
		\begin{tikzpicture}[x=.58cm,y=.43cm,font=\small]
			\foreach \y/\name in {3/{i},2/{\ell+i},1/{2\ell+i},0/{3\ell+i}}{
				\node[anchor=east] at (-.20,\y) {\(\name\)};
				\draw[black!35,line width=.3pt] (0,\y-.26) rectangle (12,\y+.26);
			}
			\foreach \l/\u/\y in {0/12/3,0/12/2,3/7/1,9/11/1,6/10/0}{
				\fill[black!22] (\l,\y-.25) rectangle (\u,\y+.25);
			}
			\foreach \l/\u/\y in {9/12/3,0/3/2,3/6/1,6/9/0}{
				\fill[black!72] (\l,\y-.25) rectangle (\u,\y+.25);
			}
			\foreach \x in {0,3,6,9,12}
			\draw[black!45,densely dotted] (\x,-.36) -- (\x,3.36);
			\node[anchor=north] at (0,-.38) {\(0\)};
			\node[anchor=north] at (12,-.38) {\(1\)};
		\end{tikzpicture}
		\caption{A refinement with \(d=4\), with the interval \(I_i\) rescaled
			to unit length. Shading shows the positions available to each index
			inside \(I_i\). The dark quarters form the partition used at the next
			stage. The three new indices have available lengths \(1,1/2,1/3\).}
		\label{fig:allocation}
	\end{figure}
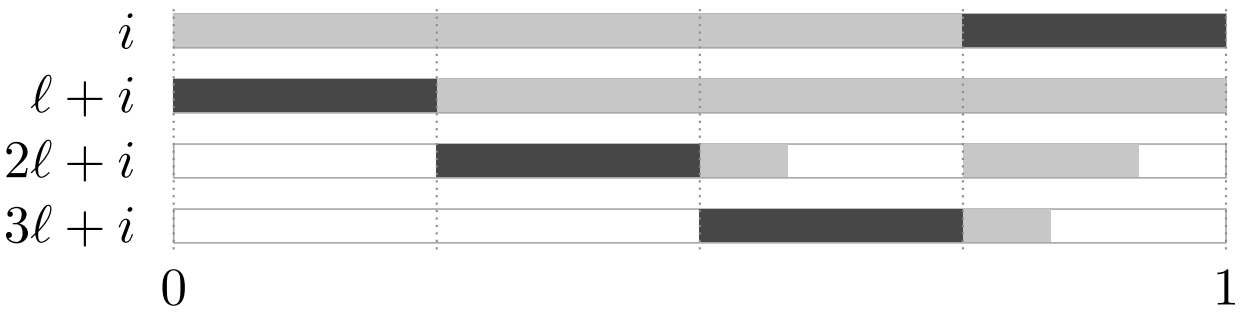
	
	To prove \textup{(\ref{item:allocation-partition})}, fix integers
	\(w_1\ge\cdots\ge w_k\ge0\) with \(W=\sum_{i=1}^k w_i>0\).
	Write \(Q(X)=\bigcup_{i\in X}Q_i\) for \(X\subseteq[k]\).
	We first prove that
	\begin{equation}\label{eq:allocation-prefix}
		|Q(X)|\ge\frac{|X|}{t}
		\qquad(X\subseteq[t],\ 1\le t\le k).
	\end{equation}
	We argue by induction on \(t\).
	For \(t=1\), use \(Q_1=[0,1]\). For \(t>1\), choose the stage with \(\ell<t\le d\ell\)
	and write \(t=h\ell+j\), \(0\le j<\ell\). The indices \(j+1,\ldots,t\)
	admit disjoint sets of length \(1/(h\ell)\) within their assigned sets.
	Indeed, in an interval \(I_i\) with \(i\le j\), assign \(P_u^{(h)}(i)\)
	to \(u\ell+i\) for \(1\le u\le h\). In an interval \(I_i\) with \(i>j\), use
	the same assignment for \(u<h\) and give \(P_h^{(h)}(i)\) to \(i\).
	If \(j=0\), the disjoint sets give \(|Q(X)|\ge |X|/t\).
	If \(j>0\), apply the induction hypothesis to \(X\cap[j]\) and count
	the disjoint sets for the indices in \(X\setminus[j]\). Thus
	\[
	|Q(X)|\ \ge\
	\max\left\{\frac{|X\cap[j]|}{j},\frac{|X\setminus[j]|}{h\ell}\right\}
	\ \ge\ \frac{|X|}{j+h\ell}.
	\]
	
	To pass to arbitrary nonincreasing demands, set \(w_{k+1}=0\).
	For \(X\subseteq[k]\), \eqref{eq:allocation-prefix} gives
	\(|X\cap[j]|\le j|Q(X\cap[j])|\le j|Q(X)|\). Consequently
	\begin{equation}\label{eq:allocation-hall}
		\begin{aligned}
			\sum_{i\in X}w_i
			=\sum_{j=1}^{k}(w_j-w_{j+1})|X\cap[j]|
			\le |Q(X)|\sum_{j=1}^{k} j(w_j-w_{j+1})
			=W|Q(X)|.
		\end{aligned}
	\end{equation}
	Give each of the \(w_i\) copies of \(i\) the neighbours \(j\in[W]\)
	for which \(|J_W(j)\cap Q_i|>0\). Since each \(J_W(j)\) has length
	\(1/W\), at least \(W|Q(X)|\) such intervals meet \(Q(X)\) in
	positive length. By~\eqref{eq:allocation-hall}, any set of copies
	with index set \(X\) has at least \(\sum_{i\in X}w_i\) neighbours.
	Hall's theorem gives a matching covering all copies.
	For each \(i\in[k]\), let \(S_i\subseteq[W]\) consist of the
	neighbours assigned to its \(w_i\) copies by this matching.
	Since \(\sum_{i=1}^k w_i=W\), we have
	\([W]=\bigsqcup_{i=1}^k S_i\). This completes the proof.
\end{proof}

We recall the ordered graphs of Becker, Panagiotou and Pasch~\cite{BPP26}.
Let \(\Sigma_3=\{1,2,3\}\). For each integer \(h\ge0\), regard
\(V_{h,3}=\bigcup_{k=0}^h\Sigma_3^k\) as the vertex set of a rooted
ternary tree of height \(h\). Its root is the empty word \(\emptyset\),
and each word \(v\) with \(|v|<h\) has three children
\(v\cdot1,v\cdot2,v\cdot3\). For \(v\in V_{h,3}\), let
\(V_v^+=\{u\in V_{h,3}:|u|>|v|,\ \pref_{|v|}(u)=v\}\)
be the set of strict descendants of \(v\).
For distinct \(v,u\in V_{h,3}\), \(v\) precedes \(u\) in
\emph{lexicographic order} if \(u\in V_v^+\), or if there is
an integer \(j\) with \(1\le j\le\min\{|v|,|u|\}\) such that
\(v_i=u_i\) for every \(1\le i<j\) and \(v_j<u_j\).
The \emph{eating order} is the reverse of this order.

For \(1\le k\le h\), order \(\Sigma_3^k\) lexicographically and
regard the order as cyclic, with \(3\cdots3\) followed by
\(1\cdots1\). For \(v\in\Sigma_3^k\) and an integer \(j\ge1\),
let \(v+j\) and \(v-j\) denote the \(j\)th successor and
predecessor of \(v\), respectively. For the empty word \(\emptyset\), set
\(\emptyset+j=\emptyset-j=\emptyset\) for \(j\ge1\).

We now define \(T_{h,3}^*\) on \(V_{h,3}\).
For \(v\in V_{h,3}\) with \(|v|<h\), let \(z=(v+1)\cdot1\),
and let \(V_v^*\) consist of the last
\(\lfloor(1+|V_z^+|)/2\rfloor\) vertices of
\(\{z\}\cup V_z^+\) in eating order.
For \(|v|=h\), set \(V_v^*=\emptyset\). Define
\[
E(T_{h,3}^*)=\biggl\{\{v,u\}:v,u\in V_{h,3},\ u\ne v,
u\in V_v^+\cup\bigcup_{j=1}^{2}(\{v-j\}\cup V_{v-j}^+)\cup V_v^*\biggr\}.
\]

For integers \(w\ge1\) and \(h\ge0\), let \(T_h^w\) have vertex
set \(V_{h,3}\times[w+1]\), with distinct vertices \((u,i)\) and
\((v,j)\) adjacent if and only if \(u=v\) or
\(\{u,v\}\in E(T_{h,3}^*)\).
In the eating order on \(V(T_h^w)\), the vertices
\((v,w+1),\ldots,(v,1)\) are consecutive, and these sequences
follow the eating order of \(v\) on \(V_{h,3}\).
For integers \(n,w\ge1\), choose the least \(h\ge0\) such that
\(n\le(w+1)|V_{h,3}|\), and let \(U_n^w\) be the subgraph of
\(T_h^w\) induced by the last \(n\) vertices in eating order.

\begin{lemma}[{Becker, Panagiotou and Pasch~\cite[Lemma~19]{BPP26}}]
	\label{lem:bpp-size}
	Let \(w=w(n)\ge1\) be an integer with \(w=o(n)\) as
	\(n\to\infty\). The graph \(U_n^w\) has
	\[
	\frac{19}{6\ln 3}(w+1)n\ln(n/w)+O(wn)
	\]
	edges.
\end{lemma}

For each integer \(w\ge1\), let \(\mathcal G_w\) be the class of
nonempty ordered graphs \(G_0\) admitting an order-preserving
isomorphism onto the subgraph of some \(T_h^w\) induced by its
last \(|G_0|\) vertices in eating order.
In particular, \(U_n^w\in\mathcal G_w\).

\begin{lemma}[{Becker, Panagiotou and Pasch~\cite[Observation~23]{BPP26}}]
	\label{lem:bpp-suffix}
	Let \(w\ge1\) be an integer, and let \(G_0\in\mathcal G_w\)
	have vertices \(v_1,\ldots,v_{|G_0|}\)
	in eating order. For an integer \(0\le t<|G_0|\), set
	\(U=G_0[\{v_{t+1},\ldots,v_{|G_0|}\}]\).
	Then \(U\in\mathcal G_w\).
\end{lemma}

A \emph{tree-decomposition} of a graph \(G\) consists of a tree
\(T\) and sets \(X_t\subseteq V(G)\), one for each \(t\in V(T)\),
such that \(\bigcup_{t\in V(T)}X_t=V(G)\), each edge of \(G\)
has both endpoints in some \(X_t\), and
\(T[\{t\in V(T):x\in X_t\}]\) is connected for every \(x\in V(G)\).
The \emph{treewidth} \(\operatorname{tw}(G)\) is the minimum of
\(\max_{t\in V(T)}|X_t|-1\) over all tree-decompositions of \(G\).

\begin{lemma}[{Becker, Panagiotou and Pasch~\cite[Lemma~26, first assertion]{BPP26}}]
	\label{lem:bpp-embedding}
	Let \(w\ge1\) be an integer, and let \(G_0\in\mathcal G_w\)
	have vertices \(x_1,\ldots,x_{|G_0|}\) in eating order.
	Let \(G\) be a graph with \(\operatorname{tw}(G)\le w\) and
	\(|G|\le|G_0|-(w+1)\).
	Then there exists an embedding \(\psi:V(G)\to V(G_0)\) such that
	\(\psi(V(G))=\{x_i:i\in[|G|]\}\).
\end{lemma}

For each integer \(q\ge1\), set \(G_0=U_{q+3}^2\), and let
\(v_1,\ldots,v_{q+3}\) be the vertices of \(G_0\) in eating order.
We reserve the last three vertices because Lemma~\ref{lem:bpp-embedding}
with \(w=2\) requires the host to have at least three more vertices
than the graph to be embedded.
Partition \([(r-1)q]\) into consecutive \emph{parts}
\(C_i=\{(r-1)(i-1)+1,\ldots,(r-1)i\}\), with \(C_i\) corresponding
to \(v_i\) for each \(i\in[q]\).
Define the \emph{interval system} \(\mathcal I_q=(\CC,\RR)\) on
\([(r-1)q]\) by \(\CC=\{C_i:i\in[q]\}\) and
\[
\RR=\{(C_i,u):i,j\in[q],\ \{v_i,v_j\}\in E(G_0),\ u\in C_j\}.
\]
A \emph{host interval} is a union \(I\) of consecutive
parts. Its \emph{length} is the number of parts in \(I\), namely
\(|I|/(r-1)\).

We use the construction of Becker, Panagiotou and Pasch~\cite{BPP26} and Lemmas~\ref{lem:bpp-size}--\ref{lem:bpp-embedding} to construct the interval systems required in Lemma~\ref{lem:local}.

\begin{lemma}\label{thm:interval}
	Let \(q\ge1\) be an integer, and let \(\mathcal I_q=(\CC,\RR)\)
	be the interval system on \([(r-1)q]\). Then the following hold.
	\begin{enumerate}
		\renewcommand{\theenumi}{\roman{enumi}}
		\renewcommand{\labelenumi}{\textup{(\theenumi)}}
		\setlength{\itemsep}{0pt}
		\item\label{item:interval-counts}
		\(|\CC|=q\) and \(|\RR|=O_r(q\ln(q+1))\).
		\item\label{item:interval-universality}
		For all integers \(i,t\ge1\) with \(i+t-1\le q\), the system
		\(\mathcal I_q[C_i\cup\cdots\cup C_{i+t-1}]\) is universal.
	\end{enumerate}
\end{lemma}

\begin{proof}
	Fix an integer \(q\ge1\), and write \(\mathcal I_q=(\CC,\RR)\).
	Let \(G_0=U_{q+3}^2\), with vertices \(v_1,\ldots,v_{q+3}\) in
	eating order. To prove \textup{(\ref{item:interval-counts})}, note that
	\(\CC=\{C_i:i\in[q]\}\), so \(|\CC|=q\).
	By Lemma~\ref{lem:bpp-size} with \(n=q+3\) and \(w=2\),
	\[
	|\RR|=2(r-1)\,e\bigl(G_0[\{v_1,\ldots,v_q\}]\bigr)
	\le2(r-1)\,e(G_0)=O_r\bigl(q\ln(q+1)\bigr).
	\]
	
	To prove \textup{(\ref{item:interval-universality})}, fix integers \(i,t\ge1\) with
	\(i+t-1\le q\), and set \(I=C_i\cup\cdots\cup C_{i+t-1}\).
	It suffices to embed every \(D\in\mathcal D\) with \(|D|=t\)
	in \(\mathcal I_q[I]\).
	Let \(H\) be the underlying simple graph of \(D\).
	Each component of \(H\) has at most one cycle, so
	\(\operatorname{tw}(H)\le2\).
	By Lemma~\ref{lem:bpp-suffix},
	\(G_i=G_0[\{v_i,\ldots,v_{q+3}\}]\in\mathcal G_2\).
	Since \(|H|=t\le q+1-i=|G_i|-3\),
	Lemma~\ref{lem:bpp-embedding}, with \(w=2\), gives an embedding
	\(\psi:V(H)\to V(G_i)\) satisfying
	\(\psi(V(H))=\{v_i,\ldots,v_{i+t-1}\}\).
	
	For \(x\in V(D)\) with \(\psi(x)=v_k\), define
	\(\phi_x(j)=(r-1)(k-1)+j\) for \(j\in[r-1]\), and set
	\(C_x=\phi_x([r-1])\).
	Then \(C_x\in\CC\), each \(\phi_x:[r-1]\to C_x\) is a bijection, and
	\[
	\bigsqcup_{x\in V(D)}C_x
	=\{(r-1)(i-1)+1,\ldots,(r-1)(i+t-1)\}=I.
	\]
	For every arc \((x,y)\) of \(D\) with label \(j\),
	\(\psi(x)\psi(y)\in E(G_0)\), so
	\((C_x,\phi_y(j))\in\RR\).
	Hence \(\mathcal I_q[I]\) is universal, completing the proof.
\end{proof}

    To construct the bipartite graph in the following lemma, we use the method of Kautz and Singleton~\cite{KS}.

\begin{lemma}\label{lem:evaluation}
	Let \(q\) be prime and let \(M,t\ge1\) be integers with \(M\le q^t\).
	There is a bipartite graph \(B\) with parts \([M]\) and \(Y\)
	such that \(|Y|=q^2\), \(d_B(v)=q\) for every \(v\in[M]\), and
	\[
	|N_{B}(X')|\ge\frac{q^2|X'|}{q+(t-1)(|X'|-1)}
	\qquad(\emptyset\ne X'\subseteq[M]).
	\]
\end{lemma}

\begin{proof}
	Fix a prime \(q\) and integers \(M,t\ge1\) with \(M\le q^t\),
	and let \(\FF_q\) be the field with \(q\) elements.
	There are \(q^t\) polynomials in \(\FF_q[x]\) of degree less
	than \(t\), since each of the coefficients of
	\(1,x,\ldots,x^{t-1}\) has \(q\) possible values.
	Since \(M\le q^t\), choose \(M\) distinct such polynomials
	\(f_1,\ldots,f_M\), and assign \(f_v\) to vertex \(v\in[M]\).
	
	Set \(Y=\FF_q\times\FF_q\), so \(|Y|=q^2\).
	Define a bipartite graph \(B\) with parts \([M]\) and \(Y\) by
	\(N_B(v)=\{(x,f_v(x)):x\in\FF_q\}\) for \(v\in[M]\).
	For each \(v\in[M]\), the map \(x\mapsto(x,f_v(x))\) is
	injective on \(\FF_q\), so \(d_B(v)=|N_B(v)|=q\).
	
	To prove the remaining inequality, fix
	\(\emptyset\ne X'\subseteq[M]\), and set
	\(c_z=|N_B(z)\cap X'|\) for \(z\in Y\).
	Distinct polynomials agree at at most \(t-1\)
	field elements, whence
	\[
	\sum_zc_z=q|X'|,\qquad
	\sum_zc_z(c_z-1)
	=\sum_{\substack{u,v\in X'\\u\ne v}}|N_{B}(u)\cap N_{B}(v)|
	\le(t-1)|X'|(|X'|-1).
	\]
	Consequently Cauchy--Schwarz gives
	\[
	q^2|X'|^2
	\le |N_{B}(X')|\sum_zc_z^2
	\le |N_{B}(X')||X'|\bigl(q+(t-1)(|X'|-1)\bigr),
	\]
	{which proves the lemma.}
\end{proof}

We use the following vertex order in the local embeddings.
Let \(D\in\mathcal D\), and delete one arc from each directed
cycle of \(D\). Each component of the resulting digraph is a
tree directed towards its unique vertex of outdegree zero,
which we take as its root.

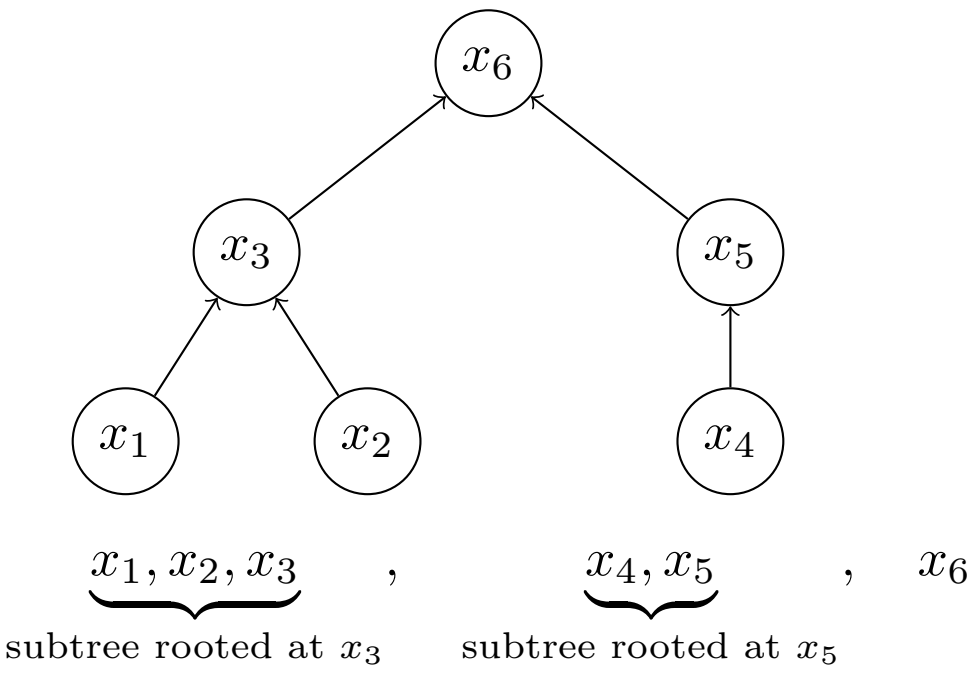
\begin{figure}[htb]
	\centering
	\begin{tikzpicture}[x=1cm,y=1cm,font=\small,
		vertex/.style={circle,draw,fill=white,
			minimum size=7mm,inner sep=1pt}]
		\node[vertex] (x6) at (0,2.5) {\(x_6\)};
		\node[vertex] (x3) at (-1.6,1.25) {\(x_3\)};
		\node[vertex] (x5) at (1.6,1.25) {\(x_5\)};
		\node[vertex] (x1) at (-2.4,0) {\(x_1\)};
		\node[vertex] (x2) at (-.8,0) {\(x_2\)};
		\node[vertex] (x4) at (1.6,0) {\(x_4\)};
		\draw[->] (x1) -- (x3);
		\draw[->] (x2) -- (x3);
		\draw[->] (x3) -- (x6);
		\draw[->] (x4) -- (x5);
		\draw[->] (x5) -- (x6);
		\node[anchor=north] at (0,-.6)
		{\(\underbrace{x_1,x_2,x_3}_{\text{subtree rooted at }x_3},\quad
			\underbrace{x_4,x_5}_{\text{subtree rooted at }x_5},\quad x_6\)};
	\end{tikzpicture}
	\caption{A postorder of a rooted tree, with arcs directed towards
		the root \(x_6\). The subtree rooted at \(x_3\) has three vertices
		and is listed before the two-vertex subtree rooted at \(x_5\).
		Each vertex follows all vertices in its child subtrees.}
	\label{fig:postorder}
\end{figure}

A \emph{postorder} of this rooted forest is an ordering of
\(V(D)\) in which the vertices of every rooted subtree are
consecutive, with its root last. At each vertex, we order its
child subtrees \(T_1,\ldots,T_t\) so that
\(|T_1|\ge\cdots\ge|T_t|\), with ties resolved arbitrarily.
The trees of the forest may occur in any order.
Throughout, a postorder of \(D\) means an order obtained in this way.
Figure~\ref{fig:postorder} illustrates such an order for a rooted tree.

\noindent\begin{minipage}{\linewidth}
	\begin{lemma}\label{lem:postorder}
		Let \(D\in\mathcal D\), and let
		\(d,t\ge1\) be integers with \(t\le |D|\).
		Fix a postorder of \(D\), and let \(S\) consist of the first
		\(t\) vertices in this order. For \(y\in V(D)\setminus S\),
		let \(c(y)\) be the number of children of \(y\) in \(S\).
		Then the following hold.
		\begin{enumerate}
			\renewcommand{\theenumi}{\roman{enumi}}
			\renewcommand{\labelenumi}{\textup{(\theenumi)}}
			\setlength{\itemsep}{0pt}
			\item\label{item:postorder-counts}
			\(\bigl|\{y\in V(D)\setminus S:c(y)>0\}\bigr|\le1+\log t\)
			and \(\bigl|\{y\in V(D)\setminus S:c(y)\ge d\}\bigr|\le1+\log_{d+1}t\).
			\item\label{item:postorder-arcs}
			Every undeleted arc with exactly one endpoint in \(S\) is
			directed from \(S\) to \(V(D)\setminus S\).
			\item\label{item:postorder-cycle}
			At most one deleted cycle arc has exactly one endpoint in \(S\).
		\end{enumerate}
	\end{lemma}
\end{minipage}\par

\begin{proof}
	Let \(D\in\mathcal D\), and let
	\(d,t\ge1\) be integers with \(t\le |D|\).
	Fix a postorder \(v_1,\ldots,v_{|D|}\) of \(D\), and set
	\(S=\{v_1,\ldots,v_t\}\).
	
	To prove \textup{(\ref{item:postorder-counts})}, let
	\(x_1,\ldots,x_j\) be the vertices of
	\(\{y\in V(D)\setminus S:c(y)>0\}\), listed in postorder.
	We may assume \(j\ge1\), since otherwise both bounds hold.
	For \(i\in[j]\), let \(T_i\) be the subtree rooted at \(x_i\),
	and set \(c_i=c(x_i)\) and \(t_i=|V(T_i)\cap S|\).
	The vertices of \(T_i\) are consecutive in postorder.
	Since \(c_i>0\) and \(x_i\notin S\), we have \(v_t\in V(T_i)\),
	and hence \(T_1\subseteq\cdots\subseteq T_j\).
	
	For \(2\le i\le j\), let \(T\) be the child subtree of \(x_i\)
	containing \(T_{i-1}\). The \(c_i\) child subtrees with roots
	in \(S\) are contained in \(S\) and precede \(T\), so each
	has at least \(|T|\) vertices by the size ordering.
	Since child subtrees are pairwise disjoint,
	\(t_i\ge |V(T)\cap S|+c_i|T|\ge(1+c_i)t_{i-1}\).
	As \(t_1\ge c_1\ge1\), iteration gives
	\[
	t\ge t_j\ge c_1\prod_{i=2}^j(1+c_i)\ge2^{j-1}.
	\]
	Thus \(j\le1+\log t\), and
	\[
	\bigl|\{i\in[j]:c_i\ge d\}\bigr|
	\le1+\sum_{i=2}^j\log_{d+1}(1+c_i)
	\le1+\log_{d+1}t.
	\]
	
	To prove \textup{(\ref{item:postorder-arcs})}, let \((v_p,v_q)\)
	be an undeleted arc. Then \(p<q\), and
	\(|\{v_p,v_q\}\cap S|=1\) implies \(p\le t<q\).
	
	Finally, for \textup{(\ref{item:postorder-cycle})}, any weak
	component \(D'\) satisfying \(0<|V(D')\cap S|<|D'|\) contains
	\(v_t\), since its vertices are consecutive in postorder.
	There is at most one such component, and at most one arc was
	deleted from it. This completes the proof.
\end{proof}

A \emph{complete join} between disjoint vertex sets \(V',V''\)
consists of all relations \((C,v)\) with \(C\in\CC\) and either
\(C\subseteq V'\), \(v\in V''\), or \(C\subseteq V''\), \(v\in V'\).

For the next lemma, fix integers \(m,b_1,P,\ell\ge1\),
\(z\ge0\), and \(d\ge3\). Set
\(p=\lceil\log(3b_1+1)\rceil+2\) and
\(h=\lceil\log_{d+1}(3b_1+1)\rceil+2\).
Assume \(\ln(b_1+1)\le P\le b_1\le m\) and \(h+z\le m\).
Let an ordered vertex set \(V\) be partitioned into consecutive
intervals \(J_0,V_0,X,Y,J_1\), in this order, with
\(b_1,m,h+z,P,b_1\) parts, respectively.

\begin{lemma}\label{lem:local}
	Let \((\CC_0,\RR_0)\) be a universal system on \(V_0\)
	with \(|\CC_0|\le2m\). Let \(B\) be a bipartite graph with parts
	\(V_0\) and the family of parts of \(Y\) such that
	\(e(B)\le (r-1)m\ell\) and
	\(|N_{B}(X')|\ge d|X'|\) for every \(X'\subseteq V_0\) with
	\(|X'|\le (r-1)p\).
	Then there is a system \(\mathcal S=(\CC,\RR)\) on \(V\) with
	\(\CC_0\subseteq\CC\), \(\RR_0\subseteq\RR\), and
	\(|\RR\setminus\RR_0|=O_r(m(h+z+\ell)+Pb_1)\).
	For every host interval \(V'\subseteq V\) with
	\(V_0\cup X\cup Y\subseteq V'\), the following hold.
	\begin{enumerate}
		\renewcommand{\theenumi}{\roman{enumi}}
		\renewcommand{\labelenumi}{\textup{(\theenumi)}}
		\setlength{\itemsep}{0pt}
		\item\label{item:local-universality}
		\(\mathcal S[V']\) is universal.
		\item\label{item:local-prescribed}
		For every \(D\in\mathcal D\) with \((r-1)|D|=|V'|\) and every
		\(Z'\subseteq V(D)\) with \(|Z'|\le z\), there is an embedding
		\((C_x,\phi_x)_{x\in V(D)}\) of \(D\) in \(\mathcal S[V']\)
		such that \(C_x\) is a part of \(X\) for every \(x\in Z'\).
	\end{enumerate}
\end{lemma}

\begin{proof}
	Let \(m,b_1,P,\ell\ge1\), \(z\ge0\), and \(d\ge3\) be integers
	with \(\ln(b_1+1)\le P\le b_1\le m\) and \(h+z\le m\).
	Let \((\CC_0,\RR_0)\) be a universal system on \(V_0\) with
	\(|\CC_0|\le2m\), and let \(B\) be a bipartite graph satisfying
	the hypotheses of the lemma.
	To construct \(\mathcal S\), set
	\[
	\CC=\CC_0\cup\{C:C\text{ is a part of }J_0\cup X\cup Y\cup J_1\}.
	\]
	Start with \(\RR=\RR_0\), and add \((C,v)\) for each
	\(vC\in E(B)\), where \(v\in V_0\) and \(C\) is a part of \(Y\).
	This adds \(e(B)\le (r-1)m\ell\) relations.
	
	Add to \(\RR\) all pairs \((C,v)\) with \(C\in\CC\),
	\(v\notin C\), and either \(C\cup\{v\}\subseteq X\) or
	\(C\cup\{v\}\subseteq Y\).
	Add the complete joins between \(X\) and \(V\setminus X\),
	and between \(Y\) and \(J_0\cup J_1\).
	Finally, add the relations of \(\mathcal I_{2b_1}\) on
	\(J_0\cup J_1\), with the vertex order induced by \(V\).
	
	We now bound \(|\RR\setminus\RR_0|\).
	Since \(P\le b_1\le m\) and \(h+z\le m\), we have
	\(|V|=(r-1)(m+2b_1+h+z+P)\le5(r-1)m\) and
	\(|\CC|=|\CC_0|+2b_1+h+z+P\le6m\).
	The number of relations \((C,v)\) with \(C\subseteq X\) or
	\(v\in X\) is at most
	\((h+z)|V|+|\CC||X|=O_r(m(h+z))\).
	Counting also the relations within \(Y\), between \(Y\) and
	\(J_0\cup J_1\), and from \(\mathcal I_{2b_1}\) and \(B\),
	and using \(\ln(b_1+1)\le P\le b_1\), we obtain
	\[
	\begin{aligned}
		|\RR\setminus\RR_0|
		&\le O_r\bigl(m(h+z)\bigr)+(r-1)P^2+4(r-1)Pb_1+O_r\bigl(b_1\ln(b_1+1)\bigr)+(r-1)m\ell\\
		&=O_r\bigl(m(h+z+\ell)+Pb_1\bigr).
	\end{aligned}
	\]
	
	To prove \textup{(\ref{item:local-universality})}, fix a host interval
	\(V'\subseteq V\) with \(V_0\cup X\cup Y\subseteq V'\).
	Set \(J_0^+=J_0\cap V'\), \(J_1^-=J_1\cap V'\), and
	\(t=(|J_0^+|+|J_1^-|)/(r-1)\le2b_1\).
	Let \(D\in\mathcal D\) satisfy
	\(|D|=|V'|/(r-1)=m+h+z+P+t\).
	If \(t>0\), then \(J_0^+\cup J_1^-\) is an interval in the order
	on \(J_0\cup J_1\).
	
	Choose any \(Z\subseteq V(D)\) with \(|Z|=z\).
	Fix a postorder of \(D-Z\), and let \(S\) consist of its first
	\(P+t\) vertices. In the rooted forest of \(D-Z\), let \(c(y)\)
	be the number of children of \(y\) in \(S\), for
	\(y\in V(D)\setminus(Z\cup S)\).
	Since \(P+t\le3b_1\), Lemma~\ref{lem:postorder} gives
	\[
	\bigl|\{y:c(y)>0\}\bigr|\le1+\log (3b_1)\le p,\qquad
	\bigl|\{y:c(y)\ge d\}\bigr|\le1+\log_{d+1}(3b_1).
	\]
	Choose \(T\subseteq V(D)\setminus(Z\cup S)\) with \(|T|=h\) and
	\(\{y:c(y)\ge d\}\subseteq T\).
	We also require \(\{x,y\}\setminus S\subseteq T\) for every arc
	\((x,y)\) deleted from a directed cycle of \(D-Z\) with
	\(|\{x,y\}\cap S|=1\).
	Since at most \(2+\log_{d+1}(3b_1)\le h\) vertices must belong to
	\(T\) and \(|V(D)\setminus(Z\cup S)|=m+h\), such a set \(T\) exists.
	
	Set \(D_0=D-(Z\cup S\cup T)\), so \(|D_0|=m\).
	By universality, choose an embedding
	\((C_y,\phi_y)_{y\in V(D_0)}\) of \(D_0\) in \((\CC_0,\RR_0)\).
	Since \(|Z\cup T|=z+h=|X|/(r-1)\), write
	\(X=\bigsqcup_{x\in Z\cup T}C_x\), where each \(C_x\) is a part
	of \(X\), and choose a bijection \(\phi_x:[r-1]\to C_x\) for each
	\(x\in Z\cup T\).
	
	By the choice of \(T\) and Lemma~\ref{lem:postorder}, every arc
	between \(S\) and \(V(D_0)\) has the form \((x,y)\), where
	\(x\in S\) and \(y\in V(D_0)\) is the parent of \(x\) in the
	rooted forest of \(D-Z\).
	Set \(S_1=\{x\in S:\exists\,y\in V(D_0),\ (x,y)\in A(D)\}\).
	Define \(g:S_1\to V_0\) by \(g(x)=\phi_y(j)\), where
	\(y\in V(D_0)\) is the unique vertex with \((x,y)\in A(D)\)
	and \(j\) is the label of \((x,y)\).
	To preserve these arcs, it suffices to choose pairwise distinct
	\(C_x\in N_B(g(x))\) for \(x\in S_1\), since then
	\((C_x,g(x))\in\RR\).
	
	The sets \(C_y\), \(y\in V(D_0)\), partition \(V_0\), and hence
	\[
	|g(S_1)|\le (r-1)\bigl|\{y\in V(D_0):c(y)>0\}\bigr|\le (r-1)p.
	\]
	For every \(y\in V(D_0)\) and \(v\in C_y\), we also have
	\(|g^{-1}(v)|\le c(y)<d\), since \(y\notin T\).
	We apply Hall's theorem to the family \((N_B(g(x)))_{x\in S_1}\).
	For every \(S_1'\subseteq S_1\), we have \(|g(S_1')|\le (r-1)p\), so
	\[
	\begin{aligned}
		|S_1'|
		=\sum_{v\in g(S_1')}|S_1'\cap g^{-1}(v)|
		\le d|g(S_1')|
		\le |N_B(g(S_1'))|
		=\left|\bigcup_{x\in S_1'}N_B(g(x))\right|.
	\end{aligned}
	\]
	Hence there are pairwise distinct \(C_x\in N_B(g(x))\) for
	\(x\in S_1\). For each \(x\in S_1\), choose a bijection
	\(\phi_x:[r-1]\to C_x\).
	
	Since \(|S_1|\le P\le |S|\), choose \(S_2\subseteq S\) with
	\(S_1\subseteq S_2\) and \(|S_2|=P\).
	For \(x\in S_2\setminus S_1\), choose parts \(C_x\) of \(Y\)
	and bijections \(\phi_x:[r-1]\to C_x\) such that
	\(Y=\bigsqcup_{x\in S_2}C_x\).
	Since \(|S\setminus S_2|=t\), Lemma~\ref{thm:interval} gives
	an embedding \((C_x,\phi_x)_{x\in S\setminus S_2}\) of
	\(D[S\setminus S_2]\) in
	\(\mathcal I_{2b_1}[J_0^+\cup J_1^-]\) when \(t>0\).
	
	For an arc \((x,y)\in A(D)\) with label \(j\), the relations
	within \(X\) and between \(X\) and \(V\setminus X\) give
	\((C_x,\phi_y(j))\in\RR\) if
	\(\{x,y\}\cap(Z\cup T)\ne\emptyset\).
	For \(x,y\in S\) with \(\{x,y\}\cap S_2\ne\emptyset\), this
	follows from the relations within \(Y\) and between \(Y\) and
	\(J_0\cup J_1\).
	The other arcs are preserved by the embeddings of \(D_0\) and
	\(D[S\setminus S_2]\), and by the choice of \(C_x\) for \(x\in S_1\).
	Thus \((C_x,\phi_x)_{x\in V(D)}\) is an embedding of \(D\) in
	\(\mathcal S[V']\), proving \textup{(\ref{item:local-universality})}.
	
	For \textup{(\ref{item:local-prescribed})}, fix
	\(Z'\subseteq V(D)\) with \(|Z'|\le z\), and choose
	\(Z'\subseteq Z\subseteq V(D)\) with \(|Z|=z\).
	The embedding assigns every vertex of \(Z'\) to a part of \(X\).
	This completes the proof.
\end{proof}

\subsection{Proof of the upper bound of Theorem~\ref{thm:critical}}\label{sec:construction}
We now construct the universal systems required by
Lemma~\ref{lem:reduction}. Throughout the construction, set
$\alpha=1-1/(2r)$ and, for each integer $N\ge1$, set
$m=\lfloor N^\alpha\rfloor$ and $L=\lceil\log m\rceil$.

\begin{proposition}\label{prop:recurrence}
	For all integers $N\ge1$ and $d\ge3$, there exist universal systems
	$\mathcal S_{N,d}=(\CC_{N,d},\RR_{N,d})$ on $[(r-1)N]$ satisfying
	$|\CC_{N,d}|\le(1+1/d)N$ and
	$\{(r-1)(i-1)+1,\ldots,(r-1)i\}\in\CC_{N,d}$ for every $i\in[N]$.
	There also exist constants $N_0\ge2$ and $c_0>0$, depending only on $r$,
	such that for all $N\ge N_0$ with $L\ge2^{d^8}$,
	\[
	\frac{|\RR_{N,d}|}{N}\le\frac{|\RR_{m,d}|}m+\ln\frac Nm
	+c_0\frac{\ln N}{\ln d}.
	\]
\end{proposition}

\begin{proof}
	Choose $N_0$ sufficiently large and fix an integer $d\ge3$.
	We construct $\mathcal S_{N,d}$ and prove the proposition
	by induction on $N$.
	
	If $N<N_0$ or $L<2^{d^8}$, set
	$\mathcal S_{N,d}=\mathcal I_{N}$.
	By Lemma~\ref{thm:interval}, $\mathcal S_{N,d}$ is universal.
	Since $\CC_{N,d}=\{\{(r-1)(i-1)+1,\ldots,(r-1)i\}:i\in[N]\}$,
	we have $|\CC_{N,d}|=N$. Thus the assertions hold in this case.
	
	Suppose now that $N\ge N_0$ and $L\ge2^{d^8}$.
	Since $0<\alpha<1$ and $N\ge2$, we have $1\le m<N$.
	The induction hypothesis therefore gives a universal system
	$\mathcal S_{m,d}$ on $[(r-1)m]$ with at most $(1+1/d)m$
	admissible sets.
	We construct $\mathcal S_{N,d}$ using copies of
	$\mathcal S_{m,d}$ and prove universality. We then count the
	relations to establish the bound on $|\RR_{N,d}|$.
	All implicit constants depend only on $r$, and all asymptotic
	estimates are uniform for $d\ge3$ with $2^{d^8}\le L$.
	
	\medskip
	\noindent\textbf{Construction of $\mathcal S_{N,d}$.}\par\nopagebreak[4]
	
	We first choose the parameters for Lemma~\ref{lem:local}.
	Let $b_0=\lfloor md/L\rfloor$ and $b_1=\lfloor md^5/L\rfloor$.
	Since $L=\lceil\log m\rceil$ and $3\le d\le(\log L)^{1/8}$,
	we have $b_0\asymp md/L$ and $b_1\asymp md^5/L=o(m)$.
	In particular, $1\le b_0\le b_1$ for sufficiently large $N_0$.
	Let $\ell$ be the least prime satisfying $\ell\ge8(r-1)L/d^3$, and set
	$p=\lceil\log (3b_1+1)\rceil+2$,
	$h=\lceil\log_{d+1}(3b_1+1)\rceil+2$ and $z=\lceil1000m/b_0\rceil$.
	
	We first verify the inequalities $\ln(b_1+1)\le\ell^2\le b_1\le m$ and
	$h+z\le m$ required by Lemma~\ref{lem:local} with $P=\ell^2$.
	By Bertrand's postulate, $8(r-1)L/d^3\le\ell\le32(r-1)L/d^3$,
	so $\ell^2\asymp_r L^2/d^6$.
	Since $d\le(\log L)^{1/8}$, we have $L=o(\ell^2)$ and $\ell^2=o(b_1)$.
	Also, $h+z=O(L)=o(m)$ and $\ln(b_1+1)=O(L)$.
	Thus the required inequalities hold for sufficiently large $N_0$.
	
	We next construct the auxiliary graph $B$ required by
	Lemma~\ref{lem:local}.
	Set $t_0=\lceil\log_\ell((r-1)m)\rceil$, so $(r-1)m\le\ell^{t_0}$.
	By Lemma~\ref{lem:evaluation}, there is a bipartite graph $B$
	with two parts $[(r-1)m]$ and $[\ell^2]$ such that every vertex
	of $[(r-1)m]$ has degree $\ell$.
	It remains to show that $|N_B(X')|\ge d|X'|$ for every
	$X'\subseteq[(r-1)m]$ with $|X'|\le (r-1)p$.
	Fix $X'\subseteq[(r-1)m]$ with $1\le|X'|\le (r-1)p$.
	Since $b_1\le m$, we have $3b_1+1\le4m$ and
	$p\le\lceil\log (4m)\rceil+2=L+4\le2L$, so $|X'|\le2(r-1)L$.
	Since $L\ge2^{d^8}$, we have $\log L\ge d^8$ and
	$\log \ell\ge\log L-3\log d+3\ge\tfrac12\log L$.
	For sufficiently large $N_0$, $\log ((r-1)m)\le2L$, and hence
	$t_0-1\le\log ((r-1)m)/\log \ell\le4L/\log L$.
	
	Using $\ell\le32(r-1)L/d^3$ and $\log L\le Ld^3$, we obtain
	\[
	\ell+(t_0-1)(|X'|-1)
	\le\frac{32(r-1)L}{d^3}+\frac{8(r-1)L^2}{\log L}
	\le\frac{40(r-1)L^2}{\log L}.
	\]
	Lemma~\ref{lem:evaluation} and $\ell\ge8(r-1)L/d^3$ now give
	\[
	\begin{aligned}
	\frac{|N_{B}(X')|}{|X'|}
	&\ge\frac{\ell^2}{\ell+(t_0-1)(|X'|-1)}
	\ge\frac{64(r-1)^2L^2/d^6}{40(r-1)L^2/\log L}\\
	&=\frac{8(r-1)\log L}{5d^6}\ge\frac{8(r-1)}{5}d^2\ge d.
	\end{aligned}
	\]
	Since $e(B)=(r-1)m\ell$ and $\mathcal S_{m,d}$ is universal
	with at most $(1+1/d)m\le2m$ admissible sets by induction,
	all hypotheses of Lemma~\ref{lem:local} hold.
	
	{We now partition $[(r-1)N]$ so that
		Lemma~\ref{lem:local} can be applied to copies of $\mathcal S_{m,d}$.
		Set $c=m+h+z+\ell^2$, $R=\lceil N/b_1\rceil$ and}
	\(K=24\lceil N/(b_0+1)\rceil+\lceil\log (R+1)\rceil+3\).
	The definitions and $b_0\le b_1$ give
	$K+R=O(N/b_0+\ln N)=O_r((N/m)L/d)=o(m)$,
	using $m\asymp N^\alpha$, $L\asymp_r\ln N$ and $\alpha>1/2$.
	Also, $c+b_1=m+o(m)$ since $h+z+\ell^2+b_1=o(m)$.
	Write $N-K-R=q(c+b_1)+\tau$, where $q,\tau$ are integers
	with $0\le\tau<c+b_1$.
	Since $m=o(N)$, we have $q\asymp N/m$ and
	$1\le q\le N/m$ for sufficiently large $N_0$.
	
	Partition $[(r-1)N]$ into consecutive intervals in the order
	\[
	V_1,J_1,V_2,J_2,\ldots,V_q,J_q,J_*,X_*,E .
	\]
	Each $V_i$ has length $c$, and each $J_i$ has length $b_1$.
	The intervals $J_*,X_*,E$ have lengths $\tau,K,R$, respectively.
	Label the $(r-1)R$ vertices of $E$ as $\xi_1,\ldots,\xi_{(r-1)R}$.
	The intervals $V_1\cup J_1$, $J_{i-1}\cup V_i\cup J_i$
	for $2\le i\le q$, and $J_q\cup J_*\cup X_*\cup E$
	all have length less than $2m$, since $\tau<c+b_1$ and
	\begin{equation}\label{eq:fitting}
		\max\{c+2b_1,\,b_1+\tau+K+R\}
		\le c+2b_1+K+R=m+o(m)<2m.
	\end{equation}
	
	We now apply Lemma~\ref{lem:local} with $P=\ell^2$ to construct
	the systems on $V_1\cup J_1$ and $J_{i-1}\cup V_i\cup J_i$
	for $2\le i\le q$.
	For each $i\in[q]$, write $V_i=V_i^0\sqcup X_i\sqcup Y_i$,
	where $V_i^0,X_i,Y_i$ are consecutive intervals of lengths
	$m,h+z,\ell^2$, respectively, in this order.
	Place a copy of $\mathcal S_{m,d}$ on $V_i^0$, preserving the vertex
	order, and take a copy of $B$ with two parts $V_i^0$ and
	the family of parts of $Y_i$.
	For $i\ge2$, apply Lemma~\ref{lem:local} with
	$V_0=V_i^0$, $X=X_i$, $Y=Y_i$, and with $J_{i-1},J_i$
	in place of $J_0,J_1$, respectively.
	For $i=1$, set $J_0=\{1-(r-1)b_1,\ldots,0\}$ and apply
	Lemma~\ref{lem:local} on $J_0\cup V_1\cup J_1$ with
	$V_0=V_1^0$, $X=X_1$ and $Y=Y_1$.
	Retain only the restriction to $V_1\cup J_1$.
	
	For each $i\in[q]$, let $J_i^-$ and $J_i^+$ be unions of parts
	of $J_i$ satisfying
	\[
	J_i=J_i^-\sqcup J_i^+,\qquad
	x<y\quad(x\in J_i^-,\ y\in J_i^+).
	\]
	Then $|J_i^-|+|J_i^+|=(r-1)b_1$.
	Set $J_0^+=\emptyset$.
	For every choice of the decompositions, Lemma~\ref{lem:local}
	implies that the restriction to
	$J_{i-1}^+\cup V_i\cup J_i^-$ is universal for every $i\in[q]$.
	An embedding can be chosen so that any prescribed set of at most
	$z$ digraph vertices is assigned to parts of $X_i$.
	The intervals $J_{i-1}^+\cup V_i\cup J_i^-$, $i\in[q]$,
	together with $J_q^+\cup J_*\cup X_*\cup E$, partition $[(r-1)N]$.
	Figure~\ref{fig:cuts} shows $J_{i-1}^+\cup V_i\cup J_i^-$
	for $2\le i\le q$.
	
	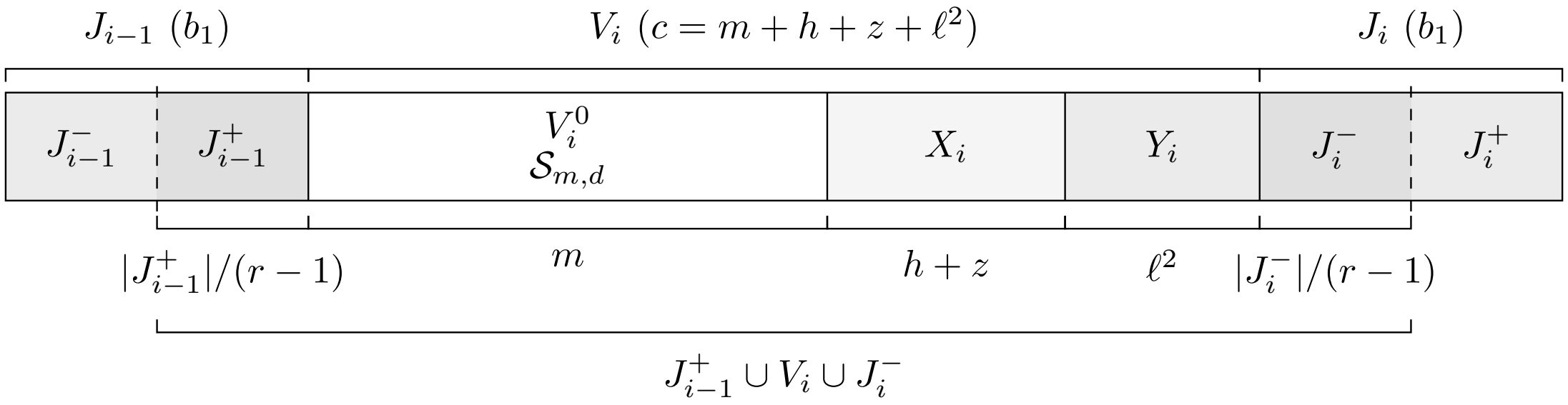
\begin{figure}[h]
		\centering
		\begin{tikzpicture}[x=1cm,y=1cm,font=\small,
			line width=.45pt]
			\fill[black!8] (0,0) rectangle (2.8,1);
			\fill[black!8] (11.6,0) rectangle (14.4,1);
			\fill[black!12] (1.4,0) rectangle (2.8,1);
			\fill[black!12] (11.6,0) rectangle (13,1);
			\fill[black!4] (7.6,0) rectangle (9.8,1);
			\fill[black!8] (9.8,0) rectangle (11.6,1);
			\draw (0,0) rectangle (14.4,1);
			\draw (2.8,0) -- (2.8,1) (7.6,0) -- (7.6,1)
			(9.8,0) -- (9.8,1) (11.6,0) -- (11.6,1);
			\node at (.7,.5) {$J_{i-1}^-$};
			\node at (2.1,.5) {$J_{i-1}^+$};
			\node at (12.3,.5) {$J_i^-$};
			\node at (13.7,.5) {$J_i^+$};
			\node at (5.2,.68) {$V_i^0$};
			\node at (5.2,.28) {$\mathcal S_{m,d}$};
			\node at (8.7,.5) {$X_i$};
			\node at (10.7,.5) {$Y_i$};
			\draw (0,1.10) -- (0,1.22) -- (2.8,1.22) -- (2.8,1.10);
			\draw (2.8,1.10) -- (2.8,1.22) -- (11.6,1.22) -- (11.6,1.10);
			\draw (11.6,1.10) -- (11.6,1.22) -- (14.4,1.22) -- (14.4,1.10);
			\node[above] at (1.4,1.28) {$J_{i-1}$ ($b_1$)};
			\node[above] at (7.2,1.28) {$V_i$ ($c=m+h+z+\ell^2$)};
			\node[above] at (13,1.28) {$J_i$ ($b_1$)};
			\draw[dashed] (1.4,-.10) -- (1.4,1.06);
			\draw[dashed] (13,-.10) -- (13,1.06);
			\draw (1.4,-.14) -- (1.4,-.26) -- (2.8,-.26) -- (2.8,-.14);
			\draw (2.8,-.14) -- (2.8,-.26) -- (7.6,-.26) -- (7.6,-.14);
			\draw (7.6,-.14) -- (7.6,-.26) -- (9.8,-.26) -- (9.8,-.14);
			\draw (9.8,-.14) -- (9.8,-.26) -- (11.6,-.26) -- (11.6,-.14);
			\draw (11.6,-.14) -- (11.6,-.26) -- (13,-.26) -- (13,-.14);
			\node[below] at (2.1,-.32) {$|J_{i-1}^+|/(r-1)$};
			\node[below] at (5.2,-.32) {$m$};
			\node[below] at (8.7,-.32) {$h+z$};
			\node[below] at (10.7,-.32) {$\ell^2$};
			\node[below] at (12.3,-.32) {$|J_i^-|/(r-1)$};
			\draw (1.4,-1.10) -- (1.4,-1.22) -- (13,-1.22) -- (13,-1.10);
			\node[below] at (7.2,-1.28) {$J_{i-1}^+\cup V_i\cup J_i^-$};
		\end{tikzpicture}
		\caption{The interval
			$J_{i-1}^+\cup V_i\cup J_i^-$ for $2\le i\le q$.
			Here $J_i=J_i^-\sqcup J_i^+$ and
			$|J_i^-|/(r-1)+|J_i^+|/(r-1)=b_1$.
			Lengths are measured in parts of $r-1$ vertices; the diagram is not to scale.}
		\label{fig:cuts}
	\end{figure}
	
	We now define $\CC_{N,d}$ and prove that $|\CC_{N,d}|\le(1+1/d)N$.
	Let $\CC_{N,d}$ consist of the $N$ sets $\{(r-1)(j-1)+1,\ldots,(r-1)j\}$,
	$j\in[N]$, all admissible sets in the $q$ copies of
	$\mathcal S_{m,d}$, and all $(r-1)$-subsets of $E$.
	By induction, each copy of $\mathcal S_{m,d}$ has at most $m/d$
	admissible sets other than its $m$ consecutive $(r-1)$-sets.
	Since $|E|=(r-1)R$, we have $|\CC_{N,d}|\le N+qm/d+\binom{(r-1)R}{r-1}$.
	
	{To obtain $|\CC_{N,d}|\le(1+1/d)N$,
		it suffices to prove $\binom{(r-1)R}{r-1}\le qb_1/d$,
		since $q(m+b_1)\le N$.}
	The estimates $q\asymp N/m$, $b_1\asymp md^5/L$ and
	$R=O((N/m)L/d^5)$ give
	\[
	\frac{d\binom{(r-1)R}{r-1}}{qb_1}
	=O_r\!\left(N^{(r-1)(1-\alpha)-1}
	\frac{L^{r}}{d^{5r-1}}\right)=o(1),
	\]
	where $(r-1)(1-\alpha)-1=-(r+1)/(2r)<-1/2$.
	Thus $\binom{(r-1)R}{r-1}\le qb_1/d$ for sufficiently large $N_0$, and
	\[
	|\CC_{N,d}|\le N+\frac{qm}{d}+\frac{qb_1}{d}
	\le\left(1+\frac{1}{d}\right)N.
	\]
	
	We define $\RR_{N,d}$ by retaining the relations in the $q$ systems
	obtained from Lemma~\ref{lem:local} and adding the following relations.
	Set $V_*=E\cup X_*\cup\bigcup_{i=1}^qX_i$ and include every
	$(C,v)$ with $C\in\CC_{N,d}$, $C\subseteq V_*$ and $v\in V_*\setminus C$.
	Place the interval system $\mathcal I_{b_1+\tau}$ on $J_q\cup J_*$
	and add the complete join between $J_q\cup J_*$ and $X_*$.
	
	For the relations $(C,\xi_i)$ with $i\in[(r-1)R]$, use the partition
	of $[(r-1)N]$ into the intervals
	\[
	V_1\cup J_1,\ \ldots,\ V_q\cup J_q,\ J_*\cup X_*\cup E .
	\]
	Each interval has length less than $2m$ by \eqref{eq:fitting}.
	By the definition of $\CC_{N,d}$, every $C\in\CC_{N,d}$ is contained in a
	unique interval of this partition.
	Assign coordinate $v/(r-1)$ to each vertex $v\in[(r-1)N]$.
	For an interval $I=\{(r-1)(j-1)+1,\ldots,(r-1)k\}$ of the partition,
	set $\widehat I=[j-1,k]$.
	
	Apply Lemma~\ref{lem:allocation} with $k=(r-1)R$ to obtain
	$Q_1,\ldots,Q_{(r-1)R}\subseteq[0,1]$.
	For $t\ge0$, write $tQ_i=\{tx:x\in Q_i\}$.
	Set $\Delta=b_0(1+(d-1)\lceil\log_d((r-1)R)\rceil)$ and
	$\delta=12(m+R+\Delta)$.
	Let $\mathcal T$ consist of all pairs $(C,\xi_i)$ with $i\in[(r-1)R]$
	for which some interval $I$ of the partition satisfies
	\begin{equation}\label{eq:head-relations}
		C\in\CC_{N,d},\qquad C\subseteq I,\qquad \xi_i\notin C,\qquad
		\dist(\widehat I,NQ_i)\le\delta.
	\end{equation}
	Include $\mathcal T$ in $\RR_{N,d}$.
	This completes the construction of $\mathcal S_{N,d}$.
	
	\medskip
	\noindent\textbf{Decomposition of the digraph.}\par\nopagebreak[4]
	
	To prove the universality required by Lemma~\ref{lem:reduction},
	fix $D\in\mathcal D$ with $|D|=N$. We will embed $D$ in
	$\mathcal S_{N,d}$.
	We first construct a set $S_*\subseteq V(D)$ and a partition
	$\mathcal B$ of $V(D)\setminus S_*$ into \emph{blocks} of order
	at most $b_1$.
	The vertices of $S_*$ will be assigned admissible subsets of $E$.
	We also choose a set
	$\mathcal M\subseteq V(D)\setminus S_*$ of \emph{marked vertices}.
	A block $P\in\mathcal B$ is \emph{marked} if
	$P\cap\mathcal M\ne\emptyset$ and \emph{unmarked} otherwise.
	
	Let $\mathcal B$ initially consist of the vertex sets of all weak
	components of $D$ with at most $b_0$ vertices, and set
	$\mathcal M=S_0=\emptyset$.
	We first reduce the components with more than $b_0$ vertices to
	rooted trees. Since $\Delta^+(D)\le1$,
	each weak component contains at most one directed cycle.
	In each component with more than $b_0$ vertices that contains a
	directed cycle, delete one arc of the cycle and add both
	endpoints to $S_0$. There are at most $N/(b_0+1)$ components
	with more than $b_0$ vertices, so at most $N/(b_0+1)$ arcs are
	deleted and at most $2N/(b_0+1)$ vertices are added to $S_0$.
	Each component with more than $b_0$ vertices is now a tree,
	which we root at its unique vertex of outdegree zero.

	We now add vertices to $S_0$ so that every weak component of
	$D-S_0$ has at most $b_0$ vertices. In each rooted tree, define
	$R_v^+$ and $R_v$ recursively from the leaves to the root by
	\[
	R_v^+=\{v\}\cup\bigcup_{u\text{ child of }v}R_u,\qquad
	R_v=
	\begin{cases}
		R_v^+,& |R_v^+|\le b_0,\\
		\emptyset,& |R_v^+|>b_0.
	\end{cases}
	\]
	Add $v$ to $S_0$ whenever $|R_v^+|>b_0$.
	For such a vertex $v$, the equality $R_v=\emptyset$ implies
	$R_v^+\cap R_w^+=\emptyset$ for every ancestor $w\ne v$ of $v$.
	Thus the sets $R_v^+$ with $|R_v^+|>b_0$ are pairwise disjoint,
	and each contains at least $b_0+1$ vertices. Hence
	\[
	\bigl|\{v:|R_v^+|>b_0\}\bigr|\le\frac{N}{b_0+1},\qquad
	|S_0|\le\frac{3N}{b_0+1}.
	\]
	
	After deleting the vertices $v$ with $|R_v^+|>b_0$ from the rooted
	trees, every remaining component has vertex set $R_u$ for a
	root $u$ or a child $u$ of a deleted vertex, and hence has at
	most $b_0$ vertices. Deleting the remaining vertices of $S_0$
	cannot increase these component orders. Since each deleted
	cycle arc has both endpoints in $S_0$, and the original weak
	components of $D$ with at most $b_0$ vertices are unchanged,
	every weak component of $D-S_0$ has at most $b_0$ vertices.
	Each rooted tree also meets $S_0$. Otherwise, $R_v^+$ at its root
	$v$ would contain all vertices of the tree, giving $|R_v^+|>b_0$.

	To control the arcs between the blocks, we construct a set $S$
	containing $S_0$ such that every weak component of $D-S$ has
	at most two neighbours in $S$.
	For each rooted tree, consider the minimal subtree of its
	underlying undirected tree containing the vertices of $S_0$
	in that tree. Let $S$ consist of $S_0$ and all vertices of
	degree at least three in these minimal subtrees.
	Each minimal subtree has its leaves in $S_0$ and at most as
	many vertices of degree at least three as leaves. Thus
	$|S|\le2|S_0|\le6N/(b_0+1)$.
	
	Let $\mathcal K$ be the family of vertex sets of the components
	obtained by deleting $S$ from the rooted trees.
	Fix $P\in\mathcal K$. Since $S$ contains $S_0$, we have
	$|P|\le b_0$. Every deleted cycle arc has both endpoints in
	$S$, so $N_D(P)\setminus P\subseteq S$. Each rooted tree contains a
	vertex of $S_0$, so $|N_D(P)\setminus P|\ge1$.
	Since the rooted tree contains no cycle,
	$|N_D(v)\cap P|=1$ for every $v\in N_D(P)\setminus P$.
	
	We claim that $|N_D(P)\setminus P|\le2$.
	Let $T$ be the minimal subtree containing the vertices of
	$S_0$ in the rooted tree containing $P$. By the definition
	of $S$, we have $N_D(P)\setminus P\subseteq V(T)$.
	Suppose $|N_D(P)\setminus P|\ge3$, and choose three distinct vertices
	of $N_D(P)\setminus P$. The three paths in the rooted tree between
	these vertices are subgraphs of $T$.
	Their common vertex $v\in P$ satisfies
	$d_T(v)\ge3$. Hence $v\in S$, contradicting
	$P\cap S=\emptyset$. This proves the claim.
	Thus
	\[
	|P|\le b_0,\quad N_D(P)\setminus P\subseteq S,\quad 1\le|N_D(P)\setminus P|\le2
	\quad(P\in\mathcal K).
	\]
	
	To control the number of marked vertices,
	we first count the components $P\in\mathcal K$ with $|N_D(P)\setminus P|=2$.
	Contract each $P\in\mathcal K$ to a single vertex in the rooted
	trees. The resulting forest has $|S|+|\mathcal K|$ vertices and
	at least $|\mathcal K|+|\{P\in\mathcal K:|N_D(P)\setminus P|=2\}|$ edges.
	Hence $\bigl|\{P\in\mathcal K:|N_D(P)\setminus P|=2\}\bigr|\le|S|$.

	{We next form blocks of order at most $b_1$,
		starting with components that have a unique neighbour in $S$.}
	\begingroup
	For each $v\in S$, set
	\[
	Z_v=\bigcup\{P\in\mathcal K\mid N_D(P)\setminus P=\{v\},\ (u,v)\in A(D)\text{ for some }u\in P\}.
	\]
	Let $S_*=\{v\in S\mid |Z_v|\ge b_1\}$.
	\par\endgroup
	For $v\in S_*$, add each $P\in\mathcal K$ with $P\subseteq Z_v$
	to $\mathcal B$. For $v\in S\setminus S_*$, add
	$\{v\}\cup Z_v$ to $\mathcal B$ and add $v$ to $\mathcal M$.
	Since $|Z_v|<b_1$, we have $|\{v\}\cup Z_v|\le b_1$.
	
	{We now complete the partition and mark
		the vertices needed to preserve the arcs between the blocks and $S$.}
	For each $P\in\mathcal K$ with $P\not\subseteq Z_v$ for all
	$v\in S$, add $P$ to $\mathcal B$.
	If $|N_D(P)\setminus P|=2$, add all vertices of $P$ adjacent to $S$ to
	$\mathcal M$; there are at most two such vertices.
	Otherwise $N_D(P)\setminus P=\{v\}$, and the unique arc between $v$ and
	$P$ is $(v,x)$ for some $x\in P$. Add $x$ to $\mathcal M$.
	At most $|S|$ vertices are added in the case $N_D(P)\setminus P=\{v\}$,
	since $d_D^+(v)\le1$ for every $v\in S$.
	
	{We next bound the block orders and the
		total number of marked vertices.}
	Set $\mathcal B_0=\{P\in\mathcal B:P\cap\mathcal M=\emptyset\}$
	and $M=|\mathcal M|$.
	The marked vertices in $S\setminus S_*$, in components with
	two neighbours in $S$, and in components with one neighbour
	$v\in S$ and an arc directed from $v$ number at most $|S|$,
	$2|S|$ and $|S|$, respectively. Every unmarked block has order
	at most $b_0$. Each marked block is either a set in $\mathcal K$
	or a set $\{v\}\cup Z_v$ with $v\in S\setminus S_*$.
	{Using $|S|\le6N/(b_0+1)$, we obtain}
	\begin{equation}\label{eq:blocks}
		\begin{gathered}
			V(D)=S_*\sqcup\bigsqcup_{P\in\mathcal B}P,\qquad
			M\le4|S|\le\frac{24N}{b_0+1},\\
			|P|\le b_0\quad(P\in\mathcal B_0),\qquad
			|P|\le b_1,\quad 1\le|P\cap\mathcal M|\le2
			\quad(P\in\mathcal B\setminus\mathcal B_0).
		\end{gathered}
	\end{equation}
	
	{The local embeddings will preserve the
		arcs within each block. We therefore identify the arcs between
		blocks and the arcs incident with $S_*$.}
	Every $P\in\mathcal B_0$ is either a weak component of $D$
	or a component contained in $Z_v$ for some $v\in S_*$.
	For $P\subseteq Z_v$ with $v\in S_*$, the unique arc between
	$P$ and $S$ is $(u,v)$ for some $u\in P$.
	Every arc not contained in a block and not directed from an
	unmarked block to $S_*$ has both endpoints in
	$S_*\cup\mathcal M$, by the definition of $\mathcal M$.
	Restore the deleted cycle arcs. Their endpoints belong to
	$S_0\subseteq S\subseteq S_*\cup\mathcal M$.
	\begingroup
	Consequently,
	\begin{equation}\label{eq:arc-types}
		A(D)=\bigcup_{P\in\mathcal B}A(D[P])
		\cup A(D[S_*\cup\mathcal M])
		\cup\{(u,v)\in A(D)\mid u\in\bigcup_{P\in\mathcal B_0}P,\ v\in S_*\}.
	\end{equation}
	\par\endgroup
	{The relations within $V_*$ will preserve
		the arcs with both endpoints in $S_*\cup\mathcal M$.}
	Order the vertices of each block arbitrarily.
	We next order the blocks so that the relations in
	\eqref{eq:head-relations} preserve the arcs from unmarked
	blocks to $S_*$.
	
	\medskip
	\noindent\textbf{Ordering the blocks.}\par\nopagebreak[4]

	{We order the blocks so that every sequence of at most $2m$
		consecutive vertices contains at most $z$ marked vertices.
		The order and the admissible sets assigned to the vertices of
		$S_*$ will also allow us to use the relations in
		\eqref{eq:head-relations} for arcs from unmarked blocks to $S_*$.
		We order the unmarked and marked blocks separately, then combine
		the two orders.}
	
	Set $t=|S_*|$, $W=N-t=\sum_{P\in\mathcal B}|P|$,
	$W_0=\sum_{P\in\mathcal B_0}|P|$, and $\mu=M/W$.
	The sets $Z_v$, $v\in S_*$, are pairwise disjoint unions of
	unmarked blocks, so
	\[
	tb_1\le\sum_{v\in S_*}|Z_v|\le W_0\le W=N-t.
	\]
	Since $b_1\ge1$ and $R=\lceil N/b_1\rceil$, \eqref{eq:blocks} gives
	\begin{equation}\label{eq:order-sizes}
		t\le\frac{N}{b_1+1}<R,\qquad W\ge\frac{N}{2},\qquad
		\mu\le\frac{48}{b_0+1}\le\frac{48}{b_0}.
	\end{equation}
	
	We first group the unmarked blocks according to their arcs to
	$S_*$. For $v\in S_*$ and $j\in[r-1]$, set
	\[
	\mathcal F_{v,j}=\{P\in\mathcal B_0\mid
	\exists u\in P,\ (u,v)\text{ is an arc of label }j\}.
	\]
	The blocks $P\in\mathcal B_0$ with $N_D(P)\cap S_*=\emptyset$
	form one further family.
	Since $t<R$, we have $(r-1)t+1\le (r-1)R$. Add empty families and
	number all $(r-1)R$ families as $\mathcal F_1,\ldots,\mathcal F_{(r-1)R}$
	so that
	\[
	w_i=\sum_{P\in\mathcal F_i}|P|\quad(i\in[(r-1)R]),
	\qquad w_1\ge\cdots\ge w_{(r-1)R}\ge0.
	\]
	Each unmarked block has at most one arc to $S_*$, so
	$\mathcal B_0=\bigsqcup_{i=1}^{(r-1)R}\mathcal F_i$ and
	$\sum_{i=1}^{(r-1)R}w_i=W_0$.
	{We use the family indices to define the
		admissible sets assigned to $S_*$.}
	If the family corresponding to $(v,j)$ has number $i$,
	set $\phi_v(j)=\xi_i$. Let $C_v=\phi_v([r-1])$.
	Distinct pairs $(v,j)$ have distinct numbers, so
	$C_v\in\binom{E}{r-1}\subseteq\CC_{N,d}$ and $C_v\cap C_w=\emptyset$
	for distinct $v,w\in S_*$; each $\phi_v:[r-1]\to C_v$ is a bijection.

	{We next choose the order of $\mathcal B_0$
		using $Q_1,\ldots,Q_{(r-1)R}$.}
	Suppose $W_0>0$. By Lemma~\ref{lem:allocation}, there is a
	partition $[W_0]=S_1\sqcup\cdots\sqcup S_{(r-1)R}$ with
	$|S_i|=w_i$ and $|J_{W_0}(k)\cap Q_i|>0$ for
	$i\in[(r-1)R]$ and $k\in S_i$.
	For each $i\in[(r-1)R]$, order the blocks of $\mathcal F_i$
	arbitrarily, retaining the chosen vertex order within each block.
	Let $\eta:\bigcup_{P\in\mathcal B_0}P\to[W_0]$ be the bijection
	that maps the vertices in $\bigcup_{P\in\mathcal F_i}P$, in this
	order, to the elements of $S_i$ in increasing order for each $i$.
	Set $k(P)=\max\eta(P)$ for $P\in\mathcal B_0$, and order the
	unmarked blocks by increasing $k(P)$.
	For integers $0\le k\le W_0$, set
	$\nu_0(k)=\sum_{P\in\mathcal B_0,\ k(P)\le k}|P|$.
	{We prove that $0\le k-\nu_0(k)\le\Delta$.}
	Since the sets $S_i$ partition $[W_0]$,
	\[
	k-\nu_0(k)=\sum_{i=1}^{(r-1)R}\left(
	|S_i\cap[k]|-\sum_{\substack{P\in\mathcal F_i\\k(P)\le k}}|P|
	\right).
	\]
	For each $i$, at most one $P\in\mathcal F_i$ satisfies
	$0<|\eta(P)\cap[k]|<|P|$.
	Hence, for each $i\in[(r-1)R]$,
	\[
	0\le |S_i\cap[k]|-
	\sum_{\substack{P\in\mathcal F_i\\k(P)\le k}}|P|
	\le
	\begin{cases}
		0,& |S_i\cap[k]|\in\{0,w_i\},\\
		b_0-1,& 0<|S_i\cap[k]|<w_i.
	\end{cases}
	\]
	If $0<|S_i\cap[k]|<w_i$, the condition
	$|J_{W_0}(k')\cap Q_i|>0$ for $k'\in S_i$ gives
	$\min Q_i<k/W_0<\max Q_i$.
	Lemma~\ref{lem:allocation} therefore yields
	\begin{equation}\label{eq:lag}
		0\le k-\nu_0(k)
		\le b_0\bigl|\{i\in[(r-1)R]:0<|S_i\cap[k]|<w_i\}\bigr|
		\le b_0\bigl(1+(d-1)\lceil\log_d((r-1)R)\rceil\bigr)
		=\Delta.
	\end{equation}

	{We next order the marked blocks to control the number of marked
		vertices in consecutive blocks.} 
	Set $W_1=W-W_0=\sum_{P\in\mathcal B\setminus\mathcal B_0}|P|$.
	Suppose $M>0$, and set $\lambda=W_1/M$.
	By \eqref{eq:blocks}, $0<\lambda\le b_1$ and
	$-2\lambda\le |P|-\lambda|P\cap\mathcal M|\le b_1$
	for every $P\in\mathcal B\setminus\mathcal B_0$.
	Construct an ordering $P_1,P_2,\ldots$ of the marked blocks
	recursively. For the first $j$ chosen blocks, set
	$W_{1,j}=\sum_{i=1}^j|P_i|$ and
	$M_j=\sum_{i=1}^j|P_i\cap\mathcal M|$, with $W_{1,0}=M_0=0$.
	{We choose the order so that
		$-2\lambda\le W_{1,j}-\lambda M_j\le b_1$.}
	For $0\le j<|\mathcal B\setminus\mathcal B_0|$, choose
	$P_{j+1}\in(\mathcal B\setminus\mathcal B_0)\setminus\{P_i:i\in[j]\}$
	such that
	\[
	(W_{1,j}-\lambda M_j)
	\bigl(|P_{j+1}|-\lambda|P_{j+1}\cap\mathcal M|\bigr)\le0.
	\]
	Such a choice exists since
	\[
	\sum_{\substack{P\in\mathcal B\setminus\mathcal B_0\\
			P\notin\{P_i:i\in[j]\}}}
	\bigl(|P|-\lambda|P\cap\mathcal M|\bigr)
	=(W_1-W_{1,j})-\lambda(M-M_j)=-(W_{1,j}-\lambda M_j).
	\]
	\begingroup
	Starting from $W_{1,0}-\lambda M_0=0$, induction on $j$ gives,
	for $0\le j\le|\mathcal B\setminus\mathcal B_0|$,
	\begin{equation}\label{eq:mark-balance}
		-2\lambda\le W_{1,j}-\lambda M_j\le b_1.
	\end{equation}
	\par\endgroup

	{We now combine the two block orders.}
	For $P\in\mathcal B$, set
	\[
	y_P=
	\begin{cases}
		M_j/M,& P=P_j,\\
		\nu_0(k(P))/W_0,& P\in\mathcal B_0,\ W_0\ge W/2,\\
		k(P)/W_0,& P\in\mathcal B_0,\ 0<W_0<W/2.
	\end{cases}
	\]
	Let $\pi:V(D)\setminus S_*\to[W]$ be a bijection preserving
	the fixed vertex order on each $P\in\mathcal B$, such that
	$\pi(P)$ is an interval and
	$\max\pi(P)<\min\pi(P')$ whenever $y_P<y_{P'}$.
	{Since $y_P$ increases strictly in each
		of the two block orders, $\pi$ preserves both.}
	For integers $0\le x\le W$, set
	\[
	\nu_1(x)=\sum_{P\in\mathcal B\setminus\mathcal B_0}|\pi(P)\cap[x]|,
	\qquad \nu(x)=|\pi(\mathcal M)\cap[x]|.
	\]
	
	{We next bound $|\nu_1(x)-W_1y_P|$ and
		$|\nu(x)-My_P|$.}
	Suppose $M>0$. For $P\in\mathcal B$ and
	$x\in\{\min\pi(P)-1,\max\pi(P)\}$, set
	$j=|\{i:\max\pi(P_i)\le x\}|$.
	Then $\nu_1(x)=W_{1,j}$, $\nu(x)=M_j$ and
	\[
	|M_j-My_P|
	\le\max_{1\le i\le|\mathcal B\setminus\mathcal B_0|}
	(M_i-M_{i-1})\le2.
	\]
	By $W_1=\lambda M$ and \eqref{eq:mark-balance},
	\[
	|\nu_1(x)-W_1y_P|
	\le |W_{1,j}-\lambda M_j|+\lambda|M_j-My_P|
	\le2b_1+2\lambda\le4b_1.
	\]
	\begingroup
	By the monotonicity of $\nu_1(x)$ and $\nu(x)$, for every
	$P\in\mathcal B$ and $x\in\pi(P)$,
	\begin{equation}\label{eq:marked-prefix}
		|\nu_1(x)-W_1y_P|\le4b_1,\qquad |\nu(x)-My_P|\le2.
	\end{equation}
	\par\endgroup
	For $M=0$, \eqref{eq:marked-prefix} follows from
	$W_1=\nu_1(x)=\nu(x)=0$.
	Write $y=y_P$ for $x\in\pi(P)$ and $y=0$ for $x=0$.

	\begingroup
	To apply Lemma~\ref{lem:local}, we prove that
	$\nu(x_2)-\nu(x_1)\le z$ for all integers
	$0\le x_1\le x_2\le W$ with $x_2-x_1\le2m$.
	To preserve arcs from unmarked blocks to $S_*$, we also prove that
	$\dist(x,WQ_i)\le5b_1+2(\Delta+1)+R$ for
	$v\in S_*$, $j\in[r-1]$, $P\in\mathcal F_{v,j}=\mathcal F_i$
	and $x\in\pi(P)$, so that the relations in
	\eqref{eq:head-relations} apply after the local embeddings.
	We consider separately $W_0\ge W/2$ and $W_0<W/2$.
	\par\endgroup
	
	\smallskip
	\noindent\textit{Case 1. $W_0\ge W/2$.}
	We first estimate $|x-Wy|$ and $|\nu(x)-\mu x|$.
	Fix $P\in\mathcal B$ and $x\in\pi(P)$.
	Since $y_{P'}=\nu_0(k(P'))/W_0$ and $|P'|\le b_0$ for
	$P'\in\mathcal B_0$, the definition of $\pi$ gives
	\[
	\begin{aligned}
		W_0y-b_0
		\le\sum_{\substack{P'\in\mathcal B_0\\y_{P'}<y}}|P'|
		\le x-\nu_1(x)
		\le\sum_{\substack{P'\in\mathcal B_0\\y_{P'}\le y}}|P'|
		\le W_0y.
	\end{aligned}
	\]
	Together with \eqref{eq:marked-prefix} and $W=W_1+W_0$, this yields
	\begin{equation}\label{eq:prefix-errors}
		\begin{aligned}
			|x-Wy|\le |x-\nu_1(x)-W_0y|+|\nu_1(x)-W_1y|\le b_0+4b_1\le5b_1,\\
			|\nu(x)-\mu x|\le|\nu(x)-My|+\mu|Wy-x|\le2+5\mu b_1.
		\end{aligned}
	\end{equation}
	These inequalities also hold for $x=y=0$.
	Consequently, for integers $0\le x_1\le x_2\le W$ with $x_2-x_1\le2m$,
	\eqref{eq:prefix-errors}, \eqref{eq:order-sizes} and $b_1\le m$ give
	\[
	\begin{aligned}
		\nu(x_2)-\nu(x_1)
		\le\mu(x_2-x_1)+4+10\mu b_1
		\le4+\frac{48}{b_0}(2m+10b_1)
		\le4+\frac{576m}{b_0}\le z.
	\end{aligned}
	\]
	
	We next estimate $\dist(x,WQ_i)$.
	Fix $i\in[(r-1)R]$, $P\in\mathcal F_i$ and $x\in\pi(P)$,
	and set $k=k(P)$. Since $k\in S_i$, we have
	$J_{W_0}(k)\cap Q_i\ne\emptyset$ and
	$\dist(k/W_0,Q_i)\le1/W_0$.
	Using $y=\nu_0(k)/W_0$, $W/W_0\le2$, \eqref{eq:lag} and
	\eqref{eq:prefix-errors}, we obtain
	\begin{equation}\label{eq:location-first}
		\dist(x,WQ_i)
		\le |x-Wy|+\frac{W}{W_0}(|\nu_0(k)-k|+1)
		\le5b_1+2(\Delta+1).
	\end{equation}
	
	\smallskip
	\noindent\textit{Case 2. $W_0<W/2$.}
	If $W_0=0$, then $\mathcal B_0=\emptyset$.
	Suppose $W_0>0$. Fix $P\in\mathcal B_0$ and $x\in\pi(P)$,
	and set $k=k(P)$. By the definition of $\pi$ and \eqref{eq:lag},
	\[
	k-1-\Delta\le \nu_0(k-1)\le x-\nu_1(x)\le \nu_0(k)\le k.
	\]
	Since $y=k/W_0$, \eqref{eq:marked-prefix} gives
	\[
	|x-Wy|
	\le |x-\nu_1(x)-k|+|\nu_1(x)-W_1y|
	\le\Delta+1+4b_1.
	\]
	If $P\in\mathcal F_i=\mathcal F_{v,j}$ for $v\in S_*$ and
	$j\in[r-1]$, then $k\in S_i$ and
	$J_{W_0}(k)\cap Q_i\ne\emptyset$.
	Moreover, $W_0\ge|Z_v|\ge b_1$, so $W/W_0\le N/b_1\le R$.
	Hence
	\begin{equation}\label{eq:location-second}
		\dist(x,WQ_i)\le |x-Wy|+\frac{W}{W_0}
		\le4b_1+\Delta+1+R.
	\end{equation}
	
	We now bound $\nu(x_2)-\nu(x_1)$ for all $0\le W_0<W/2$.
	Since $W_1=W-W_0>W/2\ge N/4$, we have $M>0$.
	By \eqref{eq:blocks},
	$\lambda=W_1/M>(b_0+1)/96\ge b_0/96$.
	Fix integers $0\le x_1\le x_2\le W$ with $x_2-x_1\le2m$,
	and set $I=\{x\in\mathbb Z:x_1<x\le x_2\}$.
	Choose $0\le i\le j\le|\mathcal B\setminus\mathcal B_0|$ such that
	$\{k:\pi(P_k)\subseteq I\}=[j]\setminus[i]$.
	Then $W_{1,j}-W_{1,i}\le|I|=x_2-x_1$, and \eqref{eq:mark-balance} gives
	\[
	\begin{aligned}
		\lambda(M_j-M_i)
		=(W_{1,j}-W_{1,i})-(W_{1,j}-\lambda M_j)+(W_{1,i}-\lambda M_i)
		\le x_2-x_1+2\lambda+b_1.
	\end{aligned}
	\]
	Since the sets $\pi(P_k)$ are pairwise disjoint intervals,
	\[
	\bigl|\{k:0<|\pi(P_k)\cap I|<|P_k|\}\bigr|\le2.
	\]
	Using $|P_k\cap\mathcal M|\le2$ and $b_1\le m$, we obtain
	\[
	\begin{aligned}
		\nu(x_2)-\nu(x_1)
		\le M_j-M_i+4
		\le\frac{2m+b_1}{\lambda}+6
		\le\frac{288m}{b_0}+6\le z.
	\end{aligned}
	\]
	
	Thus, in both cases, for integers $0\le x_1\le x_2\le W$
	with $x_2-x_1\le2m$,
	\begin{equation}\label{eq:local-marks}
		\nu(x_2)-\nu(x_1)\le z.
	\end{equation}
	Moreover, for $v\in S_*$, $j\in[r-1]$,
	$P\in\mathcal F_{v,j}=\mathcal F_i$ and $x\in\pi(P)$, we have
	$\phi_v(j)=\xi_i$ and, by \eqref{eq:location-first} and
	\eqref{eq:location-second},
	\begin{equation}\label{eq:location}
		\dist(x,WQ_i)\le5b_1+2(\Delta+1)+R.
	\end{equation}

	\medskip
	\noindent\textbf{Embedding the blocks.}\par\nopagebreak[4]
	
	{We use the order $\pi$ to determine the
		host interval for each block.
		Partition $[(r-1)N]\setminus\bigcup_{v\in S_*}C_v$ into $(r-1)$-sets
		$C_u^0$, $u\in V(D)\setminus S_*$, such that
		$\max C_u^0<\min C_{u'}^0$ whenever $\pi(u)<\pi(u')$.
		For $u\in V(D)\setminus S_*$, set $x=\pi(u)$.
		If $x\le N-R$, then $C_u^0=\{(r-1)(x-1)+1,\ldots,(r-1)x\}$;
		otherwise, $C_u^0\in\binom{E}{r-1}$.
		Thus $C_u^0\in\CC_{N,d}$ in both cases.}
	Since $|\bigcup_{v\in S_*}C_v|=(r-1)t$, every $w\in C_u^0$ satisfies
	\begin{equation}\label{eq:provisional-position}
		(r-1)(x-1)<w\le (r-1)x+(r-1)t,\qquad x-1<\frac{w}{r-1}\le x+t.
	\end{equation}
	
	We choose the decompositions of $J_i$ so that each block is
	embedded in one interval. Since $q(c+b_1)=N-K-R-\tau<W$,
	for each $i\in[q]$, let
	$P\in\mathcal B$ satisfy $i(c+b_1)-b_1+1\in\pi(P)$, and set
	$x_i=\max\pi(P)$.
	Since $\pi(P)$ is an interval and $|P|\le b_1$, we have
	$i(c+b_1)-b_1<x_i\le i(c+b_1)$.
	Set $J_i^-=J_i\cap[(r-1)x_i]$ and $J_i^+=J_i\setminus[(r-1)x_i]$.
	With $x_0=0$, for each $i\in[q]$ define
	$D_i=D[\pi^{-1}(\{x_{i-1}+1,\ldots,x_i\})]$.
	The definition of $C_u^0$ and \eqref{eq:fitting} give
	\[
	\bigsqcup_{u\in V(D_i)}C_u^0=J_{i-1}^+\cup V_i\cup J_i^-,\qquad
	|D_i|=x_i-x_{i-1}\le c+2b_1<2m.
	\]
	By \eqref{eq:local-marks},
	$|V(D_i)\cap\mathcal M|=\nu(x_i)-\nu(x_{i-1})\le z$.
	Lemma~\ref{lem:local} therefore gives an embedding
	$(C_u,\phi_u)_{u\in V(D_i)}$ in $J_{i-1}^+\cup V_i\cup J_i^-$
	with $C_u\subseteq X_i$ for every $u\in V(D_i)\cap\mathcal M$.
	
	{We next embed
		$D_*=D[\pi^{-1}(\{x_q+1,\ldots,W\})]$ in
		$J_q^+\cup J_*\cup X_*\cup(E\setminus\bigcup_{v\in S_*}C_v)$.}
	Set $t_*=|J_q^+|/(r-1)+\tau$ and $Z=V(D_*)\cap\mathcal M$.
	Then $|D_*|=W-x_q=t_*+K+R-t$.
	To assign $R-t$ vertices to admissible subsets of $E$, we choose
	$S'\subseteq V(D_*)\setminus Z$ with $|S'|=R-t$ and
	$|N_{D_*-Z}(S')\setminus S'|\le K-|Z|$.
	Since $t<R$ and $K\ge M\ge|Z|$, we have
	$|D_*-Z|=t_*+K+R-t-|Z|\ge R-t\ge1$.
	{Lemma~\ref{lem:postorder}, the definition of $K$
		and \eqref{eq:blocks} give a set $S'\subseteq V(D_*)\setminus Z$
		with $|S'|=R-t$ satisfying}
	\[
	|N_{D_*-Z}(S')\setminus S'|
	\le2+\log (R-t)
	\le\lceil\log (R+1)\rceil+3
	\le K-M\le K-|Z|.
	\]
	As $|V(D_*)\setminus(Z\cup S')|=t_*+K-|Z|\ge K-|Z|$,
	we may choose $T'$ such that
	\[
	N_{D_*-Z}(S')\setminus S'\subseteq T'\subseteq V(D_*)\setminus(Z\cup S'),
	\qquad |T'|=K-|Z|.
	\]
	
	{We now define $C_u$ and $\phi_u$ for
		$u\in V(D_*)$.}
	Since $|Z\cup T'|=K$ and $|S'|=R-t$, choose pairwise
	disjoint admissible sets $C_u$ for
	$u\in Z\cup T'\cup S'$ such that $C_u$ is a part of $X_*$
	for $u\in Z\cup T'$ and
	\[
	X_*=\bigsqcup_{u\in Z\cup T'}C_u,\qquad
	E=\left(\bigsqcup_{v\in S_*}C_v\right)\sqcup\bigsqcup_{u\in S'}C_u.
	\]
	For each $u\in Z\cup T'\cup S'$, choose a bijection
	$\phi_u:[r-1]\to C_u$.
	If $t_*>0$, use Lemma~\ref{thm:interval} to choose an embedding
	$(C_u,\phi_u)_{u\in V(D_*)\setminus(Z\cup S'\cup T')}$ of
	$D_*-(Z\cup S'\cup T')$ in $J_q^+\cup J_*$.
	If $t_*=0$, then $V(D_*)=Z\cup S'\cup T'$ and
	$J_q^+\cup J_*=\emptyset$.
	Since $N_{D_*}(S')\setminus S'\subseteq Z\cup T'$, there are no arcs
	between $S'$ and $V(D_*)\setminus(Z\cup S'\cup T')$.
	The relations within $V_*$ and the complete join between
	$X_*$ and $J_q\cup J_*$ therefore give an embedding of $D_*$.

	{The embeddings of $D_1,\ldots,D_q,D_*$,
		together with the sets $C_v$ for $v\in S_*$, give
		$[(r-1)N]=\bigsqcup_{u\in V(D)}C_u$.}
	For each $u\in V(D)$, we have $C_u\in\CC_{N,d}$ and a bijection
	$\phi_u:[r-1]\to C_u$.
	It remains to prove $(C_u,\phi_v(j))\in\RR_{N,d}$ for every arc
	$(u,v)$ of label $j$. We use \eqref{eq:arc-types}.
	Since every $x_i$ is the maximum of $\pi(P)$ for some
	$P\in\mathcal B$, each block is contained in $V(D_i)$ for some
	$i\in[q]$ or in $V(D_*)$.
	If $u,v\in P$ for some $P\in\mathcal B$, the embedding of
	$D_i$ or $D_*$ therefore preserves $(u,v)$.
	If $u,v\in S_*\cup\mathcal M$, then $C_u\cup C_v\subseteq V_*$,
	so the relations within $V_*$ give $(C_u,\phi_v(j))\in\RR_{N,d}$.
	
	Finally, suppose $u\in P\in\mathcal B_0$ and $v\in S_*$.
	Let $i$ satisfy $\mathcal F_i=\mathcal F_{v,j}$ and set
	$x=\pi(u)$, so $\phi_v(j)=\xi_i$.
	{We show that $(C_u,\xi_i)\in\RR_{N,d}$.}
	If $u\in V(D_k)$, then
	$C_u^0\cup C_u\subseteq J_{k-1}^+\cup V_k\cup J_k^-$.
	If $u\in V(D_*)$, then
	$C_u^0\cup C_u\subseteq J_q^+\cup J_*\cup X_*\cup E$.
	For $w\in C_u$ and $w'\in C_u^0$, \eqref{eq:fitting} and
	\eqref{eq:provisional-position} give
	\[
	|w/(r-1)-x|\le |w/(r-1)-w'/(r-1)|+|w'/(r-1)-x|\le2m+t+1.
	\]
	{For every $\theta\in Q_i\subseteq[0,1]$,
		we have $|N\theta-W\theta|=t\theta\le t$, so
		$\dist(x,NQ_i)\le\dist(x,WQ_i)+t$.}
	Using \eqref{eq:location}, $b_1\le m$, $t<R$ and $m,R\ge1$,
	we obtain, for every $w\in C_u$,
	\begin{align}
		\dist(w/(r-1),NQ_i)
		&\le |w/(r-1)-x|+\dist(x,WQ_i)+t\notag\\
		&\le 2m+t+1+5b_1+2(\Delta+1)+R+t\notag\\
		&\le12(m+R+\Delta)=\delta.
		\label{eq:final-distance}
	\end{align}
	By the definition of $\CC_{N,d}$, there is an interval
	$I\in\{V_k\cup J_k:k\in[q]\}\cup\{J_*\cup X_*\cup E\}$
	with $C_u\subseteq I$.
	For \(w\in C_u\subseteq I\), we have \(w/(r-1)\in\widehat I\),
	so \eqref{eq:final-distance} gives
	$\dist(\widehat I,NQ_i)\le\delta$.
	Since $\xi_i\in C_v$ and $C_u\cap C_v=\emptyset$,
	\eqref{eq:head-relations} gives
	$(C_u,\phi_v(j))=(C_u,\xi_i)\in\RR_{N,d}$.
	Thus every arc satisfies the embedding condition, and
	$\mathcal S_{N,d}$ is universal.

	\medskip
	\noindent\textbf{Counting relations.}\par\nopagebreak[4]
	
	We bound $|\RR_{N,d}|$ by summing the contributions from the $q$
	copies of $\mathcal S_{m,d}$, the relations added by
	Lemma~\ref{lem:local}, the interval system $\mathcal I_{b_1+\tau}$,
	the complete join between $J_q\cup J_*$ and $X_*$,
	the relations within $V_*$, and the relations $\mathcal T$
	specified by \eqref{eq:head-relations}.
	We will prove that $|\mathcal T|\le N\ln(N/m)+O_r(NL/\ln d)$
	and that all other added relations number $O_r(NL/\ln d)$.
	
	By Lemma~\ref{lem:local}, the $q$ systems constructed from copies
	of $\mathcal S_{m,d}$ have at most
	$q|\RR_{m,d}|+O_r(q[m(h+z+\ell)+\ell^2b_1])$ relations in total.
	Since $b_1+\tau<2m$, Lemma~\ref{thm:interval} gives
	$O_r(m\ln m)$ relations in $\mathcal I_{b_1+\tau}$.
	The complete join between $J_q\cup J_*$ and $X_*$ has
	$2(r-1)K(b_1+\tau)=O_r(mK)$ relations, and there are at most
	$|V_*|^{r}$ relations within $V_*$.
	Thus the definition of $\RR_{N,d}$ gives
	\[
	\begin{aligned}
		|\RR_{N,d}|\le q|\RR_{m,d}|+|\mathcal T|+O_r\!\left(q\bigl[m(h+z+\ell)+\ell^2b_1\bigr]
		+m\ln m+mK+|V_*|^{r}\right).
	\end{aligned}
	\]
	
	To estimate $|\mathcal T|$, we first bound the number of sets
	$C\in\CC_{N,d}$ satisfying $(C,\xi_i)\in\mathcal T$ for each $i\in[(r-1)R]$.
	Let $n_i$ be the sum of $|I|/(r-1)$ over
	$I\in\{V_k\cup J_k:k\in[q]\}\cup\{J_*\cup X_*\cup E\}$
	with $\dist(\widehat I,NQ_i)\le\delta$.
	By \eqref{eq:fitting}, each $\widehat I$ has length less than $2m$.
	Thus $\dist(\widehat I,NQ_i)\le\delta$ implies
	$\widehat I\subseteq\{x\in\mathbb R:\dist(x,NQ_i)\le\delta+2m\}$.
	Since $Q_i$ is a union of at most $d^2$ intervals, we have
	$n_i\le N|Q_i|+2d^2(\delta+2m)$.
	At most $n_i/m$ copies of $\mathcal S_{m,d}$ are contained
	in intervals $I$ satisfying $\dist(\widehat I,NQ_i)\le\delta$.
	Each copy has at most $m/d$ admissible sets other than its
	$m$ consecutive $(r-1)$-sets. The definition of $\CC_{N,d}$ therefore gives
	\[
	\begin{aligned}
		\bigl|\{C\in\CC_{N,d}:(C,\xi_i)\in\mathcal T\}\bigr|
		\le n_i+\frac{n_i}{m}\frac{m}{d}+\binom{(r-1)R}{r-1}
		=\left(1+\frac{1}{d}\right)n_i+\binom{(r-1)R}{r-1}.
	\end{aligned}
	\]
	Summing over $i\in[(r-1)R]$, we obtain
	\begin{equation}\label{eq:relations-from-D}
		\begin{aligned}
			|\mathcal T|
			&\le\sum_{i=1}^{(r-1)R}\left[\left(1+\frac{1}{d}\right)n_i+\binom{(r-1)R}{r-1}\right] \\
			&\le\left(1+\frac{1}{d}\right)N\sum_{i=1}^{(r-1)R}|Q_i|
			+O_r\bigl(d^2R(\delta+m)+R^{r}\bigr).
		\end{aligned}
	\end{equation}
	
	For the sum of the lengths $|Q_i|$ in \eqref{eq:relations-from-D},
	Lemma~\ref{lem:allocation} gives
	\[
	\sum_{i=1}^{(r-1)R}|Q_i|
	\le1+H_{d-1}\lceil\log_d((r-1)R)\rceil
	\le\frac{H_{d-1}}{\ln d}\ln((r-1)R)+1+H_{d-1}.
	\]
	Since $R=O((N/m)L/d^5)$ and $d\ge3$,
	we have $\ln((r-1)R)\le\ln(N/m)+\ln L+O_r(1)$.
	Moreover, $H_{d-1}\le1+\ln d$ gives
	$(1+1/d)H_{d-1}/\ln d
	\le(1+1/d)(1+1/\ln d)=1+O(1/\ln d)$.
	Since $d^8\le\log L$, we also have $\ln d=O(\ln\ln L)$
	and $(1+\ln L+\ln d)\ln d=O(L)$.
	Combining these bounds with $L\asymp_r\ln N$, we obtain
	\begin{equation}\label{eq:harmonic-count}
		\begin{aligned}
			\left(1+\frac{1}{d}\right)N\sum_{i=1}^{(r-1)R}|Q_i|
			&\le\left(1+\frac{1}{d}\right)\frac{H_{d-1}}{\ln d}\,N\ln\frac{N}{m}
			+O_r\bigl(N(1+\ln L+\ln d)\bigr)\\
			&\le N\ln\frac{N}{m}+O_r\!\left(\frac{NL}{\ln d}\right).
		\end{aligned}
	\end{equation}
	
	We next estimate $d^2R(\delta+m)$ and $R^{r}$
	in \eqref{eq:relations-from-D}.
	Since $b_0\le md/L$ and $\ln((r-1)R)=O_r(L)$, we have
	$\Delta\le b_0(1+d+d\ln((r-1)R)/\ln d)=O_r(md^2)$.
	As $R=o(m)$, it follows that
	$\delta+m=13m+12R+12\Delta=O_r(md^2)$.
	Using $R=O((N/m)L/d^5)$, we obtain
	\[
	d^2R(\delta+m)
	=O_r\!\left(d^2\frac{NL}{md^5}\cdot md^2\right)
	=O_r(NL/d).
	\]
	Moreover, $r(1-\alpha)=1/2$ gives
	$R^{r}=O_r(N^{1/2}L^{r})=o_r(N)$.
	Since $\ln d\le d\le L$, \eqref{eq:relations-from-D} and
	\eqref{eq:harmonic-count} give
	\[
	|\mathcal T|\le N\ln\frac{N}{m}+O_r\!\left(\frac{NL}{\ln d}\right).
	\]
	
	We now estimate the relations added in the $q$ applications
	of Lemma~\ref{lem:local}. The definitions of $h,z,\ell$ and $b_1$ give
	\[
	\begin{aligned}
		h+z+\ell+\frac{\ell^2b_1}{m}
		=O_r\!\left(\frac{L}{\ln d}+\frac{L}{d}+\frac{L}{d^3}
		+\frac{L^2}{d^6}\frac{d^5}{L}\right)
		=O_r\!\left(\frac{L}{\ln d}\right).
	\end{aligned}
	\]
	Since $q\le N/m$, it follows that
	$q[m(h+z+\ell)+\ell^2b_1]=O_r(NL/\ln d)$.
	
	It remains to bound $m\ln m$, $mK$ and $|V_*|^{r}$.
	Since $\alpha<1$, we have
	$m\ln m=O_r(N^\alpha\ln N)=o_r(N)$.
	Moreover, $K=O_r((N/m)L/d)$ gives $mK=O_r(NL/d)$.
	Finally, since $V_*=E\sqcup X_*\sqcup\bigsqcup_{i=1}^qX_i$ and
	$q\le N/m$, we have
	$|V_*|=(r-1)(R+K+q(h+z))=O_r((N/m)L)$, so
	\[
	|V_*|^{r}
	=O_r\!\left(N^{r(1-\alpha)}L^{r}\right)
	=O_r(N^{1/2}L^{r})=o_r(N).
	\]
	Thus the sum of these three terms is $O_r(NL/\ln d)$.
	
	Combining these estimates with $q\le N/m$ and $L\asymp_r\ln N$, we obtain
	\[
	|\RR_{N,d}|\le\frac{N}{m} |\RR_{m,d}|+N\ln\frac{N}{m}
	+O_r\!\left(\frac{N\ln N}{\ln d}\right).
	\]
	Dividing by $N$ gives the asserted inequality for a sufficiently
	large $c_0$, completing the proof.
\end{proof}

\begin{proof}[Proof of Theorem~\ref{thm:critical}]
	We may assume that $n$ is sufficiently large, taking the complete
	$r$-uniform hypergraph for the finitely many remaining values of $n$.
	
	Let $c_0>0$ be the constant in Proposition~\ref{prop:recurrence},
	and set $c_1=c_0/(1-\alpha)$. Fix an integer $d\ge3$.
	We prove that there is a constant $c_d=c_d(r)>0$ such that
	\begin{equation}\label{eq:induction}
		\frac{|\RR_{N,d}|}{N}\le\left(1+\frac{c_1}{\ln d}\right)\ln N+c_d
		\qquad(N\ge1).
	\end{equation}
	Since $L\to\infty$ as $N\to\infty$, only finitely many positive
	integers $N$ satisfy $N<N_0$ or $L<2^{d^8}$.
	Choose $c_d$ so that \eqref{eq:induction} holds for all such $N$.
	
	We prove \eqref{eq:induction} by induction on $N$.
	The base cases hold by the choice of $c_d$.
	Suppose that $N\ge N_0$ and $L\ge2^{d^8}$.
	Since $m<N$, Proposition~\ref{prop:recurrence} and the induction
	hypothesis give
	\[
	\begin{aligned}
		\frac{|\RR_{N,d}|}{N}
		&\le\left(1+\frac{c_1}{\ln d}\right)\ln m+c_d
		+\ln\frac{N}{m}+c_0\frac{\ln N}{\ln d}\\
		&\le\ln N+(c_1\alpha+c_0)\frac{\ln N}{\ln d}+c_d\\
		&=\left(1+\frac{c_1}{\ln d}\right)\ln N+c_d,
	\end{aligned}
	\]
	where $\ln m\le\alpha\ln N$ and $c_1\alpha+c_0=c_1$.
	This proves \eqref{eq:induction}.
	
	Write $n=(r-1)N+s$ with $0\le s<r-1$.
	Lemma~\ref{lem:reduction} and Proposition~\ref{prop:recurrence}
	give $s_r(n)\le |\RR_{N,d}|+s(1+1/d)N$.
	Since $N=n/(r-1)+O_r(1)$ and $N\ln N=(n/(r-1))\ln n+O_r(n)$,
	\eqref{eq:induction} yields
	\[
	s_r(n)\le\frac{1}{r-1}\left(1+\frac{c_1}{\ln d}\right)n\ln n
	+O_{r,d}(n).
	\]
	Dividing by $n\ln n$ and letting $n\to\infty$, we obtain
	\[
	\limsup_{n\to\infty}\frac{s_r(n)}{n\ln n}
	\le\frac{1}{r-1}\left(1+\frac{c_1}{\ln d}\right).
	\]
	Since $d\ge3$ is arbitrary and $c_1$ depends only on $r$,
	letting $d\to\infty$ and using
	$s_r(n)\ge(n/(r-1))\ln n-O_r(n)$, proved in
	Subsection~\ref{sec:lower}, proves the theorem.
\end{proof}
%

\subsection{Proof of the lower bound of Theorem~\ref{thm:critical}}\label{sec:lower}

We prove the lower bound in Theorem~\ref{thm:critical}
by extending the star-forest argument of Gy\H{o}ri, Li,
Salia and Tompkins~\cite{GLST25} to loose stars in $r$-graphs.

A \emph{loose star} with $e$ edges is obtained by adjoining
a common vertex, called its \emph{centre}, to each of $e$
pairwise disjoint $(r-1)$-sets not containing the centre.

Suppose that $n\ge r$, and let $U$ contain every $n$-vertex
$r$-uniform hypergraph $H$ with $m(H)\le1/(r-1)$.
We first use universality to obtain vertex-disjoint stars. Set
$k=\lfloor n/r\rfloor$ and $e_i=\lfloor(n-i)/((r-1)i)\rfloor$
for $i\in[k]$. Then $e_i\ge1$ and $i(1+(r-1)e_i)\le n$.
The disjoint union of $i$ loose stars with $e_i$ edges each can
therefore be extended to an $n$-vertex star forest by adding
isolated vertices. For every subhypergraph $F$ of this forest,
the sets of $r-1$ noncentral vertices of distinct edges are
disjoint, so $(r-1)e(F)\le v(F)$. By universality, $U$ contains
$i$ vertex-disjoint loose stars with $e_i$ edges each.

We choose
$S_1,\ldots,S_k$ successively in $U$. First choose a loose star
$S_1\subseteq U$ with $e_1$ edges, and let $v_1$ be its centre.
For $2\le i\le k$, suppose that $S_1,\ldots,S_{i-1}$ have been
chosen, with centres $v_1,\ldots,v_{i-1}$. Take $i$ vertex-disjoint
loose stars in $U$, each with $e_i$ edges. Choose one of these
stars as $S_i$ such that
$V(S_i)\cap\{v_1,\ldots,v_{i-1}\}=\emptyset$, and let $v_i$ be
its centre.

Every edge of $S_j$ contains $v_j$, so
$E(S_i)\cap E(S_j)=\emptyset$ for $j<i$.
Recall that $H_k=\sum_{j=1}^k1/j=\ln k+O(1)$.
For $k=\lfloor n/r\rfloor$, we therefore have
$H_k=\ln n+O_r(1)$ and $k=O(n)$. Hence,
\[
\begin{aligned}
	e(U)&\ge\sum_{i=1}^k e(S_i)=\sum_{i=1}^k e_i
	\ge\sum_{i=1}^k\left(\frac{n}{(r-1)i}-\frac{r}{r-1}\right)
	=\frac{n}{r-1} H_k-\frac{r}{r-1}k
	=\frac{n}{r-1}\ln n-O_r(n).
\end{aligned}
\]
This proves the lower bound, including for hosts of
unrestricted order.

\section{Concluding remarks}\label{sec:concluding}

\paragraph{Universality with bounded maximum degree.}
One may observe that the preceding results leave a natural
problem of determining the optimal edge bound for universal
$r$-graphs when $\rho=1/(r-1)$ and the target hypergraphs
have bounded maximum degree.

We close this gap with the following result.
\begin{theorem}
For every integer $r\geq 2$, every $\rho\in\mathbb Q$
with $\rho\geq 1/(r-1)$, and every integer $D\geq 1$,
there exists a constant $C=C(r,\rho,D)$ such that,
for every integer $n\geq 1$, there is an $n$-vertex $r$-graph $U$ with \(e(U)\leq Cn^{r-1/\rho}\),
such that every $n$-vertex $r$-graph $H$ with
$m(H)\leq\rho$ and $\Delta(H)\leq D$ is contained in $U$
as a subhypergraph.
\end{theorem}

\begin{proof}[Proof sketch]
For $\rho>1/(r-1)$, the result follows from Theorem~\ref{thm:main}.
Suppose $\rho=1/(r-1)$ and write $n=(r-1)m+u$ with $0\le u<r-1$.
If $m=0$, take the edgeless $r$-graph on $n$ vertices. Assume $m\ge1$.
For each $H$ in the stated family, let $\vec\Gamma$ be the labelled digraph
associated with $H$ in the proof of Lemma~\ref{lem:reduction}.
Its $m$ vertices are $(r-1)$-sets, and its maximum outdegree is at most one.
Each arc entering a part $P$ comes from a distinct hyperedge of $H$ meeting
$P$, so $d^-_{\vec\Gamma}(P)\le\sum_{v\in P}d_H(v)\le(r-1)D$.
Thus the underlying simple graph is a pseudoforest, hence outerplanar,
and has maximum degree at most $(r-1)D+1$.

For $G$ we use the universal graph of Bhatt, Chung, Leighton and
Rosenberg~\cite[Theorem~4]{BCLR89}. They replace the vertices of a complete
binary tree by cliques whose sizes depend on the level in the tree. Two
distinct cliques are joined by all possible edges exactly when the
corresponding tree vertices are at distance at most $k$, where $k$ depends
only on the degree bound $(r-1)D+1$. With their choice of clique sizes,
$G$ has exactly $m$ vertices and $O_{r,D}(m)$ edges and contains all such
underlying graphs.
Take pairwise disjoint $(r-1)$-sets $B_x$ for
$x\in V(G)$ as the admissible sets. For each $xy\in E(G)$, include the
relations $(B_x,v)$ for all $v\in B_y$ and $(B_y,v)$ for all $v\in B_x$.
Any embedding of the underlying graph of $\vec\Gamma$ in $G$ then gives
an embedding of $\vec\Gamma$ in this system, since all arc labels are allowed
between adjacent parts. The construction in the proof of
Lemma~\ref{lem:reduction}, with $u$ additional vertices, now gives an
$r$-graph $U$ containing every such $H$, with
\[
v(U)=(r-1)m+u=n,\qquad e(U)\le 2(r-1)e(G)+um=O_{r,D}(n).
\qedhere\]
\end{proof}

This establishes the hypergraph analogue of Conjecture~1.6
in~\cite{ADJMNS}. Moreover, for $\rho>1/(r-1)$, our bound also improves upon Nenadov's bound~\cite[Theorem~4.1]{Nenadov}
by removing the logarithmic factor.

\paragraph{Algorithmic aspects.}
Our proofs also yield deterministic algorithms for constructing
the universal hosts and finding embeddings. We briefly discuss
their running times. The bipartite matchings required in the
proofs can be found using the Hopcroft--Karp
algorithm~\cite{HK73}.

For Theorem~\ref{thm:main}, fix $r$ and $\rho$.
The embedding begins with the decomposition in
Lemma~\ref{lem:cover}, which takes
$O_{r,a,b}(n^{3/2})$ time, followed by the weight assignment
and vector partition in Lemmas~\ref{lem:deletion}
and~\ref{cor:balance}.
Both steps take polynomial time with exact rational
arithmetic for the parameters used here.
The explicit expander in Lemma~\ref{lem:alon-expander}
can also be constructed in polynomial time.
Using it, Lemma~\ref{lem:spanning-transfer} constructs
the final host in polynomial time and transfers the
embedding in an additional $O_B(n^{3/2})$ time.
Thus both the host construction and the embedding are
deterministic and polynomial in $n$.

For Theorem~\ref{thm:critical}, fix $r$ and $\varepsilon>0$,
and choose the constant $d$ accordingly.
The reduction to a labelled digraph takes $O_r(n^{3/2})$
time by Lemma~\ref{lem:reduction}.
The ordered host constructions, suffix restrictions and
embeddings in Lemmas~\ref{lem:bpp-size},
\ref{lem:bpp-suffix} and~\ref{lem:bpp-embedding}
yield polynomial-time interval constructions and embeddings
in Lemma~\ref{thm:interval}.
The remaining ingredients are the allocation procedure
in Lemma~\ref{lem:allocation}, taking
$O_d(k+W^{5/2})$ time, the evaluation graph in
Lemma~\ref{lem:evaluation}, whose edges require $O(Mqt)$
field operations, and the postorder in
Lemma~\ref{lem:postorder}, taking $O(n\log(n+1))$ time.
Since the local extension in Lemma~\ref{lem:local}
adds only polynomial overhead to one subsystem embedding,
the recursion in Proposition~\ref{prop:recurrence}
gives deterministic polynomial-time construction and
embedding algorithms, with at most
$(1/(r-1)+\varepsilon)n\ln n$ host edges for all
sufficiently large $n$.

\section*{Declaration on the use of AI}
The authors used Generative AI tools to assist in discussing proof strategies, checking proofs, and
improving the exposition. The authors take full responsibility for the mathematical
arguments, results, and conclusions, all of which were carefully reviewed and verified by
them.

\bibliographystyle{abbrv}
\bibliography{references}

\end{document}